\documentclass[11pt]{amsart}
\usepackage[a4paper,margin=2.6cm]{geometry}
\usepackage[T1]{fontenc}
\usepackage{lmodern}
\usepackage{amsmath,amssymb,amsthm}
\usepackage{enumitem}
\usepackage{tikz}
\usepackage[hidelinks]{hyperref}

\newtheorem{theorem}{Theorem}[section]
\newtheorem*{theoremA}{Theorem A}
\newtheorem*{theoremB}{Theorem B}
\newtheorem*{theoremC}{Theorem C}
\newtheorem*{theoremD}{Theorem D}
\newtheorem*{theoremE}{Theorem E}
\newtheorem*{theoremF}{Theorem F}
\newtheorem*{theoremG}{Theorem G}
\newtheorem{lemma}[theorem]{Lemma}
\newtheorem{proposition}[theorem]{Proposition}
\newtheorem{corollary}[theorem]{Corollary}
\newtheorem{question}[theorem]{Question}
\theoremstyle{definition}
\newtheorem{definition}[theorem]{Definition}
\theoremstyle{remark}
\newtheorem{remark}[theorem]{Remark}
\newtheorem{example}[theorem]{Example}
\numberwithin{equation}{section}

\newcommand{\D}{\mathbb{D}}
\newcommand{\T}{\mathbb{T}}
\newcommand{\C}{\mathbb{C}}
\newcommand{\R}{\mathbb{R}}
\newcommand{\Z}{\mathbb{Z}}
\newcommand{\dist}{\operatorname{dist}}
\newcommand{\Cp}{C_\varphi}
\newcommand{\Cs}{C_\varphi^{*}}
\newcommand{\ind}{\operatorname{ind}}
\newcommand{\spa}{\operatorname{span}}
\newcommand{\cspa}{\overline{\operatorname{span}}}
\newcommand{\se}{\sigma_{e}}
\newcommand{\sw}{\sigma_{w}}
\newcommand{\re}{r_{e}}
\newcommand{\ess}[1]{\|#1\|_{e}}
\newcommand{\Rea}{\operatorname{Re}}
\newcommand{\Ima}{\operatorname{Im}}
\newcommand{\Log}{\operatorname{Log}}
\newcommand{\HP}{\mathbb{H}}
\newcommand{\mean}[1]{\langle#1\rangle}

\begin{document}

\title[Spectra of composition operators on Hardy spaces]{Spectra of composition operators
on Hardy spaces: towards a~complete description}

\author[E.\,A.~Gallardo-Guti\'errez]{Eva A. Gallardo-Guti\'errez}
\address{Eva A. Gallardo-Guti\'errez, Departamento de An\'alisis Matem\'atico y Matem\'atica
Aplicada, Facultad de Ciencias Matem\'aticas, Universidad Complutense de Madrid, Plaza de
Ciencias 3, 28040 Madrid, Spain, and Instituto de Ciencias Matem\'aticas ICMAT, Madrid, Spain}
\email{eva.gallardo@mat.ucm.es}
\thanks{The first author is partially supported by Plan Nacional I+D grant no.
PID2025-169474NB-C21 and~by the Spanish Ministry of Science and~Innovation, through the
``Severo Ochoa Programme for Centres of Excellence in R\&D'' CEX2023-001347.}

\author[M.~Lindstr\"om]{Mikael Lindstr\"om}
\address{Mikael Lindstr\"om, Department of Mathematics, \AA bo Akademi University, FI-20500
\AA bo, Finland}
\email{mikael.lindstrom@abo.fi}

\author[P.~Mleczko]{Pawe{\l} Mleczko}
\address{Pawe{\l} Mleczko, Faculty of Mathematics and Computer Science, Adam Mickiewicz
University in Pozna\'n, Uniwersytetu Pozna\'nskiego 4, 61-614 Pozna\'n, Poland}
\email{pml@amu.edu.pl}


\begin{abstract}
Let $\varphi$ be an analytic self-map of the unit disc, other than an automorphism, and~let
$C_\varphi$ be the composition operator on the Hardy space $H^p$, $1<p<\infty$. We give
a~complete description of the spectrum of $C_\varphi$ when $\varphi$ has a~fixed point in the
disc, and~when its Denjoy--Wolff point lies on the circle and~$\varphi$ is of hyperbolic type
or~of parabolic type with positive hyperbolic step. In the first case the essential spectrum is
the closed disc centred at the origin whose radius is the essential spectral radius, and~the
spectrum is this disc together with $1$ and~the powers of the derivative of $\varphi$ at the
fixed point. This answers a~question of Bourdon and~explains the circular symmetry observed by
Cowen and~MacCluer. The proof constructs approximate eigenvectors of the adjoint from
reproducing kernels at all preimages of a~point under an iterate of~$\varphi$, controlled by the
Nevanlinna counting function. In the second case the spectrum and~the essential spectrum are the
closed disc centred at the origin whose radius is the spectral radius; this proves a~part of
a~conjecture of Cowen and~answers another question of Bourdon. Here the proof uses
multiplication operators which intertwine $C_\varphi$ with its unimodular multiples, means over
a~circle, and~Beurling's theorem. For symbols of parabolic type with zero hyperbolic step, the
remaining case, the spectrum always coincides with the Weyl spectrum, but~not necessarily with the
essential spectrum. When the Koenigs domain of $\varphi$ is bounded by a~Lipschitz graph, the
spectrum, the essential spectrum and~the Fredholm index are determined by the asymptotic slopes of
this graph. For Cowen's symbols associated with sectors this completes his computation of the
spectrum and~shows that the answer to the second question of Bourdon is negative for these
symbols. The Koenigs domain alone, however, does not determine the essential spectrum.
\end{abstract}

\maketitle

\section{Introduction}

Let $\varphi$ be an analytic self-map of the open unit disc~$\D$, and~let
$\Cp f=f\circ\varphi$ be the composition operator on the Hardy space~$H^p$. It is well known that
determining the spectrum of~$\Cp$, together with the Fredholm properties of the operators
$\Cp-\lambda$, is a~difficult problem. Although $\Cp$ is defined by a~single
analytic map, its spectrum depends on fine properties of the symbol, such as the boundary
behaviour of its iterates and~the geometry of its model for iteration, and~it had been computed
only for special classes of symbols, among them inner, univalent, linear fractional
and~essentially linear fractional symbols and~symbols analytic on a~neighbourhood of the closed disc
\cite[Chapter~7]{CM}, \cite{Bo}, \cite{BoS2}; conjectures and~questions of Cowen, Bourdon
and~Matache on its shape \cite[Section~7]{Co83}, \cite[Section~5]{Bo}, \cite{Ma} have remained
open.

\medskip
We give a~complete description of the spectrum, the essential spectrum and~the Fredholm
index of $\Cp-\lambda$ whenever $\varphi$, not an automorphism, has a~fixed point in~$\D$, or~its Denjoy--Wolff point lies
on the circle and~$\varphi$ is of hyperbolic type or~of parabolic type with positive hyperbolic
step. In all these cases the spectral picture is the same: the essential spectrum is a~closed disc
centred at the origin, and~the spectrum is the union of this disc and~a~set of isolated
eigenvalues. For the remaining symbols, of parabolic type with zero
hyperbolic step, the spectrum always coincides with the Weyl spectrum but~not necessarily with the
essential spectrum, and~both are determined by the asymptotic slopes of the boundary when the
Koenigs domain of $\varphi$ is bounded by a~Lipschitz graph. In particular, this shows that, in this case, Bourdon's question
whether $\sigma(\Cp)=\se(\Cp)$ has a~negative answer.

\medskip
Recall that a~bounded operator $T$ on a~Banach space is \emph{Fredholm} if~its range
is closed and~its kernel and~cokernel are finite-dimensional, and~\emph{lower semi-Fredholm} if~its
range is closed and~of finite codimension. The \emph{essential spectrum} $\se(T)$ and~the
\emph{Weyl spectrum} $\sw(T)$ are the sets of $\lambda$ for which $T-\lambda$ is not Fredholm
and~not Fredholm of index~$0$, respectively, and~$\re(T)=\max\{|\lambda|:\lambda\in\se(T)\}$ is the
\emph{essential spectral radius}. Always $\se(T)\subset\sw(T)\subset\sigma(T)$.

\medskip
The spectral picture is governed by the dynamics of~$\varphi$. Either $\varphi$ has a~fixed point
$p\in\D$, or~its iterates $\varphi_n$ converge to a~point $\omega$ of the unit circle~$\T$, the
\emph{Denjoy--Wolff point} of~$\varphi$; then the angular derivative $s=\varphi'(\omega)$ lies
in~$(0,1]$ \cite[Theorem~2.51 and~pp.~55, 59]{CM}. Following Bourdon and~Shapiro
\cite[Definition~0.3]{BS}, $\varphi$ is of \emph{hyperbolic type} if~$s<1$ and~of \emph{parabolic
type} if~$s=1$. A~map of parabolic type has \emph{positive hyperbolic step} if~for some $z_0\in\D$
the orbit $z_k=\varphi_k(z_0)$ satisfies
\begin{equation}\label{eq:step}
\inf_{k\ge0}\Bigl|\frac{z_k-z_{k+1}}{1-\overline{z_k}\,z_{k+1}}\Bigr|>0,
\end{equation}
and~\emph{zero hyperbolic step} otherwise; this does not depend on~$z_0$
\cite[Proposition~4.9]{Co83}. In the first three cases, for $\varphi$ not an automorphism, the
spectral picture is always the same:
the essential spectrum is a~closed disc centred at the origin, the index of $\Cp-\lambda$ vanishes
outside it, and~the only points of the spectrum outside this disc are the isolated eigenvalues $1$
and~$\varphi'(p)^n$ when $\varphi$ has a~fixed point $p\in\D$ (Theorems~A--D). This explains the
circular symmetry of the spectrum observed by Cowen and~MacCluer \cite[p.~298]{CM}. In the remaining
case, parabolic type with zero hyperbolic step, the picture changes: the spectrum need not be
a~disc and~need not coincide with the essential spectrum. We show that it always coincides with
the Weyl spectrum, describe $\Cp-\lambda$ outside the essential spectrum, and~compute the spectrum,
the essential spectrum and~the index when the Koenigs domain of~$\varphi$ is bounded by a~Lipschitz
graph (Theorems~E--G). For univalent
symbols the remaining problem is equivalent to determining the Fredholm properties of the
translation $F\mapsto F(\cdot+1)$ on the Hardy space of the Koenigs domain
(Section~\ref{sec:open}).

\medskip
All our results are stated and~proved on~$H^2$, and~their extensions to~$H^p$ are collected at
the end of the paper.

\subsection*{Symbols with a~fixed point in the disc}
Suppose first that $\varphi$, not an automorphism, has a~fixed point $p\in\D$. By the Schwarz--Pick
lemma~$|\varphi'(p)|<1$. Every eigenvalue of $\Cp$
is equal to $1$ or~to $\varphi'(p)^n$ for some $n\ge1$, and~for $\varphi'(p)\ne0$ the eigenvalue
equation $f\circ\varphi=\lambda f$ is governed by Koenigs' linearisation. The numbers
$\varphi'(p)^n$ belong to the spectrum of~$\Cp$, but~they need not be eigenvalues. For several classes of such
symbols it is known that the spectrum of $\Cp$ consists of powers of $\varphi'(p)$ and~of a~closed
disc centred at the origin, whose radius is the essential spectral radius of~$\Cp$. We prove that
this description holds for every such symbol, and~that the disc is the essential spectrum
of~$\Cp$.

\medskip
The description is known for inner symbols, for symbols analytic on a~neighbourhood of the closed
disc, for symbols such that some power of $\Cp$ is compact, and~for univalent symbols.
If~$\varphi$ is inner, then $\Cp$ is similar to an isometry by a~theorem of Nordgren
\cite[Theorem~2]{No}, and~both the spectrum and~the essential spectrum of $\Cp$ are equal to
$\overline{\D}$ \cite[Theorem~7.43]{CM}. If~$\varphi$ is not inner and~is analytic on
a~neighbourhood of
$\overline{\D}$, then by a~theorem of Kamowitz \cite[Theorem~A]{Ka}, \cite[Theorem~7.36]{CM},
\begin{equation}\label{eq:disc}
\sigma(\Cp)=\{\lambda:|\lambda|\le\re(\Cp)\}\cup\{\varphi'(p)^n:n\ge1\}\cup\{1\},
\end{equation}
where $\re(\Cp)$ is the essential spectral radius of~$\Cp$. If~some power of $\Cp$ is compact,
then $\re(\Cp)=0$, and~\eqref{eq:disc} is a~theorem of Caughran and~Schwartz
\cite[Theorem~3]{CS}. Cowen and~MacCluer \cite[Corollary~19]{CM1} proved \eqref{eq:disc} for
univalent~$\varphi$ with $\varphi(0)=0$. Conjugation by a~disc automorphism gives the result
for an arbitrary fixed point $p\in\D$, as stated in \cite[Theorem~7.30]{CM}. They also observed
that in general the spectrum appears to be connected apart from the eigenvalues $\varphi'(p)^n$, and~asked
for an explanation of its circular symmetry \cite[p.~298]{CM}. Gallardo-Guti\'errez and~Matache
\cite[Theorem~1]{GGM} proved the connectedness: $\sigma(\Cp)$ is the union of a~compact connected
set containing $0$, the numbers $\varphi'(p)^n$ and~$1$. Bourdon \cite[Question~(Q2)]{Bo} asked
whether every point of the disc in~\eqref{eq:disc} belongs to the essential spectrum when
$\varphi$ is univalent or~analytic on a~neighbourhood of~$\overline{\D}$. For essentially linear
fractional symbols with a~fixed point in~$\D$, he proved \eqref{eq:disc} and~identified the
disc with the essential spectrum \cite[Section~1.5 and~Theorem~3.2]{Bo}. He also identified the
essential spectrum with this disc for symbols with a~fixed point in~$\D$ which belong to the class
$\mathcal S(2)$ of Kriete and~Moorhouse, provided that the set of points of~$\T$ at which
$\varphi$ has a~finite angular derivative contains a~periodic cycle of~$\varphi$
\cite[Section~2.2 and~Theorem~4.4(i)]{BoS2}.

\medskip
Matache identified the essential spectrum $\se(\Cp)$ with this disc in two further situations.
If~the sequence $\{\varphi^n\}_{n\ge0}$ of powers of $\varphi$ is orthogonal in $H^2$, then
$\varphi(0)=0$ and~$\se(\Cp)$ is the closed disc of radius $\re(\Cp)=\ess{\Cp}$, where
$\ess{\cdot}$ is the essential norm \cite[Theorems~2.6 and~2.7]{Ma1}. By Bishop's examples
\cite[Theorem~1.1 and~p.~2]{Bi} this class contains non-inner symbols whose radial limit function
$\varphi^*$ satisfies $|\varphi^*|=1$ on a~set of positive measure; see also \cite[p.~846]{Ma1}.
Such symbols are not analytic on a~neighbourhood of $\overline{\D}$, since otherwise
$|\varphi|=1$ on all of the unit circle~$\T$. By a~theorem of Bourdon \cite[Corollary~1]{Bo1},
the only univalent symbols with orthogonal powers are the maps $z\mapsto cz$ with
a~constant~$c$, so these symbols are not univalent either. Hence this class is
not contained in those of \cite[Theorems~7.30 and~7.36]{CM}.

\medskip
Let $m$ be normalised Lebesgue measure on~$\T$, let $E=\{|\varphi^*|=1\}$ and~put
$\nu(B)=m\{\xi\in E:\varphi^*(\xi)\in B\}$ for Borel sets $B\subset\T$. Matache
\cite[Theorem~6 and~its proof]{Ma2} identified the density $d\nu/dm$ with the
asymptotic symbol of~$\Cs\Cp$. He showed that if~$|\lambda|^2<\operatorname{ess\,inf}_{\T}d\nu/dm$,
then $\Cp-\lambda$ is bounded below with range of infinite codimension. Consequently
$\se(\Cp)$ is the closed disc of radius $\re(\Cp)$ whenever $\re(\Cp)^2$ does not exceed this
essential infimum \cite[Corollary~1]{Ma2}. This covers symbols with orthogonal powers.
Indeed, for every $k\ge1$,
\[
\int_\T \eta^k\,d\nu(\eta)=\int_E(\varphi^*)^k\,dm
=\lim_{n\to\infty}\langle\varphi^{n+k},\varphi^n\rangle=0
\]
by dominated convergence and~orthogonality. Thus $\nu=m(E)m$ by uniqueness of Fourier
coefficients, and~$m(E)=\ess{\Cp}^2=\re(\Cp)^2$ by \cite[Theorems~2.1 and~2.6]{Ma1}.

\medskip
Our first main result describes the essential spectrum, the Weyl spectrum and~the spectrum of
$\Cp$ for every such symbol.

\begin{theoremA}
Let $\varphi$ be an analytic self-map of~$\D$, not an automorphism, with a~fixed point $p\in\D$,
and~let $\Cp$ act on~$H^2$. Then:
\begin{enumerate}[label=\textup{(\roman*)}]
\item $\se(\Cp)=\sw(\Cp)=\{\lambda:|\lambda|\le\re(\Cp)\}$, and~$\Cp-\lambda$ is not lower
semi-Fredholm for any $\lambda$ with $|\lambda|\le\re(\Cp)$;
\item $\sigma(\Cp)=\{\lambda:|\lambda|\le\re(\Cp)\}\cup\{\varphi'(p)^n:n\ge1\}\cup\{1\}$.
\end{enumerate}
\end{theoremA}

\medskip
Part~(ii) is \eqref{eq:disc} for every such symbol, including the case $\varphi'(p)=0$. The
excluded symbols are the identity and~the elliptic automorphisms, for which $\sigma(\Cp)$ is the
closure of $\{\varphi'(p)^n:n\in\mathbb Z\}$ on the unit circle \cite[Theorem~7.1]{CM}. By
a~theorem of Matache \cite[Theorem~3.3]{Ma1}, $\re(\Cp)<1$ if~and~only if~$\varphi$ is not inner,
so the disc in Theorem~A is $\overline{\D}$ if~and~only if~$\varphi$ is inner.

\medskip
In particular, every point of the disc in Theorem~A belongs to~$\se(\Cp)$, so Bourdon's question
\cite[Question~(Q2)]{Bo} has an affirmative answer. Theorem~A also explains the circular symmetry
asked about in \cite[p.~298]{CM}: apart from the eigenvalues $\varphi'(p)^n$ outside the disc,
the spectrum is a~closed disc centred at~$0$. It contains \cite[Theorem~1]{GGM}, with the disc
$\{\lambda:|\lambda|\le\re(\Cp)\}$ as the compact connected set. Thus the spectrum of $\Cp$ is as simple as it could be: a~closed disc, which is the essential spectrum, together with those of the points $1$ and~$\varphi'(p)^n$, $n\ge1$, which lie outside this disc. Each of these additional points is an isolated eigenvalue of~$\Cp$.

\medskip
On $H^\infty$, Gamelin conjectured that the essential spectrum of $\Cp$ is the closed unit disc
whenever the essential spectral radius of $\Cp$ on $H^\infty$ is equal to~$1$; see the comment
after \cite[Theorem~7.1]{GGL}.
Gallardo-Guti\'errez and~Lindstr\"om proved this for $\varphi(0)=0$ and~$0<|\varphi'(0)|<1$, and
showed that then $\Cp-\lambda$ fails to be lower semi-Fredholm on $H^\infty$ for every
$\lambda\in\overline{\D}$ \cite[Theorem~3.2]{GL}. Theorem~A(i) is the corresponding statement on
$H^2$, with the disc of radius~$\re(\Cp)$. On $H^2$, for $\varphi(0)=0$ and~$0<|\varphi'(0)|<1$,
the decomposition $\sigma(\Cp)=\sw(\Cp)\cup\{\varphi'(0)^n:n\ge0\}$ was obtained in
\cite[Section~4]{GL}, where the connectedness of the Weyl spectrum was also established.
Theorem~A shows that $\sw(\Cp)=\se(\Cp)$ and~that both sets are a~closed disc.
For such~$\varphi$ the eigenvalues of $\Cp$ are $1$ and~those
$\varphi'(0)^n$, $n\ge1$, which lie outside this disc \cite[Proposition~4.2]{GL}; this rests on
results of Poggi-Corradini \cite[(1.5) and~Theorem~2.1]{PC}. See also
Proposition~\ref{prop:point}.

\medskip
Theorem~A is proved in Section~\ref{sec:proof}. After
conjugation by a~disc automorphism we may take~$p=0$. The case of inner symbols is classical and~is
recalled in Section~\ref{sec:prelim}, so the main case is that of $\varphi$ not inner
with~$\re(\Cp)>0$. For $0<|\lambda|<\re(\Cp)$ with $\lambda\ne\varphi'(0)^j$ for $j\ge1$ we
construct, for every $d\ge1$ and~$\varepsilon>0$, a~$d$-dimensional subspace on
which $\|(\Cs-\bar\lambda)v\|\le\varepsilon\|v\|$ (Theorem~\ref{thm:approx}). Since the dimension
$d$ is arbitrary, $\Cp-\lambda$ is not lower semi-Fredholm.

\medskip
The vectors are geometric sums of reproducing kernels along orbits of $\varphi$, with
a~polynomial correction near the fixed point; their linear independence is shown with
interpolating functions. Sums of kernels along orbits appear already in the proof of
\cite[Theorem~7.30]{CM}, and~sums of point evaluations along orbits, together with bounded
interpolating functions, give the almost invariant subspaces in the proof of Gamelin's conjecture
on $H^\infty$ \cite[Lemma~3.1]{GL}.

\medskip
Let $\varphi_n$ denote the $n$-th iterate of~$\varphi$. The main difference with~$H^\infty$ lies
in the last term of these sums. On $H^\infty$, for $0<|\varphi'(0)|<1$, the essential spectral
radius is $0$ or~$1$, point evaluations have norm~$1$, and~in the case~$1$ the orbits can be
started at points where $|\varphi_n|$ is close to~$1$ \cite[Section~3]{GL}. On $H^2$ the
essential spectral radius may lie strictly between $0$ and~$1$, and~$\|K_w\|=(1-|w|^2)^{-1/2}$; here
it suffices to obtain an upper bound of the order of~$\re(\Cp)^{-n}$ for the norm of the last term.
Instead of the kernel at a~single preimage of a~point $\zeta$ under $\varphi_n$, we use
the element of minimal norm among the elements of the closed span of the kernels at all preimages
of $\zeta$ under $\varphi_n$ whose inner product with the constant function $1$ is equal to~$1$.
When $\zeta$ is
a~regular value of $\varphi_n$, its norm is $(1-e^{-2N_{\varphi_n}(\zeta)})^{-1/2}$, where
$N_{\varphi_n}$ is the Nevanlinna counting function of $\varphi_n$ (see Lemma~\ref{lem:minnorm}
and~the proof of Theorem~\ref{thm:approx}). A~Poisson integral estimate for the measure of the
set where $|\varphi_n^*|\ge\frac34$ (Lemma~\ref{lem:boundary}) and~Jensen's formula
(Lemma~\ref{lem:mean}) then give
a~point $\zeta$ for which
$N_{\varphi_n}(\zeta)$ is at least a~constant multiple of~$\re(\Cp)^{2n}$. Interpolating functions
vanishing at all intermediate preimages require these preimages to satisfy the Blaschke condition
with a~bound independent of~$n$. For non-inner~$\varphi$ this follows from Jensen's formula
(Lemma~\ref{lem:noninner}). This is the second difference with~$H^\infty$, where the interpolating functions only have to vanish along finitely many orbits. The estimates for counting functions are collected in
Section~\ref{sec:prelim}.

\medskip
For symbols that fix the origin, the essential spectral radius is determined by the boundary
values of the iterates of~$\varphi$.

\begin{theoremB}
Let $\varphi$ be an analytic self-map of~$\D$ with $\varphi(0)=0$ and~$|\varphi'(0)|<1$, let
$\varphi_n^*$ be the radial limit function of its $n$th iterate, and~let $m$ be normalised
Lebesgue measure on~$\T$. Then, for $\Cp$ acting on $H^2$ and~for every $0<t<1$,
\[
\re(\Cp)=\lim_{n\to\infty}m\bigl\{|\varphi_n^*|\ge t\bigr\}^{1/(2n)}.
\]
\end{theoremB}

\medskip
Theorem~B is proved in Section~\ref{sec:formula}. For a~general fixed point $p$ the modulus is
replaced by the pseudo-hyperbolic distance to~$p$ (Corollary~\ref{cor:formula}).

\subsection*{Symbols with Denjoy--Wolff point on the circle}
Suppose now that $\varphi$ has no fixed point in~$\D$. Cowen \cite[Theorem~2.1]{Co83} proved that
the spectral radius of $\Cp$ is equal to~$s^{-1/2}$. In Bourdon's terminology
\cite[Section~1.3]{Bo}, the maps of parabolic type with positive and~with zero hyperbolic step are
those of parabolic automorphism type and~of parabolic nonautomorphism type, respectively. That
\eqref{eq:step} holds for every orbit as soon as it holds for one follows from
\cite[Proposition~4.9]{Co83} and~its proof, see also the remark following
\cite[Definition~0.3]{BS}; it also follows from Lemma~\ref{lem:models} and~Remark~\ref{rem:zero}.

\medskip
For automorphisms the spectrum was found by Nordgren
\cite[Theorems~5 and~6, and~Remark~(2) on p.~449]{No}: it is the unit circle if~$\varphi$ is
a~parabolic automorphism, and~the annulus $\{\lambda:s^{1/2}\le|\lambda|\le s^{-1/2}\}$
if~$\varphi$ is a~hyperbolic automorphism. In both cases the spectrum coincides with the
essential spectrum \cite[Theorems~7.4 and~7.5]{CM}.

\medskip
Suppose now that $\varphi$ is not an
automorphism. Then $\Cp$ is not Fredholm, by a~theorem of Cima, Thomson and~Wogen
\cite[Theorem~1]{CTW}. If~$\varphi$ is of hyperbolic type, then $\Cp$ is similar to each of its
multiples by complex numbers of modulus one \cite[Theorem~4.3]{Co83}, and~every $\lambda$ with
$s^{1/2}<|\lambda|<s^{-1/2}$ is an eigenvalue of $\Cp$ of infinite multiplicity
\cite[Theorem~4.5]{Co83}. For such $\varphi$ which are analytic on a~neighbourhood
of~$\overline{\D}$, the equality $\sigma(\Cp)=\{\lambda:|\lambda|\le s^{-1/2}\}$ goes back to
Kamowitz \cite[Theorem~3.1]{Ka}, whose argument was completed by Cowen \cite[p.~79]{Co83}.
For $\varphi$ other than a~finite Blaschke product, the equality appears in
\cite[Corollary~4.8]{Co83} and~\cite[Theorem~7.26]{CM}. For this equality Bourdon
\cite[remarks following Theorem~4.4]{BoS2} cites \cite[Corollary~4.8]{Co83} together with
a~patch for p.~296, line~$-8$, from Cowen's list of errata. Cowen \cite[Corollary~5.2]{Co83} also
proved that
\begin{equation}\label{eq:known}
\sigma(\Cp)=\se(\Cp)=\{\lambda:|\lambda|\le s^{-1/2}\}
\end{equation}
for every inner function $\varphi$, not an automorphism, with Denjoy--Wolff point on~$\T$; here
$s=1$ is allowed. For $\varphi$ of hyperbolic type, \eqref{eq:known} was proved by Bourdon when
$\varphi$ is essentially linear fractional \cite[Theorem~3.1]{Bo} or~belongs to the class
$\mathcal S(2)$ of Kriete and~Moorhouse \cite[Section~2.2 and~Theorem~4.4]{BoS2}, by
Hyv\"arinen and~Nieminen \cite[Theorems~5 and~6]{HN} when the iterates of $\varphi$ converge to
$\omega$ uniformly on~$\D$, and~by Matache \cite[Theorem~11]{Ma2} when the operator $\Cp$ is
hypercyclic, that is, has a~dense orbit. Bourdon \cite[Proposition~2.6]{Bo} also
proved that $\sigma(\Cp)=\se(\Cp)$ for~$\varphi$ of hyperbolic type which map $\D$ into
a~horodisc at~$\omega$.

\medskip
If~$\varphi$ is of parabolic type with positive hyperbolic step, then every point of the unit
circle is an eigenvalue of $\Cp$ of infinite multiplicity \cite[Theorem~4.10]{Co83}; see also
the proof of \cite[Corollary~7.39]{CM}. For such $\varphi$ Matache \cite[Theorem~11]{Ma2} proved
that $\sigma(\Cp)=\se(\Cp)$ whenever $\Cp$ is hypercyclic. Cowen
\cite[Section~7, Conjecture~2]{Co83} conjectured that for such symbols
$\sigma(\Cp)=\se(\Cp)=\overline{\D}$ and~the point spectrum of $\Cp$ is an annulus or~the unit
circle. As stated, the conjecture also covers parabolic automorphisms, whose spectrum is the
unit circle; Bourdon \cite[Section~5]{Bo} formulates it for $\varphi$ other than automorphisms.

\medskip
For every $\varphi$ of parabolic type, Cowen's spectral radius formula gives
$\sigma(\Cp)\subset\overline{\D}$. Kamowitz \cite[Theorem~3.3 and~p.~142]{Ka} noted that it was
not known whether this inclusion can be proper when $\varphi$ is analytic on a~neighbourhood
of~$\overline{\D}$ and~is not an automorphism. For $\varphi(z)=1/(2-z)$, which has zero
hyperbolic step, Cowen obtained $\sigma(\Cp)=[0,1]$ \cite[Corollary~6.2 and~p.~103]{Co83}. Cowen
and~MacCluer \cite[pp.~300 and~304]{CM} pointed out that no example is known in which the
spectrum is a~proper subset of $\overline{\D}$ for $\varphi$, not an automorphism, in the
halfplane/translation case of the model for iteration, and~that Kamowitz's question remains of
interest in this case. This is the case of positive hyperbolic step
\cite[Proposition~4.9]{Co83}.

\medskip
G\'omez-Cabello and~Gonz\'alez-Do\~na \cite[Corollary~4.3]{GG}
proved that $\sigma(\Cp)=\overline{\D}$ for the members $\varphi_t$, $t>0$, of continuous semigroups
of this type whose Koenigs domain lies in a~sector of opening less than~$\pi$ with one side
parallel to the positive real axis. Their proof relies on the work of Bracci,
Gallardo-Guti\'errez and~Yakubovich \cite{BGY}, where the completeness of the eigenfunctions
$e^{\lambda h}$ of the generator of a~semigroup is related to the geometry of its Koenigs domain.

\medskip
Bourdon \cite[Question~(Q1)]{Bo} asked whether $\sigma(\Cp)=\se(\Cp)$ for every $\varphi$ of
hyperbolic or~of parabolic type; the question is repeated in \cite[Section~4.8]{BoS2}. He
observed that for $\varphi$ of hyperbolic type or~of parabolic type with positive hyperbolic
step, $\Cp-\lambda$ is injective with closed range which is not dense for every
$\lambda\in\sigma(\Cp)\setminus\se(\Cp)$ \cite[Remark~2.5]{Bo}. Hence for~$\varphi$ of
hyperbolic type the equality $\sigma(\Cp)=\se(\Cp)$ would also follow from
\cite[Exercise~7.5.5]{CM}, which asks to show that every eigenvalue of~$\Cs$ has infinite
multiplicity.

\medskip
Our results for these symbols are the following two theorems.

\begin{theoremC}
Let $\varphi$ be an analytic self-map of~$\D$, not an automorphism, without fixed points in~$\D$,
whose angular derivative $s=\varphi'(\omega)$ at its Denjoy--Wolff point $\omega$ satisfies $s<1$.
Then, for $\Cp$ acting on~$H^2$,
\[
\se(\Cp)=\sw(\Cp)=\sigma(\Cp)=\{\lambda:|\lambda|\le s^{-1/2}\}.
\]
\end{theoremC}

\begin{theoremD}
Let $\varphi$ be an analytic self-map of~$\D$, not an automorphism, without fixed points in~$\D$,
such that $\varphi'(\omega)=1$ at its Denjoy--Wolff point $\omega$ and~some orbit of $\varphi$
satisfies~\eqref{eq:step}. Then, for $\Cp$ acting on~$H^2$,
\[
\se(\Cp)=\sw(\Cp)=\sigma(\Cp)=\overline{\D}.
\]
\end{theoremD}

\medskip
Together with the results for automorphisms quoted above, Theorems~C and~D give an affirmative
answer to Bourdon's question \cite[Question~(Q1)]{Bo} for symbols of hyperbolic type and~for
symbols of parabolic type with positive hyperbolic step. Theorem~D proves the equalities
$\sigma(\Cp)=\se(\Cp)=\overline{\D}$ conjectured by Cowen; the second part of his conjecture, on
the point spectrum, is not settled by Theorem~D. In particular, for symbols of parabolic type
with positive hyperbolic step, other than automorphisms, the inclusion
$\sigma(\Cp)\subset\overline{\D}$ is never proper, whether or~not $\varphi$ is analytic on
a~neighbourhood of~$\overline{\D}$. For symbols of parabolic type with zero hyperbolic step
the answer to Bourdon's question is negative (Theorem~F below).

\medskip
Theorems~C and~D are proved in Section~\ref{sec:boundary}. In both theorems the inclusion of the
spectrum in the disc is Cowen's computation of the spectral radius, and~in Theorem~C the points
with $s^{1/2}<|\lambda|<s^{-1/2}$ are eigenvalues of infinite multiplicity by Cowen's theorem
quoted above. It remains to consider the points with $|\lambda|\le s^{1/2}$ in Theorem~C
and~with $|\lambda|<1$ in Theorem~D. We prove that $\Cp-\lambda$ is not Fredholm
whenever~$|\lambda|<1$.

\medskip
This follows from Theorem~\ref{thm:circle}, which concerns
a~non-constant analytic self-map $\varphi$ of~$\D$, not an automorphism, and~a~strongly
continuous semigroup of operators of multiplication by bounded analytic functions $v_t$
satisfying $v_t\circ\varphi=e^{i\varsigma t}v_t$ for a~fixed $\varsigma\in\{1,-1\}$
and~all~$t\ge0$. Such a~semigroup exists only if~$\varphi$ has no fixed point in~$\D$ and~its
orbits satisfy \eqref{eq:step}; see Remark~\ref{rem:zero}. These functions are obtained from the linear fractional models for
the iterates of~$\varphi$, which we recall in Section~\ref{sec:models}. For symbols of hyperbolic type such
functions were used by Cowen to prove the similarity mentioned above; they are invertible in the
algebra of bounded analytic functions. For symbols of parabolic type with positive hyperbolic
step such functions were found by Cowen \cite[Theorem~4.10]{Co83}. For $t>0$ these functions are
not invertible in this algebra \cite[p.~99]{Co83}, \cite[Theorem~7.38 and~p.~300]{CM}.

\medskip
Theorem~\ref{thm:circle} does not require invertibility. In its proof we take the mean over
$0\le t\le2\pi$ of operators $S_t$ for which the products $(\lambda e^{\pm it}-\Cp)S_t$ are
all equal to one operator of multiplication by a~bounded analytic function; means of resolvents
over a~circle were used by Cowen in the proof of \cite[Theorem~3.5]{Co83}. The second ingredient
is Lemma~\ref{lem:separate}, a~consequence of Beurling's theorem on invariant subspaces of the
shift.

\subsection*{Symbols of parabolic type with zero hyperbolic step}
For these symbols the spectrum need not be a~disc (Example~\ref{ex:zero}), and~the natural tool
is the Koenigs model. By
a~theorem of Cowen \cite[Theorem~3.2]{Co81}, there is an analytic function $h$ on~$\D$, unique up
to an additive constant and~univalent on a~fundamental set for~$\varphi$, with
\[
h\circ\varphi=h+1.
\]
As for continuous semigroups \cite[Theorem~9.3.5]{BCD}, we call $h$ the \emph{Koenigs function}
of~$\varphi$ and~$h(\D)$ its \emph{Koenigs domain}. Every simply connected domain $G\ne\C$ with
$G+1\subset G$ and~$\bigcup_{n\ge0}(G-n)=\C$ is the Koenigs domain of a~univalent symbol
(Lemma~\ref{lem:koenigs}), and~the question is how the spectral picture of $\Cp$ is encoded in the
geometry of the Koenigs domain. Since $e^{-ch}\circ\varphi=e^{-c}e^{-ch}$, the set
$A=\{c\in\C:e^{-ch}\in H^2\}$ consists of exponents of eigenfunctions of~$\Cp$; when $h$ is
univalent, $-A$ is the set of frequencies of the Koenigs domain in the sense of
G\'omez-Cabello and~Gonz\'alez-Do\~na~\cite{GG}.

\medskip
For $0<\theta<\pi$ let $h(z)=((1+z)/(1-z))^{2\theta/\pi}$, which maps $\D$ onto the sector
$\{|\arg\zeta|<\theta\}$, and~let $\varphi_t=h^{-1}\circ(h+t)$ for $t$ in a~suitable sector, so that
$h/t$ is the Koenigs function of~$\varphi_t$. Cowen
\cite[Theorem~6.1 and~Corollary~6.2]{Co83} proved that, on~$H^2$,
\begin{equation}\label{eq:cowen}
\sigma(C_{\varphi_t})\subset\{e^{-\beta t}:\beta=0\text{ or }|\arg\beta|\le|\pi/2-\theta|\}\cup\{0\},
\end{equation}
a~set bounded by two logarithmic spirals, with equality for~$\theta\le\pi/2$. For $\theta>\pi/2$
he observed that there are no obvious eigenvalues and~did not determine the spectrum
\cite[p.~103]{Co83}; see also \cite[pp.~300--303]{CM}. He conjectured that the spectrum of $\Cp$
for every symbol of parabolic type with zero hyperbolic step has the form
$\{e^{-\beta}:\theta_1\le\arg\beta\le\theta_2\}\cup\{0\}$ \cite[p.~104]{Co83}.

\medskip
Bourdon disproved
this conjecture with the lollipop of Example~\ref{ex:zero}, and~asked whether
$\sigma(\Cp)=\se(\Cp)$ for every symbol of hyperbolic or~parabolic type \cite[Question~(Q1)]{Bo},
\cite[Section~4.8]{BoS2}; Matache included this question in his list of problems
\cite[Problem~4]{Ma}. For inner symbols of parabolic type other than automorphisms,
$\sigma(\Cp)=\se(\Cp)=\overline\D$ on $H^2$ \cite[Corollary~5.2]{Co83}. G\"ul \cite[Theorem~B]{Gu}
computed the essential spectrum on $H^2$ for a~class of quasi-parabolic symbols, and~G\"ul
and~Koca \cite[Theorem~5]{GK} showed that it equals the spectrum. For $\theta=\pi/2$ and~$\Rea t>0$,
Galindo and~Lindstr\"om \cite[Corollary~3.4(d)]{GaL} showed that
$\sigma(C_{\varphi_t})=\se(C_{\varphi_t})=\{e^{-\beta t}:\beta\ge0\}\cup\{0\}$ on $H^p$ for
every~$1\le p<\infty$.

\medskip
For semigroups of composition operators, $-A$ is the point spectrum of the
generator. Betsakos described it in terms of horizontal strips for hyperbolic semigroups
\cite[Theorem~1]{Be} and~estimated it in terms of horizontal strips contained in~$h(\D)$ for
parabolic ones \cite[Section~6]{Be}; for sectors it was computed in \cite{GG} and~\cite{KTZ},
and~\cite[Theorem~4.2]{GG} gives $\sigma(C_{\varphi_t})=\overline\D$ for some semigroups whose Koenigs
domain lies in a~sector of opening at most~$\pi$.

\medskip
Our first result for these symbols describes $\Cp-\lambda$ outside the essential spectrum.

\begin{theoremE}
Let $\varphi$ be an analytic self-map of~$\D$ of parabolic type with zero hyperbolic step, with
Koenigs function~$h$, and~let $\Cp$ act on~$H^2$. Let
$A=\{c\in\C:e^{-ch}\in H^2\}$ and~$A(\lambda)=\{c\in A:e^{-c}=\lambda\}$ for $\lambda\ne0$. Then
$\sigma(\Cp)=\sw(\Cp)$, and~$\se(\Cp)$ contains $0$, $1$, the points $e^{-c}$ with $c\in\partial A$,
and~the points $\lambda\ne0$ for which $A(\lambda)$ is infinite. Let $\lambda\notin\se(\Cp)$.
\begin{enumerate}[label=\textup{(\alph*)}]
\item If~$A(\lambda)\ne\emptyset$, then $\Cp-\lambda$ is surjective, the functions $e^{-ch}$,
$c\in A(\lambda)$, form a~basis of its kernel, and~$\ind(\Cp-\lambda)=\#A(\lambda)$.
\item If~$A(\lambda)=\emptyset$, then $\Cp-\lambda$ is injective, and~$\ind(\Cp-\lambda)\le0$, with
equality if~and~only if~$\lambda\notin\sigma(\Cp)$.
\end{enumerate}
If~$A$ has empty interior, then $\ind(\Cp-\lambda)<0$ for every
$\lambda\in\sigma(\Cp)\setminus\se(\Cp)$.
\end{theoremE}

\medskip
Theorem~E is proved in Section~\ref{sec:structure}. When $A$ has interior points, the points of
positive index lie outside, and~the points of negative index inside, the circle of radius
$\inf\{|e^{-c}|:c\in A\}$ (Corollary~\ref{cor:radius}). If~$A$ contains a~sector bounded by a~half
of the imaginary axis, then $\sigma(\Cp)=\se(\Cp)=\overline\D$ (Corollary~\ref{cor:disc}). If~some
orbit of $\varphi$ is not a~Blaschke sequence, the eigenspaces of $\Cp$ have dimension at most~$1$
and~every point of $\sigma(\Cp)\setminus\se(\Cp)$ has negative index
(Corollary~\ref{cor:nonblaschke}).

\medskip
Our second result computes the spectrum, the essential spectrum and~the index of
$\Cp-\lambda$ when the Koenigs domain is bounded by a~Lipschitz graph,
or~is comparable to such a~domain. For $J\subset\R$ we write
$\Sigma(J)=\{e^{-a(1+is)}:a>0,\ s\in J\}$; for a~compact interval $J$ this is the region between
two logarithmic spirals.

\begin{theoremF}
Let $\varphi$ be an analytic self-map of~$\D$ of parabolic type with zero hyperbolic step whose
Koenigs function $h$ is injective on $\varphi_N(\D)$ for some $N\ge0$; for instance, $\varphi$
univalent and~$N=0$. Let $f\colon\R\to\R$ be Lipschitz, $\Omega_f=\{x+iy:x>f(y)\}$, and~suppose that
\begin{equation}\label{eq:sand}
\Omega_f+H\subset h(\D)\subset\Omega_f
\end{equation}
for some $H\ge0$. Let $l_+$ and~$u_+$ be the limits as $R\to\infty$ of the infimum and~the
supremum of the slopes $(f(t)-f(s))/(t-s)$ over $0\le s<t$ with $t-s\ge R$, let $l_-$ and~$u_-$
be defined in the same way with $s<t\le0$, put $I_\pm=[l_\pm,u_\pm]$, and~let $I$ be the smallest
interval containing $I_-\cup I_+$. Then, on~$H^2$,
\[
\se(\Cp)=\{0,1\}\cup\Sigma(I_-\cup I_+),\qquad\sigma(\Cp)=\sw(\Cp)=\{0,1\}\cup\Sigma(I).
\]
Moreover, let $0<|\lambda|<1$, $\lambda\notin\se(\Cp)$, $a=-\log|\lambda|$
and~$L_\lambda=\{s\in\R:e^{-a(1+is)}=\lambda\}$. Then $\dim\ker(\Cp-\lambda)$ is the number of
points of $L_\lambda\cap(u_-,l_+)$, the codimension of the range of $\Cp-\lambda$ is the number of
points of $L_\lambda\cap(u_+,l_-)$, and~the kernel is spanned by the functions $e^{-a(1+is)h}$ with
$s\in L_\lambda\cap(u_-,l_+)$.
\end{theoremF}

\medskip
Theorem~F is proved in Section~\ref{sec:graph}. We transfer $\Cp$ to the translation
$F\mapsto F(\cdot+1)$ on the Hardy space of the Koenigs domain, compare its generator, the
derivative, with a~first-order differential operator on a~curve parallel to the boundary, using
Cauchy integrals over this curve and~the harmonic measure of the domain, and~reduce the problem to
a~difference equation on~$\Z$. Koenigs domains of the form $\Omega_f$ also appear in the work of Bracci,
Gallardo-Guti\'errez and~Yakubovich~\cite{BGY} on the completeness of the eigenfunctions
$e^{\lambda h}$.

\medskip
For the symbols $\varphi_t$ above it gives equality
in~\eqref{eq:cowen} for $\pi/2<\theta<\pi$ as well, and~it shows that $\se(C_{\varphi_t})$ consists
of the two spirals and~the points $0$ and~$1$. In particular $\sigma(C_{\varphi_t})\ne\se(C_{\varphi_t})$
for $\theta\ne\pi/2$, so Bourdon's question \cite[Question~(Q1)]{Bo} has a~negative answer for
symbols of parabolic type with zero hyperbolic step. At the points of
$\sigma(C_{\varphi_t})\setminus\se(C_{\varphi_t})$ the index of $C_{\varphi_t}-\lambda$ is positive for
$\theta<\pi/2$ and~negative for $\theta>\pi/2$ (Corollary~\ref{cor:cowen}). The examples in
Section~\ref{sec:examples} show that $\se(\Cp)$ is determined neither by the set $A$ nor~by the inner
and~outer maximal angles of the Koenigs domain in the sense of \cite[Definitions~3.1 and~3.2]{GG},
and~that
$\sigma(\Cp)$ need not be the union of the closure of $\exp(-A)$ with a~closed disc centred at~$0$.

\medskip
Theorem~F assumes that $h$ is injective on some set~$\varphi_N(\D)$. Without this assumption the
Koenigs domain does not determine the essential spectrum.

\begin{theoremG}
There is an analytic self-map $\varphi$ of~$\D$ of parabolic type with zero hyperbolic step, whose
Koenigs domain is the sector $\{x+iy:x>|y|\}$ and~whose Koenigs function $h$ is injective on no
set $\varphi_N(\D)$, $N\ge0$, such that $\{c\in\C:e^{-ch}\in H^2\}=\{a+ib:a\ge|b|\}$ and
\[
\sigma(\Cp)=\sw(\Cp)=\se(\Cp)=\overline\D
\]
on~$H^2$.
\end{theoremG}

\begin{figure}[htbp]
\centering
\begin{tikzpicture}[x=2.1cm,y=2.1cm,font=\small]
\colorlet{essential}{black!70}
\colorlet{gapfill}{black!20}
\foreach \x/\case in {0/1,2.4/2,4.8/3}{
 \begin{scope}[shift={(\x,0)}]
 \draw[thin,gray!60] (0,0) circle (1);
 \ifnum\case=3
   \fill[essential] (0,0) circle (1);
 \else
   \ifnum\case=1
     \colorlet{myfill}{gapfill}
   \else
     \colorlet{myfill}{essential}
   \fi
   \fill[myfill] (0,0) circle ({exp(-pi)});
   \fill[myfill] plot[domain=0:pi,samples=170,variable=\t]
      ({exp(-\t)*cos(deg(\t))},{exp(-\t)*sin(deg(\t))})
    -- plot[domain=pi:0,samples=170,variable=\t]
      ({exp(-\t)*cos(deg(\t))},{-exp(-\t)*sin(deg(\t))}) -- cycle;
   \foreach \sign in {-1,1}{
    \draw[essential,line width=.9pt] plot[domain=0:7,samples=240,variable=\t]
       ({exp(-\t)*cos(deg(\t))},{\sign*exp(-\t)*sin(deg(\t))});
   }
 \fi
 \draw[gray!65,thin,opacity=.65] (-1.04,0)--(1.05,0) (0,-1.03)--(0,1.03);
 \fill[essential] (0,0) circle (.012) (1,0) circle (.012);
 \node[anchor=west,font=\scriptsize,inner sep=1pt] at (1.01,0) {$1$};
 \ifnum\case=1
   \node[font=\footnotesize] at (0,-1.25) {$h(\D)=\{x>|y|\}$};
 \fi
 \ifnum\case=2
   \node[font=\footnotesize] at (0,-1.25) {$h(\D)=\{x>g(y)\}$};
 \fi
 \ifnum\case=3
   \node[font=\footnotesize] at (0,-1.25) {Theorem~G};
 \fi
 \end{scope}
}
\end{tikzpicture}
\caption{The essential spectrum (dark) and~the rest of the spectrum (light) of $\Cp$ for
a~conformal map $h$ of $\D$ onto the sector $\{x+iy:x>|y|\}$, for a~conformal map onto $\Omega_g$,
and~for the symbol of Theorem~G, whose Koenigs domain is the same sector. The first two spectra
coincide.}
\label{fig:compare}
\end{figure}
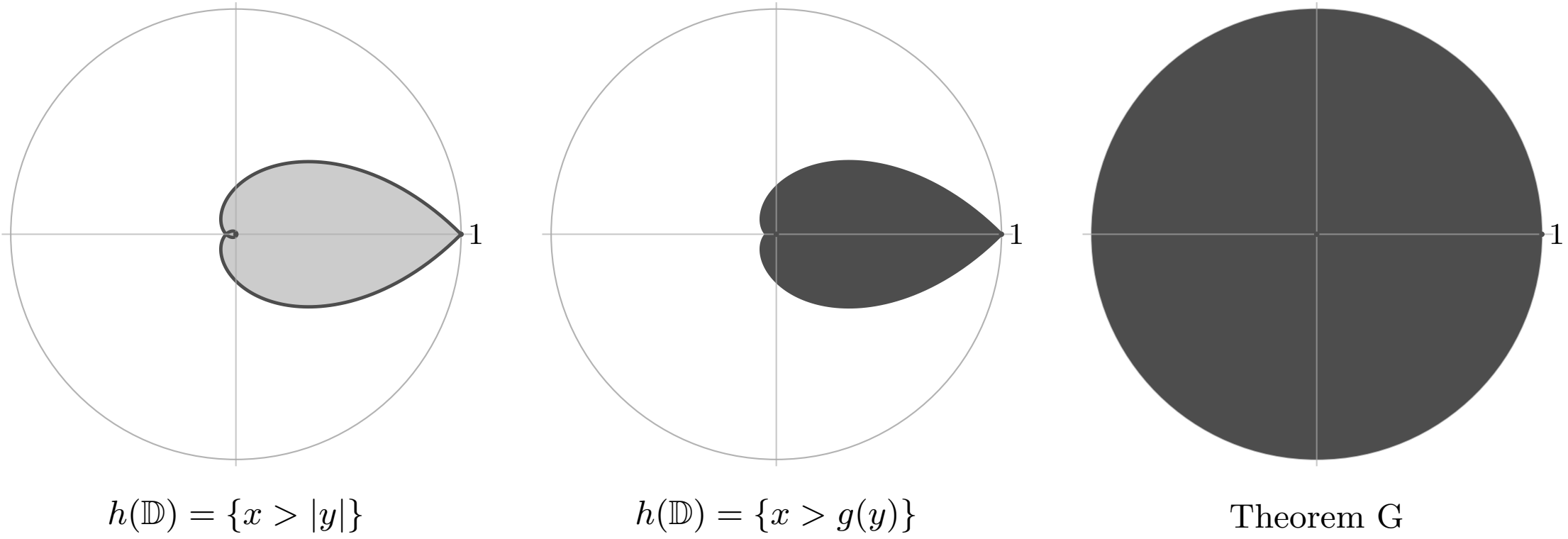

\medskip
The univalent symbol $\varphi_0$ with the same Koenigs domain has the same set~$A$, and~by Corollary~\ref{cor:cone} the eigenspaces of $\Cp$ and~$C_{\varphi_0}$ have
the same dimension $\#A(\lambda)$ for every~$\lambda\ne0$. However,
$\se(C_{\varphi_0})=\{0,1\}\cup\Sigma(\{-1,1\})$ by Theorem~F (Figure~\ref{fig:compare}).
Theorem~G is proved in Section~\ref{sec:branch}, by means of a~criterion for
$\se(\Cp)=\overline\D$ in terms of pairs of orbits that meet (Lemma~\ref{lem:meet}).
In Section~\ref{sec:open}, where univalent symbols are viewed as translations on the Hardy space
of their Koenigs domains, we show that exponential growth of the reproducing kernels along
backward orbits, produced for instance by horizontal channels of the Koenigs domain going to the
left, puts discs centred at the origin in the essential spectrum (Proposition~\ref{prop:channel}),
which explains Bourdon's lollipop, and~we end with the open question (Question~\ref{q:translation}).

\medskip
The surjectivity of $\Cp-\lambda$ off the essential spectrum in Theorem~E is obtained by
a~more involved version of an argument of Bourdon \cite[Proposition~2.1]{Bo}, and~Corollary~\ref{cor:nonblaschke}
by refining \cite[Propositions~2.7 and~2.8]{Bo}. In the proof of Theorem~F, the characters of the
algebra generated by the translations, which reduce $T_1-\lambda$ to finitely many differential
operators $D+c$ (Lemma~\ref{lem:prod}), are determined by extending the method of
\cite[Theorem~6.1]{Co83} and~\cite[Theorem~3.2]{GaL}.

\medskip
Several known results are particular instances of ours. For univalent $h$ with
$h(\D)+t\subset h(\D)$, $t\ge0$, the inclusion of the open right half-plane
in~$A$ under the second hypothesis of Corollary~\ref{cor:disc} was obtained in
\cite[Theorem~5.14(a)]{KTZ}, and~the sets $A$ for the sectors of Section~\ref{sec:examples} were
computed in \cite[Theorem~2.1]{GG} and~\cite[Lemma~5.12]{KTZ}. In the setting
of \cite[Theorem~4.2]{GG}, the set $A$ contains a~sector as in Corollary~\ref{cor:disc}; hence,
besides $\sigma(C_{\varphi_t})=\overline\D$, we also obtain that $\se(C_{\varphi_t})=\overline\D$.

\subsection*{Organisation of the paper}
Section~\ref{sec:prelim} collects the facts on Fredholm operators, on composition operators with
a~fixed point and~on models for iteration that are used throughout. Theorem~A is proved in
Section~\ref{sec:proof}, Theorem~B in Section~\ref{sec:formula}, and~Theorems~C and~D in
Section~\ref{sec:boundary}. Section~\ref{sec:zero} is devoted to symbols with zero hyperbolic step
and~contains the proofs of Theorems~E, F and~G. In Section~\ref{sec:Hp-all} we show that Theorems~A
and~B hold on the Hardy spaces $H^p$, $1<p<\infty$, with $\re(\Cp;H^p)=\re(\Cp;H^2)^{2/p}$, that
Theorems~C and~D hold on $H^p$, $1\le p<\infty$, with $s^{-1/2}$ replaced by $s^{-1/p}$, and~that
Theorems~E--G hold on $H^p$, $1\le p<\infty$, with $A$ replaced by $(2/p)A$. The paper ends in Section~\ref{sec:open} with the question
that remains open for symbols with zero hyperbolic step. The
corresponding questions for weighted composition operators are considered in the companion
paper~\cite{GLM2}.

\section{Preliminaries}\label{sec:prelim}

This section collects the facts on Fredholm operators, on composition operators whose symbol has
a~fixed point in~$\D$, and~on models for iteration that are used below. The second part contains
the case of inner symbols (Proposition~\ref{prop:inner}), estimates for the Nevanlinna counting
function, and~a~lower bound for the measure of the set where the boundary values of a~symbol are
large (Lemma~\ref{lem:boundary}).

\medskip
Throughout, $m$ denotes normalised Lebesgue measure on the unit circle~$\T$. For $1\le p<\infty$,
the Hardy space $H^p$ consists of those analytic functions $f$ on~$\D$ for which
\begin{equation}\label{eq:Hpnorm}
\|f\|_p=\Bigl(\sup_{0<r<1}\int_\T|f(r\zeta)|^p\,dm(\zeta)\Bigr)^{1/p}<\infty,
\end{equation}
while $H^\infty$ is the algebra of bounded analytic functions on~$\D$ endowed with the supremum
norm; we refer to the books of Duren \cite{Du} and~Garnett \cite{Ga} for the basic theory. By
Fatou's theorem, every $f\in H^p$ has a~radial limit $f^*(\zeta)=\lim_{r\to1}f(r\zeta)$ at
$m$-almost every $\zeta\in\T$, and~$\|f\|_p=\|f^*\|_{L^p(m)}$ \cite[Theorems~2.2 and~2.6]{Du}.
A~function $f\in H^\infty$ is called \emph{inner} if~$|f^*|=1$ almost everywhere on~$\T$
\cite[Chapter~II]{Ga}.

\medskip
By Littlewood's subordination principle, every analytic self-map $\varphi$ of~$\D$ induces
a~bounded composition operator $\Cp$ on each~$H^p$, and~$\|\Cp\|=1$ when $\varphi(0)=0$
\cite[Corollary~3.7]{CM}, \cite[Section~1.3]{Sh2}. We denote by $\varphi_n$ the $n$-th iterate
of~$\varphi$, with $\varphi_0=\mathrm{id}$.

\medskip
The space $H^2$ is a~Hilbert space with reproducing kernel $K_w(z)=(1-\bar wz)^{-1}$ at
$w\in\D$, that is, $\langle f,K_w\rangle=f(w)$ for $f\in H^2$. Thus $\|K_w\|^2=(1-|w|^2)^{-1}$,
$K_0=1$, kernels at distinct points are linearly independent, and
\begin{equation}\label{eq:adjoint}
\Cs K_w=K_{\varphi(w)}.
\end{equation}

\medskip
For $w\in\D$ the automorphism
\begin{equation}\label{eq:alpha}
\alpha_w(z)=\frac{w-z}{1-\bar wz},\qquad z\in\D,
\end{equation}
of~$\D$ is its own inverse, and~the \emph{pseudo-hyperbolic distance} $\rho(z,w)=|\alpha_w(z)|$ satisfies
$1-\rho(z,w)^2=(1-|z|^2)(1-|w|^2)/|1-\bar wz|^2$ and~$\rho(z,w)\ge\rho(|z|,|w|)$.

\medskip
The \emph{hyperbolic distance} of $\D$ is $d_\D=\operatorname{artanh}\rho$, and~for a~domain $U$
conformally equivalent to $\D$ we denote by $d_U$ the hyperbolic distance of~$U$, transported
from $\D$ by a~conformal map. By the Schwarz--Pick lemma, analytic maps between such domains do
not increase these distances, and~the density of $d_U$ at $\zeta$ is at most
$1/\dist(\zeta,\partial U)$.

\medskip
Let $U\ne\C$ be a~simply connected domain whose boundary in the Riemann sphere is a~Jordan
curve, and~let $\zeta\in U$. By Carath\'eodory's theorem, a~conformal map $\tau$ of $\D$ onto $U$
with $\tau(0)=\zeta$ extends to a~homeomorphism of the closures. The \emph{harmonic measure} of $U$
at~$\zeta$ is the image under $\tau$ of the normalized Lebesgue measure $m$ on~$\T$; for a~bounded
continuous function $f$ on $\partial U$, its integral against this measure is the value at $\zeta$
of the solution of the Dirichlet problem in $U$ with boundary values~$f$ \cite[Chapters~I
and~II]{GM}.

\subsection{Fredholm operators}\label{sec:fredholm}
A~bounded operator $T$ on a~Hilbert space $H$ is \emph{upper} (\emph{lower})
\emph{semi-Fredholm} if~its range is closed and~its kernel has finite dimension (its range has
finite codimension). It is \emph{Fredholm} if~it is both, and~then its \emph{index} is
$\ind T=\dim\ker T-\dim\ker T^*$. The \emph{essential spectrum} $\se(T)$ and~the \emph{Weyl
spectrum} $\sw(T)$ are the sets of $\lambda$ for which $T-\lambda$ is not Fredholm and~not
Fredholm of index~$0$, respectively, and~$\re(T)=\max\{|\lambda|:\lambda\in\se(T)\}$ is the
\emph{essential spectral radius}. We write $r(T)$ for the spectral radius of~$T$, and~$\ess{T}$
for the \emph{essential norm} of $T$, the distance from $T$ to the compact operators.
For the following standard facts see, e.g.,
\cite[Sections~16, 18 and~19]{Mu}.
\begin{enumerate}[label=(F\arabic*)]
\item\label{F1} $\se(T)\subset\sw(T)\subset\sigma(T)$, these sets are compact, and~the set of
$\lambda$ for which $T-\lambda$ is not lower semi-Fredholm is a~closed subset of~$\se(T)$.
If~$\dim H=\infty$, then $\se(T)\ne\emptyset$
and~$\re(T)=\lim_n\ess{T^n}^{1/n}=\inf_n\ess{T^n}^{1/n}$.
\item\label{F2} $T$ is upper semi-Fredholm if~and~only if~$T^*$ is lower semi-Fredholm.
\item\label{F3} If~$T$ is upper semi-Fredholm, there is $c>0$ with $\|Tx\|\ge c\|x\|$
for~$x\perp\ker T$.
\item\label{F4} $\lambda\mapsto\ind(T-\lambda)$ is locally constant on $\C\setminus\se(T)$; it
vanishes on the unbounded component of this set.
\item\label{F5} If~$T-\lambda$ is Fredholm of index $0$ and~not invertible, then $\lambda$ is an
eigenvalue of~$T$. Hence every point of $\sigma(T)\setminus\sw(T)$ is an eigenvalue of~$T$.
\end{enumerate}
For a~bounded operator $V$ on~$H^2$,
\begin{equation}\label{eq:essnorm}
\ess{V}=\lim_{q\to\infty}\|V|_{z^qH^2}\|=\inf_{q\ge1}\|V|_{z^qH^2}\|,
\end{equation}
since $z^qH^2$ has finite codimension and~the norms of the restrictions of a~compact operator
to $z^qH^2$ tend to zero.

\medskip
The facts \ref{F1}--\ref{F5} hold for operators on Banach spaces, with $T^*$ replaced by the
Banach space adjoint $T'$ and~``$x\perp\ker T$'' in~\ref{F3} replaced by ``$x$ in a~closed
complement of~$\ker T$''. On a~Banach space $X$ we also use the following two facts
\cite[Sections~16 and~18]{Mu}.
\begin{enumerate}[label=(F\arabic*),start=6]
\item\label{F6} $T$ is upper (lower) semi-Fredholm if~and~only if~$T'$ is lower (upper)
semi-Fredholm. If~$T$ is upper semi-Fredholm, then $\dim\ker T=\operatorname{codim}T'(X')$.
\item\label{F7} If~$T$ is Fredholm, there is $\varepsilon>0$ such that $\dim\ker(T-\lambda)$
and~$\operatorname{codim}(T-\lambda)(X)$ are constant for $0<|\lambda|<\varepsilon$
\cite[Theorem~18.7]{Mu}.
\end{enumerate}

\subsection{Symbols with a~fixed point in the disc}\label{sec:fixed}

The next lemma concerns the point spectrum of $\Cp$ for symbols that fix the origin.

\begin{lemma}\label{lem:point}
Let $\varphi(0)=0$, and~let $\varphi$ be non-constant with~$|\varphi'(0)|<1$.
\begin{enumerate}[label=\textup{(\alph*)}]
\item $\dim\ker(\Cp-\lambda)\le1$ for every~$\lambda\in\C$. Every eigenvalue of $\Cp$ is equal
to $1$ or~to $\varphi'(0)^n$ for some $n\ge1$, and~$0$ is not an eigenvalue.
\item For every $n\ge0$, $\Cs$ maps $\spa\{1,z,\dots,z^n\}$ into itself, and~its matrix in this
basis is upper triangular with diagonal entries
$1,\overline{\varphi'(0)},\dots,\overline{\varphi'(0)}^{\,n}$. In particular
$\varphi'(0)^n\in\sigma(\Cp)$ for every~$n\ge1$.
\item If~$\Cp-\lambda$ is lower semi-Fredholm, then it is Fredholm.
\end{enumerate}
\end{lemma}

\begin{proof}
(a) If~$f\circ\varphi=0$, then $f$ vanishes on the open set $\varphi(\D)$, so~$f=0$. Let
$f\ne0$ satisfy $f\circ\varphi=\lambda f$, and~let $k$ be the order of the zero of $f$ at~$0$.
Comparison of the coefficients of $z^k$ gives $\lambda=\varphi'(0)^k$, where $\varphi'(0)^0=1$.
Since $\lambda\ne0$ and~$|\varphi'(0)|<1$, the number $k$ is determined by~$\lambda$. If~$g$ is
another such function, then a~linear combination of $f$ and~$g$ vanishes at $0$ to order greater
than $k$ and~satisfies the same equation, so it is zero.

\medskip
(b) By the proof of \cite[Proposition~7.32]{CM}, the matrix of $\Cp$ in the basis
$\{z^k\}_{k\ge0}$ is lower triangular with diagonal entries $1,\varphi'(0),\varphi'(0)^2,\dots$.
Taking adjoints gives the first assertion; the second is \cite[Proposition~7.32]{CM}.

\medskip
(c) The kernel of $\Cp-\lambda$ has dimension at most one by~(a).
\end{proof}

\begin{proposition}\label{prop:inner}
Let $\varphi$ be an inner function with $\varphi(0)=0$ that is not a~rotation.
Then $\Cp-\lambda$ is not lower semi-Fredholm for $|\lambda|\le1$,
$\se(\Cp)=\sw(\Cp)=\sigma(\Cp)=\overline{\D}$, and~$\re(\Cp)=1$.
\end{proposition}

\begin{proof}
Since $\varphi$ is inner and~$\varphi(0)=0$, the powers $\varphi^l$, $l\ge0$, form an orthonormal
sequence, so $\Cp$, which maps $z^l$ to $\varphi^l$, is an isometry; in
particular~$\sigma(\Cp)\subset\overline{\D}$. Write $\varphi=z\vartheta$ with $\vartheta$ inner.
The orthogonal projection of $1$ onto $H^2\ominus\vartheta H^2$ is
$g=1-\overline{\vartheta(0)}\vartheta$. Since $\varphi$ is not a~rotation, $\vartheta$ is
non-constant and~$g(0)=1-|\vartheta(0)|^2>0$. Thus $h=zg$ is non-zero and~orthogonal to $1$
and~to~$\varphi H^2$. Since multiplication by $\varphi$ is an isometry and~$\varphi(0)=0$,
it follows that the functions
$\varphi^jh$, $j\ge0$, are pairwise orthogonal and~orthogonal to every power~$\varphi^l$. Hence
they lie in $(\Cp H^2)^\perp=\ker\Cs$, and~$\dim\ker\Cs=\infty$.

\medskip
Let~$|\lambda|<1$. For $y\in\ker\Cs$ put $x_y:=\sum_{k\ge0}\bar\lambda^k\Cp^ky$. Since
$\Cs\Cp=I$ and~$\Cs y=0$,
\[
\Cs x_y=\sum_{k\ge1}\bar\lambda^k\Cp^{k-1}y=\bar\lambda x_y.
\]
The map
$y\mapsto x_y=(I-\bar\lambda\Cp)^{-1}y$ is injective, so $\ker(\Cs-\bar\lambda)$ is infinite
dimensional, and~$\Cp-\lambda$ is not lower semi-Fredholm. By \ref{F1} the same holds for
$|\lambda|=1$, and~
\[
\overline{\D}\subset\se(\Cp)\subset\sw(\Cp)\subset\sigma(\Cp)\subset\overline{\D}.
\]
Hence~$\re(\Cp)=1$.
\end{proof}

\medskip

For an analytic $\varphi\colon\D\to\D$ with $\varphi(0)=0$ and~$w\in\D\setminus\{0\}$, the
\emph{Nevanlinna counting function} is
\[
N_\varphi(w)=\sum_{z\in\varphi^{-1}(w)}\log\frac1{|z|},
\]
where each preimage is repeated according to its multiplicity. Littlewood's inequality
\cite[Sections~2.2 and~4.2]{Sh1} reads
\begin{equation}\label{eq:littlewood}
N_\varphi(w)\le\log\frac1{|w|}.
\end{equation}
If~$\eta,\varphi\colon\D\to\D$ are analytic with $\eta(0)=\varphi(0)=0$ and~$u=\varphi(z)$, then the
multiplicity of $z$ as a~solution of $\eta(\varphi(z))=w$ is the product of the multiplicity of $z$
as a~solution of $\varphi(z)=u$ and~the multiplicity of $u$ as a~solution of~$\eta(u)=w$. Hence
\begin{equation}\label{eq:compose}
N_{\eta\circ\varphi}(w)=\sum_{u\in\eta^{-1}(w)}N_\varphi(u),
\end{equation}
with $u$ repeated by multiplicity.

\begin{lemma}\label{lem:jensenmean}
Let $\varphi\colon\D\to\D$ be analytic with $\varphi(0)=0$, and~let~$0<r<1$. Then
\[
\frac1{2\pi}\int_0^{2\pi}N_\varphi(re^{i\theta})\,d\theta=\int_\T\log^+\frac{|\varphi^*|}{r}\,dm.
\]
\end{lemma}

\begin{proof}
For $0<\tau<1$ and~$|v|=r$ let
\[
N_\varphi(\tau,v)=\sum_{\varphi(y)=v,\,|y|<\tau}\log(\tau/|y|),
\]
with
multiplicities. Jensen's formula for the function $z\mapsto\varphi(\tau z)-v$ gives
\[
N_\varphi(\tau,v)=\int_\T\log|\varphi(\tau\,\cdot)-v|\,dm-\log r.
\]
Average over $v=re^{i\theta}$
and~use
\[
\frac1{2\pi}\int_0^{2\pi}\log|u-re^{i\theta}|\,d\theta=\log\max(|u|,r);
\]
the interchange of
integrals is justified by Tonelli's theorem applied to~$\log(2/|u-v|)\ge0$. This proves the
identity with $N_\varphi(\tau,\cdot)$ and~$\varphi(\tau\,\cdot)$ in place of $N_\varphi$ and~$\varphi^*$.
As $\tau\uparrow1$, $N_\varphi(\tau,v)$ increases to $N_\varphi(v)$ for every $v$. Hence
$\theta\mapsto N_\varphi(re^{i\theta})$ is measurable, and~the left side converges by monotone
convergence; the right side converges by bounded convergence.
\end{proof}

\begin{lemma}\label{lem:noninner}
Let $\varphi\colon\D\to\D$ be analytic with~$\varphi(0)=0$, and~not inner, and~let $\|\varphi\|_2$ be its
norm in~$H^2$. Then $\|\varphi\|_2<1$,
\begin{equation}\label{eq:noninner}
N_\varphi(w)+\frac{1-\|\varphi\|_2^2}2\,\frac{1-|w|}{1+|w|}\le\log\frac1{|w|},\qquad w\in\D\setminus\{0\},
\end{equation}
and, for $\zeta\in\D\setminus\{0\}$, with $u$ repeated according to multiplicity,
\[
\sum_{n\ge0}\,\sum_{\varphi_n(u)=\zeta}\frac{1-|u|}{1+|u|}\le\frac2{1-\|\varphi\|_2^2}\log\frac1{|\zeta|}.
\]
\end{lemma}

\begin{proof}
Since $|\varphi^*|\le1$ and~$\varphi$ is not inner, $\|\varphi\|_2^2=\int_\T|\varphi^*|^2\,dm<1$. Let
$w\ne0$. The function $F=\alpha_w\circ\varphi$ is bounded by $1$, $|F(0)|=|w|$, and~its zeros
are the preimages of $w$ under $\varphi$, with multiplicities. Jensen's inequality for $F$
and~$\log(1/x)\ge\frac12(1-x^2)$ for $0<x\le1$ give
\[
N_\varphi(w)\le\log\frac1{|w|}-\int_\T\log\frac1{|\alpha_w(\varphi^*)|}\,dm
\le\log\frac1{|w|}-\frac12\int_\T\bigl(1-|\alpha_w(\varphi^*)|^2\bigr)\,dm.
\]
Since $1-|\alpha_w(u)|^2=(1-|w|^2)(1-|u|^2)/|1-\bar wu|^2\ge(1-|u|^2)(1-|w|)/(1+|w|)$, this
gives~\eqref{eq:noninner}. Put $N_{\varphi_0}(\zeta)=\log(1/|\zeta|)$. Applying \eqref{eq:noninner}
at the points $u$ with $\varphi_n(u)=\zeta$ and~summing, we obtain from~\eqref{eq:compose}
with~$\eta=\varphi_n$
\[
N_{\varphi_{n+1}}(\zeta)+\frac{1-\|\varphi\|_2^2}2\sum_{\varphi_n(u)=\zeta}\frac{1-|u|}{1+|u|}\le N_{\varphi_n}(\zeta),
\qquad n\ge0.
\]
Summing over $0\le n\le M$ and~letting $M\to\infty$ gives the last assertion.
\end{proof}

\medskip

Since $(1-|w|)/(1+|w|)\sim\frac12\log(1/|w|)$ as $|w|\to1$, \eqref{eq:noninner} gives
\[
\limsup_{|w|\to1}N_\varphi(w)/\log(1/|w|)\le\frac14(3+\|\varphi\|_2^2)<1.
\]
A~bound of this type, with an
unspecified factor less than~$1$, is due to Shapiro \cite[Theorem~3.2]{Sh3}.

\medskip
For $F\in H^2$ and~$z\in\D$ let
\begin{equation}\label{eq:Pi}
\Pi_zF=\Bigl(P\bigl[|F^*|^2\bigr](z)\Bigr)^{1/2}=\Bigl(\int_\T\frac{1-|z|^2}{|\zeta-z|^2}\,|F^*(\zeta)|^2\,dm(\zeta)\Bigr)^{1/2},
\end{equation}
where $P$ denotes the Poisson integral. Then $\Pi_z$ is a~seminorm on $H^2$, and~by Harnack's
inequality
\begin{equation}\label{eq:harnack}
\Pi_zF\le\Bigl(\frac{1+|z|}{1-|z|}\Bigr)^{1/2}\|F\|,\qquad F\in H^2,\ z\in\D.
\end{equation}
Since $P[|F^*|^2]$ is the least harmonic majorant of~$|F|^2$, we have
$\Pi_z(F\circ\varphi)\le\Pi_{\varphi(z)}F$ for every analytic~$\varphi\colon\D\to\D$.

\begin{lemma}\label{lem:level}
Let $\varphi\colon\D\to\D$ be analytic with $\varphi(0)=0$, let $F\in H^2$ and~$0<R<1$, and~let $H$ be
a~non-negative harmonic function on $\D$ such that $(\Pi_zF)^2\le H(z)$ whenever~$|\varphi(z)|=R$.
Then
\begin{equation}\label{eq:level}
\|F\|^2\le H(0)+\int_{\{|\varphi^*|\le R\}}|F^*|^2\,dm.
\end{equation}
\end{lemma}

\begin{proof}
The function equal to $(P[|F^*|^2]-H)_+$ on $\{|\varphi|<R\}$ and~to $0$ on the rest
of~$\D$ is subharmonic, since $P[|F^*|^2]-H\le0$ on~$\{|\varphi|=R\}$. Its value at $0$ is at least
$\|F\|^2-H(0)$, and~it does not exceed $P[|F^*|^2]$ on~$\{|\varphi|<R\}$. Apply the sub-mean value
inequality at $0$ on circles of radius $s$, and~let~$s\uparrow1$. The Poisson integrals converge
in $L^1$ to $|F^*|^2$, so their integrals over $\{|\varphi(s\,\cdot)|<R\}$ differ from those of
$|F^*|^2$ by at most $\int_\T\bigl|P[|F^*|^2](s\,\cdot)-|F^*|^2\bigr|\,dm\to0$, and~the upper limit
of the indicator functions of $\{|\varphi(s\,\cdot)|<R\}$ is at most $\mathbf1_{\{|\varphi^*|\le R\}}$
almost everywhere.
\end{proof}

\begin{lemma}\label{lem:boundary}
Let $0<t<1$. If~$\varphi\colon\D\to\D$ is analytic with $\varphi(0)=0$, then
\[
m\bigl\{|\varphi^*|\ge t\bigr\}\ge\frac{1-t}{2(3+t)}\,\ess{C_\varphi}^2.
\]
\end{lemma}

\begin{proof}
Let $R=(1+t)/2$, let $E=\{|\varphi^*|\ge t\}$, and~let $\mathbf1_E$ be the indicator function
of~$E$. By subharmonicity,
\[
(|\varphi|-t)_+\le(1-t)P[\mathbf1_E],
\]
so $P[\mathbf1_E]\ge\frac12$ on~$\{|\varphi|=R\}$.
If~$\|f\|\le1$ and~$F=f\circ\varphi$, then
\[
(\Pi_zF)^2\le(\Pi_{\varphi(z)}f)^2\le(1+R)/(1-R)=(3+t)/(1-t)
\]
there, so Lemma~\ref{lem:level} applies with $H=2(3+t)(1-t)^{-1}P[\mathbf1_E]$. If~moreover
$f\in z^qH^2$, then $|f(w)|\le|w|^q(1-|w|^2)^{-1/2}$ for $w\in\D$, so the integral
in~\eqref{eq:level} is at most $R^{2q}/(1-R^2)$. Hence
\[
\|C_\varphi|_{z^qH^2}\|^2\le2(3+t)(1-t)^{-1}m(E)+R^{2q}/(1-R^2),
\]
and~\eqref{eq:essnorm} gives the
assertion.
\end{proof}

\begin{lemma}\label{lem:mean}
There is an absolute constant $c_0>0$ such that, if~$\varphi\colon\D\to\D$ is analytic
with~$\varphi(0)=0$ and~$0<r\le2^{-1/2}$, then
\[
\frac1{2\pi}\int_0^{2\pi}N_\varphi(re^{i\theta})\,d\theta\ge c_0\,\ess{C_\varphi}^2.
\]
\end{lemma}

\begin{proof}
Since $\log^+(x/r)\ge\log(3/(4r))\ge\log(3/(2\sqrt2))$ for $x\ge\frac34$, this follows from
Lemma~\ref{lem:jensenmean} and~Lemma~\ref{lem:boundary} with~$t=\frac34$, with
$c_0=\frac1{30}\log\frac3{2\sqrt2}$.
\end{proof}

\begin{lemma}\label{lem:minnorm}
Let $B$ be a~non-constant Blaschke product with simple zeros and~$B(0)\ne0$,
and~$M_B:=\cspa\{K_w:B(w)=0\}$. Then $S:=P_{M_B}1/\|P_{M_B}1\|^2$ satisfies
\[
\langle S,1\rangle=1,\qquad\|S\|=\bigl(1-|B(0)|^2\bigr)^{-1/2},
\]
and~$S$ has the least norm among all $x\in M_B$ with~$\langle x,1\rangle=1$. If~$\varphi\colon\D\to\D$
is analytic and~$\varphi(w)=\zeta$ whenever $B(w)=0$, then $C_\varphi^*x=\langle x,1\rangle K_\zeta$
for $x\in M_B$; in particular~$C_\varphi^*S=K_\zeta$.
\end{lemma}

\begin{proof}
Since $M_B^\perp=BH^2$ and~the orthogonal projection of $1$ onto $BH^2$ is~$\overline{B(0)}B$,
we have $P_{M_B}1=1-\overline{B(0)}B$, hence
\[
\|P_{M_B}1\|^2=1-|B(0)|^2,\qquad\langle S,1\rangle=\frac{\langle P_{M_B}1,1\rangle}{\|P_{M_B}1\|^2}=1,
\qquad\|S\|=\|P_{M_B}1\|^{-1}.
\] If~$x\in M_B$ and~$\langle x,1\rangle=1$, then
$1=\langle x,P_{M_B}1\rangle\le\|x\|\,\|P_{M_B}1\|$, so~$\|x\|\ge\|S\|$. For the last assertion,
both sides are linear and~continuous in $x$, and~they agree on the kernels $K_w$ with $B(w)=0$, by
\eqref{eq:adjoint} and~$\langle K_w,1\rangle=1$.
\end{proof}

\subsection{Models for iteration}\label{sec:models}
The functions used in Sections~\ref{sec:boundary} and~\ref{sec:zero} come from the models for
iteration, which we now recall.

\medskip
Let $\HP=\{W:\Rea W>0\}$ be the right half-plane, and~let $\varphi$ be an analytic self-map of $\D$ which is not
an automorphism, with $\varphi'(p)\ne0$ if~$\varphi$ has a~fixed point $p\in\D$. By a~theorem of
Cowen \cite[Theorem~3.2 and~the Corollary on p.~81]{Co81}, see also
\cite[Theorem~2.53 and~pp.~70--71]{CM}, there are a~domain $\mathcal U$, which is either the plane
or~a~half-plane, a~linear fractional automorphism $\Phi$ of $\mathcal U$ and~an analytic map
$h\colon\D\to\mathcal U$ such that $h\circ\varphi=\Phi\circ h$. Consequently
\[
h\circ\varphi_n=\Phi_n\circ h,\qquad n\ge1,
\]
that is, the iterates of $\varphi$ are modelled by the iterates of the linear fractional
map~$\Phi$.

\medskip
After a~linear fractional change of variable in~$\mathcal U$, exactly one of the following four cases
occurs. If~$\varphi$ has a~fixed point $p\in\D$, then
\[
\mathcal U=\C,\qquad\Phi_n(W)=\varphi'(p)^nW,
\]
and~$h$ is the Koenigs function of Remark~\ref{rem:formula} after conjugation
by~$\alpha_p$, see~\eqref{eq:alpha}. If~$\varphi$ is of hyperbolic type, then
\[
\mathcal U=\HP,\qquad\Phi_n(W)=s^nW.
\]
If~$\varphi$ is of parabolic type with positive hyperbolic step, then $\mathcal U$ is the upper
half-plane $\{W:\Ima W>0\}$ and
\[
\Phi_n(W)=W+n\varsigma,\qquad\varsigma\in\{1,-1\}.
\]
Finally, if~$\varphi$ is of parabolic type with zero hyperbolic step, then
\[
\mathcal U=\C,\qquad\Phi_n(W)=W+n.
\]
In the terminology of \cite[pp.~70--71]{CM} these are the plane/dilation, half-plane/dilation,
half-plane/translation and~plane/translation cases; the characterisation of the third case by the
hyperbolic step is \cite[Proposition~4.9]{Co83}.

\medskip
In the fourth case $h\circ\varphi=h+1$, and~we use a~more precise form of the model, also due
to Cowen. Note that, by the Schwarz--Pick lemma, the numbers $\rho(\varphi_n(z),\varphi_{n+1}(z))$ decrease in~$n$,
so $\varphi$ has zero hyperbolic step if~and~only if~they tend to~$0$. A~\emph{fundamental
set} for $\varphi$ is a~simply connected domain $V\subset\D$ with $\varphi(V)\subset V$ such that
every compact subset of $\D$ is mapped into $V$ by some iterate of~$\varphi$ \cite[p.~70]{Co81};
fundamental sets for the translation $\zeta\mapsto\zeta+1$ of $\C$ are defined in the same way.
Cowen's theorem \cite[Theorem~3.2]{Co81} gives the following form of the model; see
\cite[Section~9.3]{BCD} for continuous semigroups.

\medskip
\emph{Let $\varphi$ be of parabolic type with zero hyperbolic step. There are an analytic function
$h\colon\D\to\C$ and~a~fundamental set $V$ for $\varphi$ such that}
\begin{equation}\label{eq:model}
h\circ\varphi=h+1,
\end{equation}
\emph{$h$ is univalent on~$V$, and~$h(V)$ is a~fundamental set for the translation of $\C$ by~$1$.}

\medskip
The function $h$ is determined by $\varphi$ up to an additive constant \cite[Theorem~3.2]{Co81}.
It is the \emph{Koenigs function} of~$\varphi$, and~$\Omega=h(\D)$ is its \emph{Koenigs domain},
determined up to translation; this is the terminology of \cite[Section~9.3]{BCD} for continuous
semigroups. From Section~\ref{sec:eigen} on we normalize $h$ by~$h(0)=0$. Since $h(V)$ is
a~fundamental set,
\[
h(V)+1\subset h(V),\qquad\bigcup_{n\ge0}\bigl(h(V)-n\bigr)=\C,
\]
and~since $\Omega+1=h(\varphi(\D))$, also
\begin{equation}\label{eq:Omega}
\Omega+1\subset\Omega,\qquad\bigcup_{n\ge0}(\Omega-n)=\C.
\end{equation}
If~$\varphi$ is univalent, then so is~$h$: if~$h(z)=h(w)$, then $\varphi_n(z)$ and~$\varphi_n(w)$ lie
in $V$ for large~$n$ and~have the same image under~$h$, so $\varphi_n(z)=\varphi_n(w)$ and~$z=w$.
In this case
\[
\varphi=h^{-1}\circ(h+1).
\]
The symbol has no periodic points in $\D$, since its iterates converge to~$\omega\in\T$.

\begin{lemma}\label{lem:koenigs}
Let $\Omega\ne\C$ be a~simply connected domain with $\Omega+1\subset\Omega$
and~$\bigcup_{n\ge0}(\Omega-n)=\C$, and~let $h$ be a~conformal map of $\D$ onto~$\Omega$. Then
$\varphi=h^{-1}\circ(h+1)$ is a~univalent self-map of~$\D$ of parabolic type with zero hyperbolic
step, with Koenigs function $h$ and~Koenigs domain~$\Omega$.
\end{lemma}

\begin{proof}
A~compact set $K\subset\C$ is covered by the increasing open sets $\Omega-n$, so $K+n\subset\Omega$
for some $n$, and~then for all larger~$n$. Hence $\Omega$ is a~fundamental set for the translation
by~$1$, $V=\D$ is a~fundamental set for~$\varphi$, and~the distance from $\zeta+n$ to
$\partial\Omega$ tends to infinity with $n$ for every $\zeta\in\Omega$. By the Schwarz--Pick
lemma for~$h^{-1}$, $\rho(\varphi_n(z),\varphi_{n+1}(z))\to0$ for every $z\in\D$. The equation
$h\circ\varphi=h+1$ excludes fixed points of $\varphi$ in $\D$, and~$\varphi$ is not an automorphism,
because the pseudo-hyperbolic step of an automorphism without fixed points in $\D$ is constant
and~positive. By \cite[Proposition~4.2]{Co83}, the orbits of a~symbol with $\varphi'(\omega)<1$ are
interpolating sequences. Such sequences are separated in the pseudo-hyperbolic distance,
so~$\varphi'(\omega)=1$. Hence $\varphi$ is of parabolic type with zero hyperbolic step, and~$h$ is
its Koenigs function by the uniqueness part of \cite[Theorem~3.2]{Co81}.
\end{proof}

\section{Proof of Theorem~A}\label{sec:proof}

In this section we construct the approximate eigenvectors of $\Cs$ (Theorem~\ref{thm:approx})
and~derive Theorem~A. Lemma~\ref{lem:orbits} contains the
estimates for the orbits of $\varphi$ used in the construction. All constants in the construction are explicit, but their values play no role: what matters is that they do not depend on the integers $L$ and~$\ell$ in the proof of Theorem~\ref{thm:approx}, which are chosen at the end.

\medskip
Throughout this section, unless otherwise stated, we assume that $\varphi(0)=0$
and~$|\varphi'(0)|<1$, and~we write
\[
g(r):=\frac{r+|\varphi'(0)|}{1+|\varphi'(0)|\,r},\qquad 0\le r\le1.
\]
For $q\ge1$ let $\mathcal P_q:=\spa\{1,z,\dots,z^{q-1}\}$ and~let $P_q$ be the orthogonal projection
onto~$\mathcal P_q$. Then~$\|(I-P_q)K_w\|=|w|^q(1-|w|^2)^{-1/2}$.

\begin{lemma}\label{lem:orbits}
Let $\varphi$ be an analytic self-map of~$\D$ with $\varphi(0)=0$ which is not a~rotation, and~let
$g(r)=(r+|\varphi'(0)|)/(1+|\varphi'(0)|\,r)$ for $0\le r\le1$.
\begin{enumerate}[label=\textup{(\alph*)}]
\item $|\varphi(z)|\le|z|\,g(|z|)$ for~$z\in\D$.
\item The function $r\mapsto r\,g(r)$ is strictly increasing on $[0,1]$, and~there is a~unique
$\beta\in(\frac12,1)$ with~$\beta g(\beta)=\frac12$. Moreover~$\beta\le2^{-1/2}$.
\item If~$0<r<1$ and~$|z|\le r$, then $|\varphi_s(z)|\le|z|\,g(r)^s$ for~$s\ge0$.
\end{enumerate}
\end{lemma}

\begin{proof}
(a) By the Schwarz lemma the function $\varphi(z)/z$, with value $\varphi'(0)$ at~$0$, maps $\D$
into $\overline{\D}$, and~into $\D$ because $\varphi$ is not a~rotation. So the Schwarz--Pick lemma
gives $\rho(\varphi(z)/z,\varphi'(0))\le|z|$ for $z\ne0$, hence~$|\varphi(z)|\le|z|\,g(|z|)$.

\medskip
(b) The function $g$ is positive on $(0,1]$ and~increasing, since
$g'(r)=(1-|\varphi'(0)|^2)/(1+|\varphi'(0)|r)^2>0$. Moreover
\[
\frac12g(\frac12)=(1+2|\varphi'(0)|)/(2(2+|\varphi'(0)|))<\frac12
\]
and~$g(1)=1$. Since $g(r)\ge r$,
we have~$2^{-1/2}g(2^{-1/2})\ge\frac12$.

\medskip
(c) By (a), $|\varphi(u)|\le|u|\,g(|u|)\le|u|\,g(r)$ for $|u|\le r$, and~$g(r)<1$; iterate.
\end{proof}

\begin{theorem}\label{thm:approx}
Let $\varphi(0)=0$ and~$|\varphi'(0)|<1$, and~suppose that $\varphi$ is not inner and~that~$\re(\Cp)>0$.
Let $0<|\lambda|<\re(\Cp)$ with $\lambda\ne\varphi'(0)^j$ for~$j\ge1$. Then for every
$d\ge1$ and~$\varepsilon>0$ there is a~$d$-dimensional subspace $\mathcal M\subset H^2$ with
\[
\|(\Cs-\bar\lambda)v\|\le\varepsilon\|v\|,\qquad v\in\mathcal M.
\]
Consequently $\Cp-\lambda$ is not lower semi-Fredholm.
\end{theorem}

\begin{proof}
The map $\varphi$ is not constant, since otherwise $\Cp$ would have rank one and~$\re(\Cp)=0$,
and~it is not a~rotation. By \ref{F1}, $\ess{C_{\varphi_\ell}}=\ess{\Cp^\ell}\ge\re(\Cp)^\ell$ for $\ell\ge1$,
and~$|\lambda|<\re(\Cp)\le\ess{\Cp}\le\|\Cp\|=1$. By Lemma~\ref{lem:noninner},
$\|\varphi\|_2<1$. Let $\beta$ be as in Lemma~\ref{lem:orbits}(b).

\medskip
We first fix the parameters of the construction. Fix radii $\frac12=r_1<r_2<\dots<r_d<\beta$, and~put
\[
\eta:=g(r_d)<1,\qquad\delta:=\min\Bigl\{\rho(r_d,\beta),\min_{i\ne j}\rho(r_i,r_j)\Bigr\},
\]
\[
C:=\exp\Bigl(\frac4{\delta^2(1-\|\varphi\|_2^2)}\,\frac{1+r_d}{1-r_d}\,\sum_{j=1}^d\log\frac1{r_j}\Bigr),
\]
where the inner minimum is absent if~$d=1$. Since $\eta<1$ and~$2r_d\eta=2r_dg(r_d)<2\beta g(\beta)=1$,
we can fix an integer $q\ge1$ with
\begin{equation}\label{eq:q}
\eta^q<|\lambda|\qquad\text{and}\qquad2dC(2r_d\eta)^q\le|\lambda|-\eta^q.
\end{equation}
The integers $L,\ell\ge1$ are arbitrary; they are chosen large at the end of the proof.
By Lemma~\ref{lem:point}(b), the space $\mathcal P_q$ is invariant under~$\Cs-\bar\lambda$, and~the
matrix of the restriction $G$ of $\Cs-\bar\lambda$ to $\mathcal P_q$ in the basis
$1,z,\dots,z^{q-1}$ is upper triangular with diagonal entries $1-\bar\lambda$
and~$\overline{\varphi'(0)}^{\,j}-\bar\lambda$, $1\le j<q$. These are non-zero, since $|\lambda|<1$
and~$\lambda\ne\varphi'(0)^j$, so $G$ is invertible.

\medskip
Next we choose the points from which the orbits are started. Fix~$i\le d$. Since $r_i<\beta\le2^{-1/2}$,
Lemma~\ref{lem:mean}, applied to $\varphi_\ell$, shows that the mean of $N_{\varphi_\ell}$ over the circle
$|w|=r_i$ is at least $c_0\ess{C_{\varphi_\ell}}^2\ge c_0\re(\Cp)^{2\ell}$. Hence the set
$\{\theta:N_{\varphi_\ell}(r_ie^{i\theta})\ge c_0\re(\Cp)^{2\ell}\}$, which is
measurable by the proof of Lemma~\ref{lem:jensenmean}, has positive measure. Since
$\varphi_\ell$ has countably many critical values, there is a~regular value $\zeta_i$ of $\varphi_\ell$
with $|\zeta_i|=r_i$ and~$N_{\varphi_\ell}(\zeta_i)\ge c_0\re(\Cp)^{2\ell}$.

\medskip
We now define the vectors. The set $\varphi_\ell^{-1}(\zeta_i)$ is the zero set of the bounded function
$\varphi_\ell-\zeta_i$, a~non-empty Blaschke sequence of distinct points not containing~$0$. Since
these zeros are simple,
\[
\prod_{w\in\varphi_\ell^{-1}(\zeta_i)}|w|=e^{-N_{\varphi_\ell}(\zeta_i)},
\]
and~$N_{\varphi_\ell}(\zeta_i)\le\log2$ by \eqref{eq:littlewood}. Let $S^{(i)}_\ell$ be the vector $S$
of Lemma~\ref{lem:minnorm} for the Blaschke product $B$ with simple zeros at the points
of~$\varphi_\ell^{-1}(\zeta_i)$, so that $|B(0)|=e^{-N_{\varphi_\ell}(\zeta_i)}$, and~with $\varphi_\ell$ in
place of~$\varphi$. Since $1-e^{-2x}\ge x$
on~$[0,\log2]$,
\begin{equation}\label{eq:SJ}
\|S^{(i)}_\ell\|\le N_{\varphi_\ell}(\zeta_i)^{-1/2}\le c_0^{-1/2}\,\re(\Cp)^{-\ell}.
\end{equation}
Put $S^{(i)}_k:=(\Cs)^{\ell-k}S^{(i)}_\ell$ for~$0\le k\le \ell$. By Lemma~\ref{lem:minnorm}
and~\eqref{eq:adjoint}, $S^{(i)}_0=K_{\zeta_i}$, $\Cs S^{(i)}_k=S^{(i)}_{k-1}$ for $1\le k\le \ell$,
and~$S^{(i)}_k$ lies in the closed span of the kernels $K_u$ with~$\varphi_k(u)=\zeta_i$. Let
$w_i:=\varphi_{L+1}(\zeta_i)$ and~define
\[
v_i:=\sum_{k=0}^\ell\bar\lambda^kS^{(i)}_k+\sum_{s=1}^L\bar\lambda^{-s}K_{\varphi_s(\zeta_i)}
-\bar\lambda^{-L}G^{-1}P_qK_{w_i}.
\]
By \eqref{eq:adjoint},
\[
(\Cs-\bar\lambda)\sum_{k=0}^\ell\bar\lambda^kS^{(i)}_k=K_{\varphi(\zeta_i)}-\bar\lambda^{\ell+1}S^{(i)}_\ell,
\qquad
(\Cs-\bar\lambda)\sum_{s=1}^L\bar\lambda^{-s}K_{\varphi_s(\zeta_i)}
=\bar\lambda^{-L}K_{w_i}-K_{\varphi(\zeta_i)},
\]
and~$(\Cs-\bar\lambda)G^{-1}P_qK_{w_i}=P_qK_{w_i}$. Hence
\[
(\Cs-\bar\lambda)v_i=\bar\lambda^{-L}(I-P_q)K_{w_i}-\bar\lambda^{\ell+1}S^{(i)}_\ell.
\]
By Lemma~\ref{lem:orbits}(c), $|w_i|\le r_d\eta^{L+1}\le r_d$, so
\[
|\lambda|^{-L}\|(I-P_q)K_{w_i}\|\le(1-r_d^2)^{-1/2}(\eta^q/|\lambda|)^L.
\]
With \eqref{eq:SJ}
and~$|\lambda|<1$,
\begin{equation}\label{eq:Tv}
\|(\Cs-\bar\lambda)v_i\|\le\varepsilon_{L,\ell}:=(1-r_d^2)^{-1/2}\Bigl(\frac{\eta^q}{|\lambda|}\Bigr)^L
+c_0^{-1/2}\Bigl(\frac{|\lambda|}{\re(\Cp)}\Bigr)^\ell.
\end{equation}

\medskip
The linear independence of these vectors, with a~bound independent of $L$ and~$\ell$, is shown with bounded interpolating functions. Let $Z$ be the set of all $u\in\D$ with $\varphi_k(u)=\zeta_j$ for some
$1\le k\le \ell$ and~$1\le j\le d$. For such $u$, Lemma~\ref{lem:orbits}(a) gives
\[
|\varphi_{k-1}(u)|\,g(|\varphi_{k-1}(u)|)\ge|\varphi_k(u)|\ge\frac12=\beta g(\beta),
\]
so
$|u|\ge|\varphi_{k-1}(u)|\ge\beta$ by Lemma~\ref{lem:orbits}(b). In particular $Z$ contains
none of the points~$\zeta_j$.

\medskip
Let $B_i$ be the Blaschke product with simple zeros at the points of~$Z\cup\{\zeta_j:j\ne i\}$.
By Lemma~\ref{lem:noninner}, the sum of $(1-|u|)/(1+|u|)$ over these zeros is at most
$2(1-\|\varphi\|_2^2)^{-1}\sum_j\log(1/r_j)$.
Each zero $u$ satisfies $\rho(\zeta_i,u)\ge\delta$, because $\rho(\zeta_i,u)\ge\rho(r_d,\beta)$
for $u\in Z$ and~$\rho(\zeta_i,\zeta_j)\ge\rho(r_i,r_j)$. Since $-\log x\le(1-x)/x$
and~$|1-\bar\zeta_iu|\ge1-r_i$,
\[
-\log\rho(\zeta_i,u)^2\le\frac{1-\rho(\zeta_i,u)^2}{\delta^2}
\le\frac{1+r_i}{\delta^2(1-r_i)}\,(1-|u|^2)\le\frac4{\delta^2}\,\frac{1+r_d}{1-r_d}\,\frac{1-|u|}{1+|u|}.
\]
Hence~$|B_i(\zeta_i)|\ge1/C$. Put
$f_i(z):=(z/\zeta_i)^qB_i(z)/B_i(\zeta_i)$. Then $\|f_i\|_\infty\le2^qC$,
$f_i(\zeta_j)=\delta_{ij}$, $f_i=0$ on $Z$, $|f_i(z)|\le C(2|z|)^q$, and~$f_i$ has a~zero of
order at least $q$ at $0$, so~$f_i\perp\mathcal P_q$. Neither $q$ nor~$C$ depends on $L$ or~$\ell$.

\medskip
These functions give a~lower bound for the norms of the elements of the span of $v_1,\dots,v_d$. Since $f_i$ vanishes on $Z$, $\langle f_i,S^{(j)}_k\rangle=0$ for
$1\le k\le \ell$, and~$\langle f_i,S^{(j)}_0\rangle=f_i(\zeta_j)=\delta_{ij}$. Since
$G^{-1}P_qK_{w_j}\in\mathcal P_q$, it is orthogonal to~$f_i$. Hence
\[
\langle f_i,v_j\rangle=\delta_{ij}+\sum_{s=1}^L\lambda^{-s}f_i(\varphi_s(\zeta_j)).
\]
For $s\ge1$, Lemma~\ref{lem:orbits}(c) gives $|\varphi_s(\zeta_j)|\le r_d\eta^s$, so
\[
|f_i(\varphi_s(\zeta_j))|\le C(2r_d\eta)^q\eta^{q(s-1)},
\]
and~by \eqref{eq:q} the sum has modulus at
most
\[
C(2r_d\eta)^q\sum_{s\ge1}|\lambda|^{-s}\eta^{q(s-1)}=\frac{C(2r_d\eta)^q}{|\lambda|-\eta^q}\le\frac1{2d}.
\]

\medskip
Let $v=\sum_j\gamma_jv_j$ and~choose $i$ with~$|\gamma_i|=\max_j|\gamma_j|$. Then
\[
|\langle f_i,v\rangle|\ge|\gamma_i|-d\max_j|\gamma_j|/(2d)=\frac12|\gamma_i|,
\]
and~$\|f_i\|\le\|f_i\|_\infty\le2^qC$ gives
\[
\|v\|\ge\frac{\max_j|\gamma_j|}{2^{q+1}C}.
\]
So $v_1,\dots,v_d$ are linearly independent. Let $\mathcal M$ be their span. By \eqref{eq:Tv},
\[
\|(\Cs-\bar\lambda)v\|\le d\max_j|\gamma_j|\,\varepsilon_{L,\ell}\le d2^{q+1}C\varepsilon_{L,\ell}\|v\|,
\qquad v\in\mathcal M.
\]

\medskip
Since $\eta^q<|\lambda|<\re(\Cp)$, we have $\varepsilon_{L,\ell}\to0$ as $L,\ell\to\infty$, so we can
choose $L$ and~$\ell$ with~$d2^{q+1}C\varepsilon_{L,\ell}\le\varepsilon$.

\medskip
Finally, we show that $\Cp-\lambda$ is not lower semi-Fredholm. Arguing by contradiction, assume
that it is. Then $\Cs-\bar\lambda$ is upper semi-Fredholm by \ref{F2}. Let $c$ be as in \ref{F3},
and~take a~subspace $\mathcal M$ as above with $d=\dim\ker(\Cs-\bar\lambda)+1$ and~$\varepsilon<c$.
Then $\mathcal M$ contains a~non-zero $x\perp\ker(\Cs-\bar\lambda)$, and
\[
c\|x\|\le\|(\Cs-\bar\lambda)x\|\le\varepsilon\|x\|,
\]
which is impossible since $\varepsilon<c$.
\end{proof}

\begin{proof}[Proof of Theorem~A]
If~$\varphi$ is constant, $\varphi\equiv p$, then $\Cp f=f(p)1$ has rank one. So
$\se(\Cp)=\sw(\Cp)=\{0\}$, $\Cp$ is not lower semi-Fredholm, $\re(\Cp)=0$
and~$\sigma(\Cp)=\{0,1\}$, which is the assertion since~$\varphi'(p)=0$.

\medskip
Let $\varphi$ be non-constant, and~let $\alpha_p$ be as in~\eqref{eq:alpha}. Then
$\psi:=\alpha_p\circ\varphi\circ\alpha_p$ satisfies $\psi(0)=0$
and~$\psi'(0)=\varphi'(p)$, and~$C_\psi=C_{\alpha_p}\Cp C_{\alpha_p}$ with
$C_{\alpha_p}^{-1}=C_{\alpha_p}$. So $C_\psi-\lambda$ and~$\Cp-\lambda$ are similar for
every~$\lambda$; in particular $C_\psi$ and~$\Cp$ have the same spectrum, essential spectrum,
Weyl spectrum and~essential spectral radius, and~$C_\psi-\lambda$ is lower semi-Fredholm
if~and~only if~$\Cp-\lambda$ is. The map $\psi$ is not an automorphism, hence not a~rotation,
and~$|\varphi'(p)|<1$ by the Schwarz lemma. It suffices to prove the theorem for $\psi$; we write
$\varphi$ for $\psi$ and~assume~$\varphi(0)=0$.

\medskip
If~$\varphi$ is inner, Proposition~\ref{prop:inner} gives (i) with $\re(\Cp)=1$,
and~(ii) because~$|\varphi'(0)|<1$. So let $\varphi$ be not inner. If~$\re(\Cp)=0$, then
$\se(\Cp)=\{0\}$ by \ref{F1}, so $\Cp$ is not Fredholm, and~by Lemma~\ref{lem:point}(c) it is not
lower semi-Fredholm. If~$\re(\Cp)>0$, the set of $\lambda$ with
$0<|\lambda|<\re(\Cp)$ and~$\lambda\ne\varphi'(0)^j$ for $j\ge1$ is dense
in~$\{\lambda:|\lambda|\le\re(\Cp)\}$. By Theorem~\ref{thm:approx}, $\Cp-\lambda$ is not lower
semi-Fredholm for $\lambda$ in this set, hence by \ref{F1} for every $\lambda$ with
$|\lambda|\le\re(\Cp)$, and~
\[
\{\lambda:|\lambda|\le\re(\Cp)\}\subset\se(\Cp)\subset\{\lambda:|\lambda|\le\re(\Cp)\}.
\]

\medskip
In both cases $\C\setminus\se(\Cp)$ is connected and~unbounded, so the index vanishes on it by
\ref{F4}, and~$\sw(\Cp)=\se(\Cp)$. This proves (i).

\medskip
By \ref{F5} and~Lemma~\ref{lem:point}(a),
$\sigma(\Cp)\subset\se(\Cp)\cup\{\varphi'(0)^n:n\ge1\}\cup\{1\}$. The reverse inclusion follows
from Lemma~\ref{lem:point}(b) and~$\Cp1=1$. This proves (ii).
\end{proof}

\section{A formula for the essential spectral radius}\label{sec:formula}

In this section the essential spectral radius of $\Cp$ is expressed through the boundary values
of the iterates of~$\varphi$. Theorem~B treats symbols that fix the origin,
and~Corollary~\ref{cor:formula} gives the formula for a~general fixed point.

\begin{proof}[Proof of Theorem~B]
Fix $0<t<1$, and~let $E_n:=\{|\varphi_n^*|\ge t\}\subset\T$.

\medskip
We first prove the lower bound. By Lemma~\ref{lem:boundary}, $m(E_n)\ge(1-t)\ess{C_{\varphi_n}}^2/(2(3+t))$,
and~by
\ref{F1}, $\ess{C_{\varphi_n}}\ge\re(\Cp)^n$. Hence $\liminf_nm(E_n)^{1/(2n)}\ge\re(\Cp)$.

\medskip
For the upper bound, let $T_q$, $q\ge1$, be the restriction of $\Cp$ to the invariant
subspace $z^qH^2$. In the decomposition $H^2=\mathcal P_q\oplus z^qH^2$, the operator
$\Cp-(0\oplus T_q)=\Cp P_q$ has rank at most~$q$, so $\se(T_q)=\se(\Cp)$.
By \ref{F4} and~\ref{F5}, every point of $\sigma(T_q)$ outside the closed disc of
radius~$\re(\Cp)$ is an eigenvalue of~$T_q$. If~$f$ is a~corresponding eigenfunction and~$k$
is its order of vanishing at~$0$, then $k\ge q$ and~comparison of the coefficients of $z^k$
gives the eigenvalue $\varphi'(0)^k$. Now
\[
t^{2q}m(E_n)\le\int_\T|\varphi_n^*|^{2q}\,dm
=\|T_q^n z^q\|^2\le\|T_q^n\|^2.
\]
Taking $(2n)$-th roots and~using the spectral radius formula for fixed~$q$, we obtain
\[
\limsup_{n\to\infty}m(E_n)^{1/(2n)}
\le r(T_q)\le\max\{\re(\Cp),|\varphi'(0)|^q\}.
\]
Letting $q\to\infty$ proves the upper bound.
\end{proof}

\medskip

In Theorem~B the fixed point has to be the origin: for $\varphi(z)=p+(z-p)/4$
with $p$ real and~$t<p<1$, $\Cp$ is compact, but~$|\varphi_n^*|\ge t$ on $\T$ for large~$n$. For
a~general fixed point the threshold has to be measured in the pseudo-hyperbolic distance.

\begin{corollary}\label{cor:formula}
Let $\varphi$ be an analytic self-map of~$\D$, not an automorphism, with a~fixed point $p\in\D$,
and~let $\varphi_n^*$ be the radial limit function of the $n$-th iterate~$\varphi_n$. Then the
essential spectral radius of $\Cp$ on $H^2$ satisfies, for every $0<t<1$,
\[
\re(\Cp)=\lim_{n\to\infty}m(F_n)^{1/(2n)},\qquad
F_n=\bigl\{\xi\in\T:\rho(\varphi_n^*(\xi),p)\ge t\bigr\},
\]
where $m$ is normalized Lebesgue measure on~$\T$ and~$\rho$ the pseudo-hyperbolic distance.
\end{corollary}

\begin{proof}
If~$\varphi$ is constant, both sides vanish. Otherwise let
$\psi=\alpha_p\circ\varphi\circ\alpha_p$ be as in the proof of Theorem~A, so that
$\psi_n=\alpha_p\circ\varphi_n\circ\alpha_p$ and~$\re(C_\psi)=\re(\Cp)$. For $\xi\in\T$,
$\alpha_p(r\xi)$ approaches $\alpha_p(\xi)$ non-tangentially as $r\uparrow1$. By Fatou's
theorem $\varphi_n$ has non-tangential limit $\varphi_n^*$ almost everywhere on~$\T$.
Since $\alpha_p$ preserves null sets on~$\T$ and~is its own inverse, it follows that
$|\psi_n^*|=\rho(\varphi_n^*\circ\alpha_p,p)$ almost everywhere on~$\T$.
Hence $\{|\psi_n^*|\ge t\}=\alpha_p(F_n)$ up to a~null set, where
$F_n$ is the set in the statement. On $\T$, $|\alpha_p'|$ lies between $(1-|p|)/(1+|p|)$
and~$(1+|p|)/(1-|p|)$, so $m(\alpha_p(F_n))$ and~$m(F_n)$ are comparable with constants independent
of~$n$. Apply Theorem~B to~$\psi$.
\end{proof}

\begin{remark}\label{rem:formula}
Let $\varphi(0)=0$ and~$|\varphi'(0)|<1$, let $0<t<1$, and~let $E_n$ be as in the proof of
Theorem~B. Since
\[
\|\varphi_n\|_1=\int_\T|\varphi_n^*|\,dm\ge t\,m(E_n),
\]
the lower bound there gives
\[
\liminf_{n\to\infty}\|\varphi_n\|_1^{1/(2n)}\ge\re(\Cp),
\]
which is \cite[Lemma~2]{GGM}. For a~super-attracting fixed point at $0$, Gallardo-Guti\'errez and~Matache
\cite[Theorem~3]{GGM} express the spectral radius of $\Cp$ on the space $zH^2$ by means of
$\limsup_n\|\varphi_n\|_2^{1/n}$.

\medskip
If~moreover~$\varphi'(0)\ne0$, let $h$ be the Koenigs function of
$\varphi$, normalised by $h'(0)=1$. Then $h\circ\varphi=\varphi'(0)h$
\cite[Chapter~6]{Sh2}, and~hence $h\circ\varphi_n=\varphi'(0)^nh$ for~$n\ge1$. Put
\[
\mathfrak h(h)=\sup\{s>0:h\in H^s\},
\]
the Hardy number of~$h$, with $\mathfrak h(h)=0$ if~$h$ lies in no~$H^s$. Poggi-Corradini's theorem \cite[(1.5)]{PC} gives
\[
\re(\Cp)=|\varphi'(0)|^{\mathfrak h(h)/2},
\]
with the convention~$|\varphi'(0)|^\infty=0$. Theorem~B expresses $\re(\Cp)$ through the
boundary values of the iterates, also when~$\varphi'(0)=0$.
\end{remark}

\section{Symbols with Denjoy--Wolff point on the unit circle}\label{sec:boundary}

In this section we prove Theorems~C and~D. The main step is Theorem~\ref{thm:circle}: if~a~strongly
continuous semigroup of multiplication operators intertwines $\Cp$ with its unimodular multiples,
then $\Cp-\lambda$ is not Fredholm for~$|\lambda|<1$. Such semigroups are obtained from
a~solution of Schr\"oder's equation for symbols of hyperbolic type, and~of Abel's equation for
symbols of parabolic type with positive hyperbolic step (Lemma~\ref{lem:models}).

\medskip
We write~$M_v$ for the operator of multiplication by $v\in H^\infty$ on~$H^2$, and~$\|v\|_\infty$
for the supremum norm of~$v$. Since $f(w)=\langle f,K_w\rangle$,
\begin{equation}\label{eq:point}
|f(w)|\le\frac{\|f\|}{\sqrt{1-|w|^2}},\qquad f\in H^2,\ w\in\D.
\end{equation}
Multiplication by an inner function is an isometry of~$H^2$, and~by Beurling's
theorem \cite[Lecture~II, Theorem~3 and~p.~10]{He}, every non-zero closed subspace of $H^2$ which
is invariant under multiplication by $z$ has the form $\theta H^2$ with an inner
function~$\theta$.

\medskip
A~composition operator $\Cp$ on $H^2$ is invertible if~and~only if~$\varphi$ is an automorphism
of~$\D$ \cite[Theorem~1.6 and~Exercise~2.1.15]{CM}. We need the following variant, in which $\Cp$
is only assumed to have a~right inverse up to multiplication by a~bounded function invariant
under~$\varphi$.

\begin{lemma}\label{lem:inverse}
Let $\varphi$ be a~non-constant analytic self-map of~$\D$. Suppose that $\Cp A=M_b$ for
a~bounded operator $A$ on $H^2$ and~a~function $b\in H^\infty$, not identically zero, such
that~$b\circ\varphi=b$. Then $\varphi$ is an automorphism of~$\D$.
\end{lemma}

\begin{proof}
For $n\ge1$ let $g_n=(Az^n)/b$, a~meromorphic function on~$\D$. If~$z\in\D$ and~$b(z)\ne0$, then
$b(\varphi(z))=b(z)\ne0$, and~the identity $(Az^n)\circ\varphi=bz^n$
gives~$g_n(\varphi(z))=z^n$. Since $\varphi$ is an open map, the image under $\varphi$ of the
open set $\{z\in\D:b(z)\ne0\}$ is open, and~$g_n=g_1^n$ on this image. By the identity theorem
$g_n=g_1^n$ on~$\D$. Hence by \eqref{eq:point}, for every $w\in\D$ with~$b(w)\ne0$,
\[
|g_1(w)|^n=\frac{|(Az^n)(w)|}{|b(w)|}\le\frac{\|A\|}{|b(w)|\sqrt{1-|w|^2}},
\qquad n\ge1.
\]
Letting $n\to\infty$ we get~$|g_1(w)|\le1$. Thus the singularities of $g_1$ are removable
and~$|g_1|\le1$ on~$\D$. The identity $g_1(\varphi(z))=z$ extends by continuity to all~$z\in\D$.
In particular $g_1$ is not constant, so it maps $\D$ into~$\D$. Finally, $\varphi\circ g_1$ is
the identity on the open set~$\varphi(\D)$, and~hence on~$\D$. Therefore $\varphi$ is an
automorphism of~$\D$.
\end{proof}

\medskip
The next lemma is a~consequence of Beurling's theorem: a~non-zero operator which commutes with
multiplication by a~non-constant bounded function cannot vanish on a~non-zero subspace which is
invariant under multiplication by~$z$.

\begin{lemma}\label{lem:separate}
Let $q\in H^\infty$ be non-constant, and~let $F$ be a~non-zero bounded operator on $H^2$ which
commutes with~$M_q$. If~$g\in H^2$ and~$F(hg)=0$ for every polynomial~$h$, then~$g=0$.
\end{lemma}

\begin{proof}
Suppose that~$g\ne0$. For $c\in\C$ let $L_c$ be the closure in $H^2$ of the linear space of all
functions $hg+(q-c)f$, where $h$ is a~polynomial and~$f\in H^2$. It is a~non-zero closed subspace
of~$H^2$ invariant under multiplication by~$z$.

\medskip
Choose $f_0\in H^2$ with $Ff_0\ne0$. For $w\in\D$ with $(Ff_0)(w)\ne0$, put $c=q(w)$.
The continuous functional $f\mapsto(Ff)(w)$ is non-zero at~$f_0$. It vanishes on every $hg$
by assumption and~on every $(q-c)f$ because $F((q-c)f)=(q-c)Ff$. Thus it vanishes on~$L_c$,
so $L_c\ne H^2$ for every $c$ in the set
\[
E=\{q(w):w\in\D,\ (Ff_0)(w)\ne0\}.
\]
By the open mapping theorem $E$ is a~non-empty open set, so it is uncountable.

\medskip
Let~$c\in E$. By Beurling's theorem $L_c=\theta_cH^2$ with an inner function~$\theta_c$. Since
$L_c\ne H^2$, the function $\theta_c$ is not constant, and~so $|\theta_c|<1$ on~$\D$ by the
maximum principle. For every $f\in H^2$ the function $(q-c)f$ belongs to $\theta_cH^2$,
and~$\|(q-c)f/\theta_c\|=\|(q-c)f\|$. Hence multiplication by $(q-c)/\theta_c$ is
a~bounded operator on~$H^2$.

\medskip
Let $c_1,\dots,c_k$ be distinct points of~$E$. We claim that
$g\in(\theta_{c_1}\cdots\theta_{c_k})H^2$. Lagrange interpolation of the constant polynomial $1$
at the nodes $c_1,\dots,c_k$ gives
\[
1=\sum_{j=1}^k\prod_{\ell\ne j}\frac{q-c_\ell}{c_j-c_\ell}.
\]
We multiply this identity by~$g$. In the $j$th summand we use that
$g\in L_{c_j}=\theta_{c_j}H^2$ and~that, for $\ell\ne j$, multiplication by
$(q-c_\ell)/\theta_{c_\ell}$ maps $H^2$ into itself. This proves the claim. Choose $\zeta\in\D$
with~$g(\zeta)\ne0$. Since multiplication by an inner function is an isometry, \eqref{eq:point}
gives
\[
0<\frac{|g(\zeta)|\sqrt{1-|\zeta|^2}}{\|g\|}\le\prod_{j=1}^k|\theta_{c_j}(\zeta)|.
\]
Consequently, for each integer $l\ge2$ only finitely many $c\in E$
satisfy~$|\theta_c(\zeta)|\le1-1/l$. As $|\theta_c(\zeta)|<1$ for every $c\in E$, the set $E$ is
countable, a~contradiction.
\end{proof}

\medskip

Let $v_t\in H^\infty$ for~$t\ge0$. We say that the operators $M_{v_t}$, $t\ge0$, form
a~\emph{strongly continuous semigroup} if~$v_0=1$, $v_{t+t'}=v_tv_{t'}$ for all $t,t'\ge0$,
and~the function $t\mapsto M_{v_t}f$ is continuous on $[0,\infty)$ for every~$f\in H^2$.
For such a~semigroup each $v_t$ is zero-free. Indeed, for each $z\in\D$ we have
$v_t(z)\to1$ as $t\to0^+$ by strong continuity applied to~$1$ and~\eqref{eq:point}.
If~$v_t(z)=0$, the semigroup law gives $v_{t/2^n}(z)=0$ for every $n\ge1$, a~contradiction.

\medskip
For a~uniformly bounded family of operators $X_t$, $0\le t\le2\pi$, such that $t\mapsto X_tf$
is continuous for every~$f\in H^2$, we denote by $\mean{X_t}$ the operator
\[
f\mapsto\frac1{2\pi}\int_0^{2\pi}X_tf\,dt .
\]
The same notation is used for the means over $[0,2\pi]$ of continuous functions with values
in~$\C$ or~in~$H^2$.

\begin{theorem}\label{thm:circle}
Let $\varphi$ be a~non-constant analytic self-map of~$\D$ which is not an automorphism of~$\D$,
and~let~$\varsigma\in\{1,-1\}$. Suppose that the operators $M_{v_t}$, $t\ge0$, with
$v_t\in H^\infty$, form a~strongly continuous semigroup such that
\begin{equation}\label{eq:intertwine}
\Cp M_{v_t}=e^{i\varsigma t}M_{v_t}\Cp,\qquad t\ge0.
\end{equation}
Then $\Cp-\lambda$ is not Fredholm for any $\lambda\in\C$ with~$|\lambda|<1$.
\end{theorem}

\begin{proof}
Applying \eqref{eq:intertwine} to the function $1$ we get $v_t\circ\varphi=e^{i\varsigma t}v_t$.
In particular $v_\pi\circ\varphi=-v_\pi$. Since $v_\pi$ is zero-free, it is non-constant,
and~so is $q=v_{2\pi}=v_\pi^2$ by the open mapping theorem. We have $q\circ\varphi=q$,
so $M_q$ commutes with~$\Cp$. If~$f\ne0$
and~$\Cp f=\mu f$, then $\Cp(q^jf)=\mu q^jf$ for $j\ge0$, and~the functions $q^jf$ are linearly
independent because $q$ is not constant. Hence every eigenvalue of $\Cp$ has infinite
multiplicity; this is \cite[Proposition~2]{Ma2}, see also \cite[Corollary~4.4]{Co83}
and~\cite[Remark~2.5]{Bo}.

\medskip
Suppose that $\lambda_0-\Cp$ is Fredholm for some $\lambda_0$ with~$|\lambda_0|<1$. Then
$\lambda_0-\Cp$ is injective, and~its range $Y$ is closed and~of finite codimension. Since $M_q$
maps $Y$ into itself, it induces a~linear map on the finite-dimensional space~$H^2/Y$. Let $Q$
be a~non-zero polynomial which annihilates this map, with $Q=1$ if~$Y=H^2$. Then $Q(M_q)$ maps
$H^2$ into~$Y$. The inverse of $\lambda_0-\Cp$, regarded as an operator from $H^2$ onto~$Y$, is
bounded, and~therefore there is a~bounded operator $R_0$ such that
\begin{equation}\label{eq:R0}
(\lambda_0-\Cp)R_0=Q(M_q).
\end{equation}
Each of the operators $\Cp$ and~$M_q$ commutes with $\lambda_0-\Cp$ and~with~$Q(M_q)$. As
$\lambda_0-\Cp$ is injective, \eqref{eq:R0} implies that $R_0$ commutes with $\Cp$
and~with~$M_q$.

\medskip
The operator $Q(M_q)$ is the operator of multiplication by~$Q\circ q$. This function is not
identically zero, and~$(Q\circ q)\circ\varphi=Q\circ q$. If~$\lambda_0=0$, then \eqref{eq:R0}
reads $\Cp(-R_0)=M_{Q\circ q}$, and~Lemma~\ref{lem:inverse} shows that $\varphi$ is an
automorphism, contrary to the assumption.

\medskip
Let now~$r=|\lambda_0|>0$. We put $\lambda_t=\lambda_0e^{i\varsigma t}$
and~$b=q\,(Q\circ q)$, and~we define
\[
S_t=e^{-i\varsigma t}M_{v_t}R_0M_{v_{2\pi-t}},\qquad 0\le t\le2\pi.
\]
The function $b\in H^\infty$ is not identically zero and~$b\circ\varphi=b$. By the uniform
boundedness principle the norms of $M_{v_t}$, $0\le t\le2\pi$, are bounded. Hence the operators
$S_t$ are uniformly bounded and~the function $t\mapsto S_tf$ is continuous on $[0,2\pi]$ for
every~$f\in H^2$. Moreover, $S_t=R_0M_q=M_qR_0$ for $t=0$ and~for~$t=2\pi$. We claim that
\begin{equation}\label{eq:right}
(\lambda_t-\Cp)S_t=M_b,\qquad S_tM_q=M_qS_t,\qquad S_t\Cp=\Cp S_t.
\end{equation}
The second identity holds because $R_0$ commutes with~$M_q$. By \eqref{eq:intertwine},
$\Cp S_t=M_{v_t}\Cp R_0M_{v_{2\pi-t}}$, and~therefore, by \eqref{eq:R0},
\[
(\lambda_t-\Cp)S_t=M_{v_t}(\lambda_0-\Cp)R_0M_{v_{2\pi-t}}
=M_{v_t}\,Q(M_q)\,M_{v_{2\pi-t}}=M_b,
\]
since~$v_tv_{2\pi-t}=q$. Using \eqref{eq:intertwine} also for $M_{v_{2\pi-t}}$, we get
\[
S_t\Cp=e^{-2\pi i\varsigma}M_{v_t}R_0\Cp M_{v_{2\pi-t}}
=M_{v_t}\Cp R_0M_{v_{2\pi-t}}=\Cp S_t,
\]
because $e^{2\pi i\varsigma}=1$ and~$R_0$ commutes with~$\Cp$.

\medskip
Let
\[
Z=\mean{\lambda_tS_t},\qquad F=M_b-Z,\qquad
\mathcal M=\bigl\{f\in H^2:\lim_{n\to\infty}r^{-n}\|\Cp^nf\|=0\bigr\}.
\]
First we show that~$ZH^2\subset\mathcal M$. By \eqref{eq:right},
$\Cp\lambda_t^{n+1}S_t=\lambda_t^{n+2}S_t-\lambda_t^{n+1}M_b$, and~$\mean{\lambda_t^{n+1}}=0$
for~$n\ge0$. By induction,
\[
\Cp^nZf=\mean{\lambda_t^{n+1}S_tf},\qquad n\ge0,\ f\in H^2.
\]
Consequently
\[
r^{-n}\|\Cp^nZf\|
=r\,\Bigl\|\frac1{2\pi}\int_0^{2\pi}e^{i\varsigma(n+1)t}S_tf\,dt\Bigr\| .
\]
The right-hand side tends to zero as~$n\to\infty$ by the Riemann--Lebesgue lemma for the
continuous $2\pi$-periodic function $t\mapsto S_tf$ with values in~$H^2$; to see this,
translate the variable by $\pi/(n+1)$ and~use the uniform continuity of this function.

\medskip
Next we show that $F$ vanishes on~$\mathcal M$. By \eqref{eq:right},
$\lambda_tS_t=M_b+S_t\Cp$, and~iterating this identity we obtain
\[
\lambda_tS_tf=\sum_{j=0}^{n-1}\lambda_t^{-j}M_b\Cp^jf+\lambda_t^{1-n}S_t\Cp^nf,
\qquad n\ge1,\ f\in H^2.
\]
Since $\mean{\lambda_t^{-j}}=0$ for~$j\ge1$, taking means we get
\[
\|Zf-M_bf\|\le r\,\sup_{0\le t\le2\pi}\|S_t\|\;r^{-n}\|\Cp^nf\|,
\qquad n\ge1.
\]
For $f\in\mathcal M$ the right-hand side tends to zero, and~so~$Ff=0$.

\medskip
The set $\mathcal M$ is a~linear subspace of~$H^2$ which is invariant under multiplication by
polynomials, because $\Cp^n(hf)=(h\circ\varphi_n)\,\Cp^nf$
and~$|h\circ\varphi_n|\le\|h\|_\infty$ for every polynomial~$h$. The
operator $F$ commutes with $M_q$ by \eqref{eq:right}. Applying the first identity in
\eqref{eq:right} to the function~$1$ and~using $S_t\Cp=\Cp S_t$ and~$\Cp1=1$, we
obtain~$(\lambda_t-1)S_t1=b$. Hence
\[
Z1=\Bigl\langle\frac{\lambda_t}{\lambda_t-1}\Bigr\rangle\,b
=-\sum_{k=1}^\infty\mean{\lambda_t^k}\,b=0,
\]
where the series converges uniformly in $t$ because~$r<1$. Thus~$F1=b\ne0$, so $F\ne0$.

\medskip
By Lemma~\ref{lem:separate}, applied to an arbitrary $g\in\mathcal M$, we get
$\mathcal M=\{0\}$, and~therefore~$Z=0$. Taking means in the first identity in
\eqref{eq:right}, we obtain $\Cp\bigl(-\mean{S_t}\bigr)=M_b$. By Lemma~\ref{lem:inverse},
$\varphi$ is an automorphism. This contradiction completes the proof.
\end{proof}

\medskip

The functions $v_t$ required in Theorem~\ref{thm:circle} are obtained from the models for
iteration recalled in Section~\ref{sec:models}.

\medskip
In the second and~third cases of Section~\ref{sec:models} the model map $h$ is a~solution of
Schr\"oder's and~of Abel's equation, respectively, with values in a~half-plane, and~this is what
the next lemma uses. Solutions of Schr\"oder's equation of this kind go back to Valiron
\cite{Va}, see \cite[p.~439]{Po}, and~in the third case the model is due to Pommerenke
\cite[Theorem~1(ii)]{Po}. The functions $v_t$ below were used by Cowen in the proof of
\cite[Theorem~4.3]{Co83} in the hyperbolic case, and~by Cowen and~MacCluer
\cite[Theorem~7.38]{CM} in the parabolic case. In the fourth case no solution of Abel's equation
has imaginary part bounded from below, by Remark~\ref{rem:zero} below. Let $\Log$ be the branch
of the logarithm on $\HP$ with imaginary part in~$(-\pi/2,\pi/2)$.

\begin{lemma}\label{lem:models}
Let $\varphi$ be an analytic self-map of $\D$ with no fixed point in~$\D$ which is not an
automorphism of~$\D$, let $\omega\in\T$ be its Denjoy--Wolff point, let~$s=\varphi'(\omega)$,
and~let $h$ be the model map of Section~\textup{\ref{sec:models}}.
\begin{enumerate}[label=\textup{(\alph*)}]
\item If~$s<1$, then $h\colon\D\to\HP$ satisfies Schr\"oder's equation
\begin{equation}\label{eq:schroeder}
h\circ\varphi=sh.
\end{equation}
In this case let $\varsigma=1$ and~$v_t=\exp(it\Log h/\log s)$ for~$t\ge0$.
\item If~$s=1$ and~$\varphi$ has positive hyperbolic step, then $h$ has positive imaginary part
and~satisfies Abel's equation
\begin{equation}\label{eq:abel}
h\circ\varphi=h+\varsigma
\end{equation}
for some $\varsigma\in\{1,-1\}$. In this case let $v_t=\exp(ith)$ for~$t\ge0$.
\end{enumerate}
In both cases $v_t\in H^\infty$, $v_t\circ\varphi=e^{i\varsigma t}v_t$, and~the operators
$M_{v_t}$, $t\ge0$, form a~strongly continuous semigroup which satisfies~\eqref{eq:intertwine}.
Moreover $\|v_t\|_\infty\le\exp(\pi t/(2|\log s|))$ and~$1/v_t\in H^\infty$ in case~\textup{(a)},
and~$\|v_t\|_\infty\le1$ in case~\textup{(b)}.
\end{lemma}

\begin{proof}
The equations \eqref{eq:schroeder} and~\eqref{eq:abel} are the second and~third cases of
Section~\ref{sec:models}; in the second case the coefficient of the dilation is the angular
derivative $s=\varphi'(\omega)$ \cite[the Corollary on p.~81]{Co81},
\cite[Theorem~2.53]{CM}. In both cases $v_0=1$ and~$v_{t+t'}=v_tv_{t'}$.

\medskip
Suppose first that~$s<1$. Since
\[
|v_t|=\exp\Bigl(\frac{t\arg h}{|\log s|}\Bigr)\qquad\text{and}\qquad|\arg h|<\frac\pi2,
\]
both $v_t$ and~$1/v_t$ are bounded by $\exp(\pi t/(2|\log s|))$. Since
$\Log(sh)=\log s+\Log h$, equation \eqref{eq:schroeder} gives $v_t\circ\varphi=e^{it}v_t$.

\medskip
Suppose now that $s=1$ and~that $\varphi$ has positive hyperbolic step. Then
$|v_t|=\exp(-t\Ima h)\le1$, and~by \eqref{eq:abel}
\[
v_t\circ\varphi=\exp(it(h+\varsigma))=e^{i\varsigma t}v_t.
\]

\medskip
In both cases $\Cp M_{v_t}f=(v_t\circ\varphi)(f\circ\varphi)=e^{i\varsigma t}M_{v_t}\Cp f$, so
\eqref{eq:intertwine} holds. It remains to prove strong continuity. As~$t\to0^+$,
\[
\|v_t-1\|^2=\|v_t\|^2+1-2\Rea v_t(0)\le\|v_t\|_\infty^2+1-2\Rea v_t(0)\longrightarrow0.
\]
Hence $M_{v_t}f\to f$ as $t\to0^+$ for every polynomial~$f$, and~then for every $f\in H^2$,
because the polynomials are dense in $H^2$ and~the norms of $M_{v_t}$, $0\le t\le1$, are
bounded. By the semigroup law the function $t\mapsto M_{v_t}f$ is continuous from both sides at
every~$t>0$.
\end{proof}

\begin{proof}[Proof of Theorem~C]
By Lemma~\ref{lem:models}(a) and~Theorem~\ref{thm:circle}, $\Cp-\lambda$ is not Fredholm
for~$|\lambda|<1$.

\medskip
If~$1\le|\lambda|<s^{-1/2}$, then $\lambda$ is an eigenvalue of $\Cp$ of
infinite multiplicity \cite[Theorem~4.5]{Co83}; see also Lemma~\ref{lem:eigen-p} below. So
again $\Cp-\lambda$ is not Fredholm. Since $\se(\Cp)$ is closed, it contains the disc
$\{\lambda:|\lambda|\le s^{-1/2}\}$.

\medskip
On the other hand, the spectral radius of $\Cp$
is~$s^{-1/2}$ \cite[Theorem~2.1]{Co83}; see also \cite[Theorem~3.9]{CM}. The theorem now follows
from~\ref{F1}.
\end{proof}

\begin{proof}[Proof of Theorem~D]
By Lemma~\ref{lem:models}(b) and~Theorem~\ref{thm:circle}, $\Cp-\lambda$ is not Fredholm
for~$|\lambda|<1$. Since $\se(\Cp)$ is closed, it contains~$\overline{\D}$.

\medskip
On the other hand,
the spectral radius of $\Cp$ is~$1$ \cite[Theorem~2.1]{Co83}, so
$\sigma(\Cp)\subset\overline{\D}$, and~the theorem follows from~\ref{F1}.
\end{proof}

\medskip

The first of the following remarks concerns symbols of parabolic type with zero hyperbolic step,
which are excluded in Theorem~D. The second one shows that in Theorem~C the operators
$\Cp-\lambda$ may be left invertible or~surjective.

\begin{remark}\label{rem:zero}
No semigroup as in Theorem~\ref{thm:circle} exists for symbols of parabolic type with zero
hyperbolic step. To see this, let
$\varphi$ be a~non-constant analytic self-map of~$\D$, and~suppose that the operators $M_{v_t}$,
$t\ge0$, with $v_t\in H^\infty$, form a~strongly continuous semigroup which satisfies
\eqref{eq:intertwine}. As observed before Theorem~\ref{thm:circle},
$v_\pi$ is zero-free. Let $F=v_\pi/\|v_\pi\|_\infty$.
Then $F\circ\varphi=-F$, so $F$ is non-constant. Hence $F$ maps $\D$
into~$\D$, and~by the Schwarz--Pick lemma, for every orbit $z_k=\varphi_k(z_0)$, $k\ge0$,
\[
\Bigl|\frac{z_k-z_{k+1}}{1-\overline{z_k}\,z_{k+1}}\Bigr|
\ge\frac{2|F(z_k)|}{1+|F(z_k)|^2}=\frac{2|F(z_0)|}{1+|F(z_0)|^2}>0.
\]
Thus $\varphi$ has no fixed point in~$\D$ and~every orbit of $\varphi$ satisfies
\eqref{eq:step}.

\medskip
In particular, let $\varphi$ be of parabolic type with zero hyperbolic step, and~let $g$ be an
analytic function on $\D$ with $g\circ\varphi=g+\varsigma$ for some $\varsigma\in\{1,-1\}$, that
is, an arbitrary solution of Abel's equation, not necessarily the Koenigs function~$h$. Then
$\Ima g$ is not bounded from below. Otherwise $\Ima g\ge-c$ for some $c\ge0$, the functions
$v_t=\exp(itg)$ satisfy $\|v_t\|_\infty\le e^{ct}$ and~$v_t\circ\varphi=e^{i\varsigma t}v_t$,
and~the argument at the end of the proof of Lemma~\ref{lem:models} shows that the operators
$M_{v_t}$, $t\ge0$, form a~strongly continuous semigroup satisfying~\eqref{eq:intertwine}, which
is impossible by the preceding paragraph. Thus the functions used in Lemma~\ref{lem:models}(b)
are not available for such symbols.
\end{remark}

\begin{figure}[!htb]
\centering
\begin{tikzpicture}[scale=2.1]
\draw[gray!60,very thin] (-1.15,0)--(1.15,0) (0,-1.15)--(0,1.15);
\draw[gray!70,dashed,thin] (0,0) circle (1);
\draw[thick,domain=0:4.5,samples=300,smooth,variable=\t]
  plot ({exp(-\t)*cos(deg(-4*\t))},{exp(-\t)*sin(deg(-4*\t))});
\fill (0,0) circle (0.022);
\node[below right,font=\small] at (1,0) {$1$};
\end{tikzpicture}
\qquad\qquad
\begin{tikzpicture}[scale=2.1]
\draw[gray!60,very thin] (-1.15,0)--(1.15,0) (0,-1.15)--(0,1.15);
\draw[gray!70,dashed,thin] (0,0) circle (1);
\fill[gray!35] (0,0) circle (1/3);
\draw[thick] (0,0) circle (1/3);
\draw[thick] (1/3,0)--(1,0);
\node[below right,font=\small] at (1,0) {$1$};
\node[below,font=\small] at (0.36,-0.02) {$\frac13$};
\end{tikzpicture}
\caption{Left: the spiral $\{e^{-at}:t\ge0\}\cup\{0\}$ for $a=1+4i$. Right: the lollipop
$\{|\lambda|\le\frac13\}\cup[0,1]$. The dashed curve is the unit circle.}
\label{fig:zero}
\end{figure}
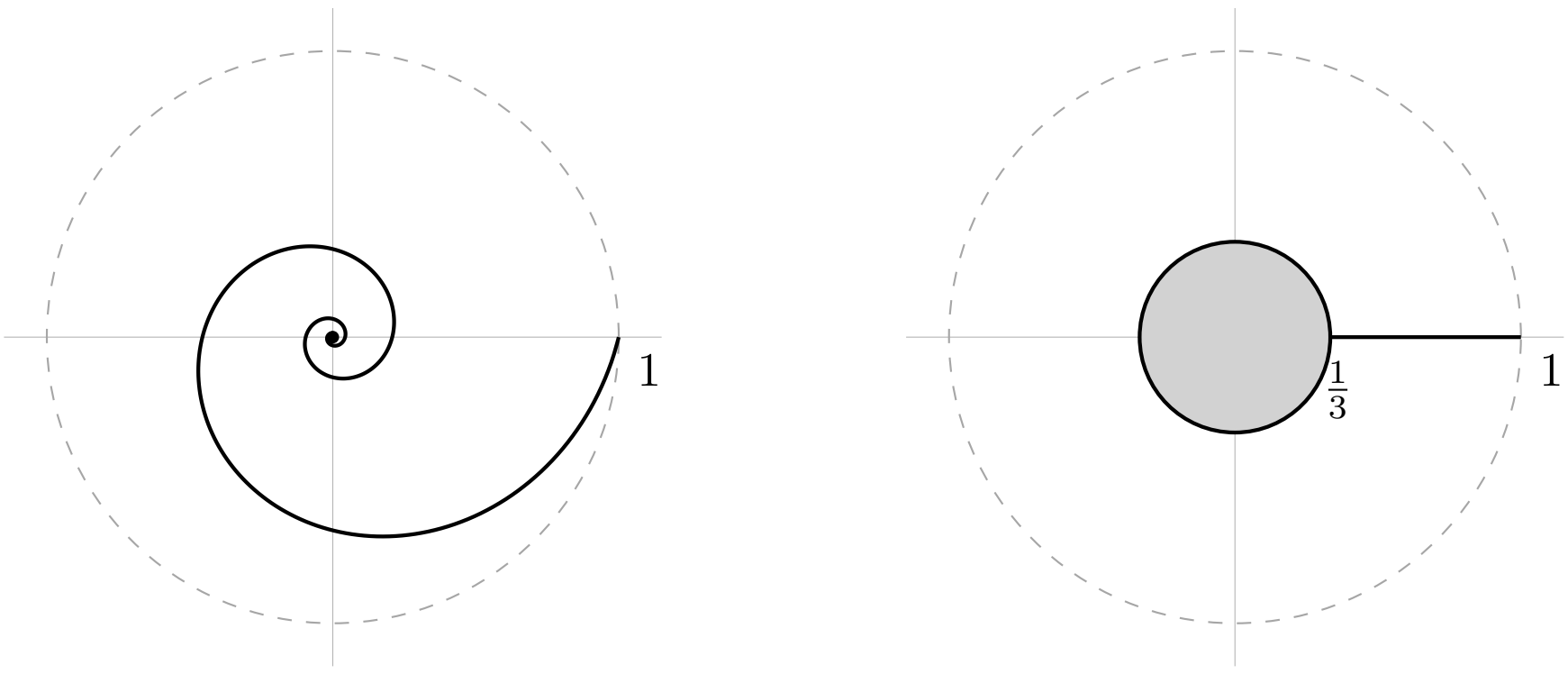

\begin{example}\label{ex:zero}
The conclusion of Theorem~D may fail for symbols with zero hyperbolic step: for
$\varphi(z)=1/(2-z)$ we have $\sigma(\Cp)=[0,1]$ \cite[Corollary~6.2 and~p.~103]{Co83}. More
generally, if~$\varphi$ is essentially linear fractional, of parabolic type with zero hyperbolic
step and~Denjoy--Wolff point~$1$, and~$a=\varphi''(1)$, then $\Rea a>0$ and
\[
\sigma(\Cp)=\se(\Cp)=\{e^{-at}:t\ge0\}\cup\{0\},
\]
a~spiral or~a~segment \cite[Theorem~3.3]{Bo}. For symbols of this type in the class
$\mathcal S(2)$, Bourdon \cite[Theorem~4.4(iii)]{BoS2} obtained
$\sigma(\Cp)=\se(\Cp)=\{\lambda:|\lambda|\le\rho^*\}\cup\{e^{-at}:t\ge0\}$, where $\rho^*\ge0$
is determined by the other boundary cycles of~$\varphi$; for one of his examples the spectrum is
the ``lollipop'' $\{\lambda:|\lambda|\le\frac13\}\cup[0,1]$ \cite[Section~4.7]{BoS2}. Thus for
symbols with zero hyperbolic step the spectrum need not be a~disc, although in all these
examples it coincides with the essential spectrum. This is not always the case: if~$\varphi$ is univalent and~its Koenigs domain
(Section~\ref{sec:models}) is a~sector $\{\theta_1<\arg\zeta<\theta_2\}$ with
$-\pi<\theta_1<0<\theta_2<\pi$ and~$\theta_2-\theta_1\ne\pi$, then $\sigma(\Cp)\ne\se(\Cp)$ (Section~\ref{sec:examples}). Two of these spectra are shown in Figure~\ref{fig:zero}.
\end{example}

\begin{remark}\label{rem:semi}
Let $\varphi$, $\omega$ and~$s$ be as in Theorem~C, and~let~$s<1$, so that $\varphi$ is of
hyperbolic type. The operators $\Cp-\lambda$ with $|\lambda|\le s^{-1/2}$ are
not Fredholm, but~they may be left invertible or~surjective. If~$\varphi$ is an inner function,
then $\Cp-\lambda$ is left invertible for~$|\lambda|<s^{1/2}$; see the proof of
\cite[Theorem~5.1]{Co83}. If~$\varphi$ is a~linear fractional map, then $\Cp-\lambda$ is
surjective for~$0<|\lambda|<s^{-1/2}$. This is a~step in the proof that $\Cp-\lambda$ is
universal for these~$\lambda$ \cite[Theorem~15]{CN}, which reduces $\Cp$ to a~composition
operator on the Hardy space of a~half-plane and~then to weighted shifts as in
\cite[Section~2]{PP}; see also the proof of \cite[Proposition~1]{MaU}. The proof of the
corresponding step in \cite[Theorem~2.1]{PP} uses the inverse of the shift, so it assumes that
the weights are bounded away from zero, which is not the case here; we include a~short
argument.

\medskip
By a~theorem of Hurst, quoted in \cite[Section~4]{CN}, $\Cp$ is similar to $C_{\varphi_s}$,
and~by \cite[Lemma~14]{CN} the operator $C_{\varphi_s}$ is unitarily
equivalent to $s^{-1}C_\psi$ on the Hardy space of the right half-plane, where
\[
\varphi_s(z)=sz+1-s,\qquad\psi(w)=\frac{w+1}{s}-1.
\] The Laplace transform of the Paley--Wiener theorem and~then the
substitution $t=e^x$ give maps onto $L^2(0,\infty)$ and~onto $L^2(\mathbb R)$ which are unitary
up to constant factors. They transform $s^{-1}C_\psi$ first into
\[
f\mapsto e^{-(1-s)t}f(st)
\]
and~then into the operator
\[
(Wg)(x)=k(x)\,g(x-\ell),\qquad\ell=\log(1/s),\quad k(x)=s^{-1/2}\exp\bigl(-(1-s)e^x\bigr).
\]
Here the substitution is carried out by the unitary operator
\[
(Uf)(x)=e^{x/2}f(e^x)
\]
from $L^2(0,\infty)$ onto~$L^2(\mathbb R)$; its factor $e^{x/2}$ produces the constant
$s^{-1/2}=e^{\ell/2}$ in~$k$.
\medskip
The weight $k$ decreases from $s^{-1/2}$ at $-\infty$ to $0$ at $+\infty$, and
\[
(W^*g)(x)=k(x+\ell)\,g(x+\ell).
\]
Let $0<|\lambda|<s^{-1/2}$, choose $X$ with $k(X)>|\lambda|$,
and~write $L^2(\mathbb R)=L^2(-\infty,X)\oplus L^2(X,\infty)$. The first summand is invariant
under $W^*$, and~$\|W^*g\|\ge k(X)\|g\|$ on it, so
\[
\|(W^*-\bar\lambda)g\|\ge(k(X)-|\lambda|)\|g\|,\qquad g\in L^2(-\infty,X).
\]
The compression $Y$ of $W^*$ to $L^2(X,\infty)$ satisfies
\[
\|Y^n\|\le\prod_{j=1}^nk(X+j\ell),\qquad n\ge1,
\]
so $Y$ is quasinilpotent and~$Y-\bar\lambda$ is invertible. As $W^*$ is upper triangular with
respect to this decomposition, $W^*-\bar\lambda$ is bounded below. Hence $W-\lambda$ is
surjective, and~so is $\Cp-\lambda$.
\end{remark}

\section{Symbols of parabolic type with zero hyperbolic step}\label{sec:zero}

In this section $\varphi$ is of parabolic type with zero hyperbolic step, with
Koenigs function $h$ (Section~\ref{sec:models}), unless stated otherwise. We first prove three
elementary properties of $\Cp-\lambda$, then describe the eigenfunctions and~prove Theorem~E.
Theorem~F is proved by transferring $\Cp$ to the translation on the Hardy space of the Koenigs
domain, and~Theorem~G by a~branched covering of a~sector.

\subsection{Elementary properties}\label{sec:zero-basic}
The spectral radius of $\Cp$ on $H^2$ equals~$1$
by \cite[Theorem~3.9]{CM}, since~$\varphi'(\omega)=1$.

\begin{lemma}\label{lem:zero-one}
Let $\varphi$ be of parabolic type with zero hyperbolic step. Then $0$ and~$1$ belong to~$\se(\Cp)$.
\end{lemma}

\begin{proof}
Let $z_n=\varphi_n(0)$ and~$u_n=K_{z_n}/\|K_{z_n}\|$. Then $\langle p,u_n\rangle=p(z_n)/\|K_{z_n}\|\to0$
for every polynomial~$p$, so $u_n\to0$ weakly. By~\eqref{eq:adjoint},
\[
(\Cp-1)^*u_n=\frac{K_{z_{n+1}}-K_{z_n}}{\|K_{z_n}\|},
\]
and~we show that its norm tends to~$0$. Let $z,w\in\D$ and~$f\in H^2$ with $\|f\|\le1$, and~put
\[
g(u)=f(\alpha_z(u))\,\frac{(1-|z|^2)^{1/2}}{1-\bar zu},\qquad u\in\D,
\]
with $\alpha_z$ as in~\eqref{eq:alpha}.
Since $|\alpha_z'(u)|=(1-|z|^2)/|1-\bar zu|^2$, the change of variables $\xi=\alpha_z(u)$ on~$\T$
gives $\|g\|=\|f\|\le1$. Let $u=\alpha_z(w)$, so that~$|u|=\rho(w,z)$. Since $f(z)=g(0)\|K_z\|$
and~$f(w)=g(u)(1-\bar zu)\|K_z\|$, and~$\|K_u-K_0\|^2=\|K_u\|^2-1=|u|^2/(1-|u|^2)$,
\[
\frac{|f(w)-f(z)|}{\|K_z\|}\le|g(u)-g(0)|+|u|\,|g(u)|\le\|K_u-K_0\|+|u|\,\|K_u\|
=\frac{2\rho(w,z)}{\sqrt{1-\rho(w,z)^2}}.
\]
Taking the supremum over $f$, we get
$\|K_w-K_z\|\le2\rho(w,z)(1-\rho(w,z)^2)^{-1/2}\|K_z\|$. With $z=z_n$ and~$w=z_{n+1}$, the right-hand
side divided by $\|K_{z_n}\|$ tends to $0$ by zero hyperbolic step.

\medskip
If~$\Cp-1$ were
Fredholm, its adjoint would be Fredholm by~\ref{F2}, so $\dist(u_n,N)\to0$ for its
kernel $N$, which has finite dimension, by~\ref{F3}. A~subsequence of points of $N$ close to $u_n$
would converge in norm to some $v$ with $\|v\|=1$, and~$v=0$ because $u_n\to0$ weakly. Hence~$1\in\se(\Cp)$.

\medskip
Suppose $\Cp$ were Fredholm. It is injective, so it maps $H^2$ isomorphically onto its range $Y$,
which has finite codimension~$d$. For each $n\ge1$ the conditions $p\in Y$ and~$z^np\in Y$ are
$2d$~linear conditions on the polynomials $p$ of degree at most~$2d$, so there is such
a~polynomial $p_n$ with $\|p_n\|=1$, $p_n\in Y$ and~$z^np_n\in Y$. Let $f_n,g_n\in H^2$ satisfy
$\Cp f_n=p_n$ and~$\Cp g_n=z^np_n$. Both sequences are bounded. The meromorphic function
$\psi=g_1/f_1$ satisfies $\psi\circ\varphi=z$, hence $(g_n/f_n)\circ\varphi=z^n=\psi^n\circ\varphi$,
and~$g_n=\psi^nf_n$ on $\D$ by the identity theorem, since $\varphi(\D)$ is open. The functions
$f_n$ lie in the preimage under $\Cp$ of a~space of polynomials of finite dimension, so
a~subsequence converges in norm to some $f$ with~$\Cp f\ne0$. If~$|\psi|>1$ on an open set $U$,
then $f_n=\psi^{-n}g_n\to0$ on $U$, since the $g_n$ are locally bounded, and~$f=0$, which is
impossible. Hence $\psi$ is an analytic self-map of~$\D$ with $\psi\circ\varphi$ the identity.
Then $\varphi\circ\psi$ is the identity on the open set $\varphi(\D)$, hence on~$\D$, and~$\varphi$
is an automorphism, a~contradiction. Thus~$0\in\se(\Cp)$.
\end{proof}

\medskip
On $H^2$ the assertion about $0$ is contained in \cite[Theorem~1]{CTW}.

\begin{lemma}\label{lem:basis}
Let $T$ be an operator on a~Banach space $X$ such that $T-\lambda_0$ is Fredholm and~surjective,
with kernel of dimension~$k$. There are a~disc $\Delta$ about $\lambda_0$ and~analytic maps
$u_1,\dots,u_k\colon\Delta\to X$ such that $u_1(\lambda),\dots,u_k(\lambda)$ is
a~basis of $\ker(T-\lambda)$ for every~$\lambda\in\Delta$.
\end{lemma}

\begin{proof}
Let $N=\ker(T-\lambda_0)$ and~let $X_1$ be a~closed complement of~$N$. The restriction of
$T-\lambda_0$ to $X_1$ is a~bijection onto~$X$, so the restriction $S(\lambda)$ of $T-\lambda$
to $X_1$ is invertible for $\lambda$ in a~disc $\Delta$ about~$\lambda_0$, with inverse analytic
in~$\lambda$. For $n\in N$ and~$x\in X_1$ we have $(T-\lambda)(n+x)=0$ if~and~only
if~$x=-S(\lambda)^{-1}(T-\lambda)n$. Hence
$u_j(\lambda)=n_j-S(\lambda)^{-1}(T-\lambda)n_j$, for a~basis $n_1,\dots,n_k$ of~$N$, has
the required properties.
\end{proof}

\subsection{Eigenfunctions}\label{sec:eigen}

Every eigenfunction of $\Cp$ is the composition of the Koenigs function $h$ with an entire function $F$
that satisfies~$F(w+1)=\lambda F(w)$. We show which exponential terms of $F$ can occur,
and~that an eigenspace of finite dimension is spanned by eigenfunctions without zeros.

\medskip
In this subsection and~the next, $\varphi$ is of parabolic type with zero hyperbolic step, $h$ is the
map of~\eqref{eq:model} with $h(0)=0$, and~$V$ is the fundamental set from Section~\ref{sec:models}.
Let
\begin{equation}\label{eq:A}
A=\{c\in\C:e^{-ch}\in H^2\},\qquad A(\lambda)=\{c\in A:e^{-c}=\lambda\}\quad(\lambda\ne0).
\end{equation}
By~\eqref{eq:model}, $e^{-ch}\circ\varphi=e^{-c}e^{-ch}$. Hence every $c\in A$ gives
an~eigenvalue $e^{-c}$ of~$\Cp$, and~the functions $e^{-ch}$, $c\in A(\lambda)$, are linearly
independent eigenfunctions for~$\lambda$, since $h(\D)$ is open. The set $A$ is convex by
H\"older's inequality, contains~$0$ and~lies in the closed right half-plane, because the
spectral radius of $\Cp$ is~$1$. When $h$ is
univalent, $-A$ is the set of frequencies of the Koenigs domain $h(\D)$ in the sense
of~\cite[p.~3]{GG}, that is, of those $\mu$ for which $e^{\mu\zeta}$ belongs to the Hardy space
of~$h(\D)$. If~moreover $h(\D)+t\subset h(\D)$ for all $t\ge0$, then $-A$ is the point spectrum
of the generator of the semigroup of composition operators with the symbols $h^{-1}\circ(h+t)$, by
a~theorem of Siskakis; see \cite[Section~1.3]{Be} and~\cite[(5.1)]{KTZ}.

\medskip
The following lemma is a~special case of a~result of Cowen \cite[Lemma~4.1]{Co81}.

\begin{lemma}\label{lem:lift}
Let $\lambda\ne0$ and~let $f\in H^2$ satisfy~$f\circ\varphi=\lambda f$. There is an entire
function $F$ with $F(w+1)=\lambda F(w)$ and~$f=F\circ h$.
\end{lemma}

\begin{lemma}\label{lem:divide}
Let $\lambda\ne0$, let $F$ be an entire function with $F(w+1)=\lambda F(w)$ and~$F\circ h\in H^2$,
and~let~$F(w_*)=0$. Put~$q(w)=e^{2\pi iw}$. Then
\[
F_1=\frac{F}{q-q(w_*)}
\]
is entire, $F_1(w+1)=\lambda F_1(w)$, and~$F_1\circ h\in H^2$. If~$\ker(\Cp-\lambda)$ has finite
positive dimension, it is spanned by eigenfunctions without zeros.
\end{lemma}

\begin{proof}
The zeros of $F$ are invariant under translation by integers, with their orders, and~$q-q(w_*)$
has simple zeros exactly at the points $w_*+n$, $n\in\Z$. Hence $F_1$ is entire, and~it
satisfies $F_1(w+1)=\lambda F_1(w)$ because $q$ has period~$1$.

\medskip
If~$F=0$, then $F_1=0$. Otherwise choose $0<r<1/4$ such that $F$ and~$F'$ do not vanish on
$0<|w-w_*|\le2r$, and~a~smooth function
$\chi$ on $\C$ with $0\le\chi\le1$, equal to $1$ on $|w|\le r$ and~to $0$ on~$|w|\ge2r$. Let
\[
W(w)=\sum_{n\in\Z}|\lambda|^{2n}\chi(w-w_*-n).
\]
We claim that for some constants $C_1,C_2>0$,
\begin{equation}\label{eq:divide}
|F_1|^2\le C_1\bigl(|F|^2+W\bigr)\quad\text{and}\quad C_2|F|^2-W\ \text{is subharmonic on }\C.
\end{equation}
The function $q-q(w_*)$ has period~$1$, tends to $-q(w_*)\ne0$ as $\Ima w\to+\infty$ and~to
$\infty$ as $\Ima w\to-\infty$, so it is bounded away from $0$ outside the discs of radius $r$
about the points~$w_*+n$. Inside the $n$th disc, $|F_1(w)|=|\lambda|^n|F_1(w-n)|$, and~$F_1$ is
bounded on the disc about~$w_*$. This gives the first inequality. Off the annuli
$r\le|w-w_*-n|\le2r$ the function $W$ is locally constant and~$|F|^2$ is subharmonic. On the
annulus about $w_*$ the Laplacian $4|F'|^2$ of $|F|^2$ is bounded below by
a~positive constant, while $\Delta W=\Delta\chi(\cdot-w_*)$ is bounded. On the $n$th annulus
both Laplacians are multiplied by~$|\lambda|^{2n}$. This proves~\eqref{eq:divide}.

\medskip
By~\eqref{eq:divide}, $C_2|F\circ h|^2-W\circ h$ is subharmonic on~$\D$. Its mean over the
circle $|z|=r'$ is at least its value at~$0$, so the means of $W\circ h$ over these circles are
bounded by~$C_2\|F\circ h\|^2+W(0)$. The first inequality in~\eqref{eq:divide} then gives
$F_1\circ h\in H^2$.

\medskip
Suppose that $\ker(\Cp-\lambda)$ has finite positive dimension, and~let $f=F\circ h$ be a~nonzero
element, as in Lemma~\ref{lem:lift}. If~the zeros of $F$ fell into infinitely many classes
modulo~$\Z$, with representatives $a_1,a_2,\dots$, the functions
$(F/(q-q(a_j)))\circ h$ would be linearly independent elements of the kernel, since the
rational functions $1/(t-q(a_j))$ are linearly independent. Hence, dividing successively by
$q-q(a)$ for the finitely many classes, with their multiplicities, we get $F=F_0\,Q(q)$, where
$F_0$ is entire without zeros, $F_0(w+1)=\lambda F_0(w)$, $F_0\circ h\in H^2$, and~$Q$ is
a~polynomial of some degree~$d$. Since $|t|^j\le C(1+|Q(t)|)$ for $0\le j\le d$ and~$t\in\C$,
we have~$|F_0q^j|\le C(|F_0|+|F|)$. Thus the functions $(F_0q^j)\circ h$, $0\le j\le d$, are
eigenfunctions without zeros, and~$f$ is a~linear combination of them.
\end{proof}

\begin{lemma}\label{lem:modes}
Let $\lambda=e^{-c}\ne0$, and~let $F$ be an entire function with $F(w+1)=\lambda F(w)$
and~$F\circ h\in H^2$. Then
\[
F(w)=\sum_{k\in\Z}a_ke^{-d_kw},\qquad d_k=c-2\pi ik,
\]
with locally uniform convergence on~$\C$. If~$a_k\ne0$, then $td_k\in A$ for all sufficiently
small~$t>0$.
\end{lemma}

\begin{proof}
The function $e^{cw}F(w)$ is entire with period~$1$, so it is a~Laurent series in
$e^{2\pi iw}$, which gives the expansion. Fix $k$ with $a_k\ne0$ and~put~$d=d_k$. If~$d=0$ there
is nothing to prove, so let $d\ne0$, and~let~$y(w)=-\Rea(dw)/|d|$. This is a~real linear
function with gradient of length~$1$. Since $a_k=\int_0^1F(w+t)e^{d(w+t)}\,dt$ for every $w$,
\begin{equation}\label{eq:obstacle}
\max_{0\le t\le1}|F(w+t)|\ge|a_k|e^{-|\Rea d|}\exp\bigl(|d|\,y(w)\bigr),\qquad w\in\C.
\end{equation}

\medskip
Let~$g=F\circ h$. We prove that there are $\varepsilon>0$, $C$ and~$Y_0$ such that for $0<r<1$
and~$Y\ge Y_0$,
\begin{equation}\label{eq:tail}
\frac1{2\pi}\bigl|\{t\in[0,2\pi):y(h(re^{it}))\ge Y\}\bigr|\le Ce^{-\varepsilon Y}
+e^{-|d|Y/2}\|g\|^2.
\end{equation}
Fix $r$ and~$Y$, put $M=e^{|d|Y/4}$, and~let $v$ be the Poisson integral, in the disc $|z|<r$, of
the function
\[
\mathbf 1_{\{y(h(re^{it}))\ge Y\}}-M^{-2}|g(re^{it})|^2
\]
on the circle $|z|=r$. Then~$v\le1$, and~since $|g|^2$ is subharmonic, $v\le1-M^{-2}|g|^2$; in
particular $v\le0$ wherever~$|g|\ge M$. At points of $|z|=r$ where $y\circ h<Y$, the upper limit
of $v$ is at most~$0$. For real $s$ let
\[
B(s)=\max\Bigl\{0,\ \sup\{v(z):|z|<r,\ y(h(z))\le s\}\Bigr\}.
\]
We claim that there is $\eta<1$, independent of $r$ and~$Y$, such that
\begin{equation}\label{eq:decay}
B(s)\le\eta\,B(s+4),\qquad Y/2\le s<Y-4.
\end{equation}

\medskip
By the maximum principle on the set $\{|z|<r:y(h(z))<s\}$, it suffices to show that
$v(z)\le\eta B(s+4)$ when $y(h(z))=s$ and~$|g(z)|<M$. Fix such $z$ and~put~$w=h(z)$. Since
$y(w)\ge Y/2$, \eqref{eq:obstacle} gives, for $Y\ge Y_0$ with $Y_0$ large enough, a~point at
distance at most $1$ from $w$ in the open set~$\{|F|>M\}$. Each component of this set is
unbounded, by the maximum principle, so it contains a~path from that point to a~point at distance
$2$ from~$w$. For $1\le t\le2$ let $a(t)$ be the first point of the path at distance $t$
from~$w$; the first hitting parameter is monotone in~$t$, so $a$ is measurable. The function
\[
u(\zeta)=\int_1^2\log\frac2{|\zeta-a(t)|}\,dt
\]
is harmonic off the path, and~so on~$\{|F|\le M\}$. Since $|\zeta-a(t)|\ge\bigl||\zeta-w|-t\bigr|$
and~the integral of $\log^+(1/|x|)$ over $\R$ equals~$2$,
\[
u(w)=\int_1^2\log\frac2t\,dt=1-\log2>0,\qquad u\le0\ \text{ on }|\zeta-w|=4,\qquad
u\le C_0=2+\log2.
\]

\medskip
Let $O$ be the component containing $z$ of the set of $\xi$ with $|\xi|<r$, $|h(\xi)-w|<4$
and~$|g(\xi)|<M$. On $O$ we compare $v$ with the nonnegative harmonic function
\[
B(s+4)\Bigl(1-\frac{u\circ h}{C_0}\Bigr).
\]
Where $|h(\xi)-w|=4$ we have $y(h(\xi))\le s+4$, so $v\le B(s+4)$, while~$u\circ h\le0$. Where
$|g|=M$ we have~$v\le0$. At points of $|\xi|=r$ the upper limit of $v$ is at most $0$, since
$y\circ h\le s+4<Y$ there. The maximum principle gives
\[
v(z)\le B(s+4)\Bigl(1-\frac{1-\log2}{C_0}\Bigr),
\]
which is~\eqref{eq:decay} with~$\eta=1-(1-\log2)/C_0$.

\medskip
We now iterate~\eqref{eq:decay}. Each application raises the level $s$ by~$4$ and~gains
a~factor~$\eta$, and~between the levels $Y/2$ and~$Y$ there is room for $N$ applications, where
$N$ is the largest integer with $Y/2+4N<Y$; thus $N\ge Y/8-1$. Applying~\eqref{eq:decay}
successively with $s=Y/2,\,Y/2+4,\dots,Y/2+4(N-1)$, and~using $B\le1$ at the last level, we obtain
\[
B(Y/2)\le\eta^NB(Y/2+4N)\le\eta^{-1}e^{-\varepsilon Y},\qquad\varepsilon=\frac{\log(1/\eta)}8.
\]
Since $y(h(0))=0$, this gives $v(0)\le B(Y/2)\le Ce^{-\varepsilon Y}$. As $v(0)$
is the left-hand side of~\eqref{eq:tail} minus $M^{-2}$ times the mean of $|g|^2$ over $|z|=r$,
this proves~\eqref{eq:tail}.

\medskip
Finally, $|e^{-tdh}|^2=\exp(2t|d|\,y\circ h)$. If~$0<2t|d|<\min\{\varepsilon,|d|/2\}$,
then~\eqref{eq:tail} bounds the means of this function over the circles $|z|=r$ uniformly
in~$r$, so $e^{-tdh}\in H^2$ and~$td\in A$.
\end{proof}

\medskip
Recall that $F\in H^2$, $F\ne0$, is \emph{outer} if~$\log|F|$ is the Poisson integral of the
boundary values of $\log|F|$ on~$\T$ \cite[p.~24]{Du}.

\begin{lemma}\label{lem:H1}
Let $\varphi$ be of parabolic type with zero hyperbolic step, and~let $h$ be its Koenigs function,
with $h(0)=0$. Suppose that $e^{-c_1h}$ and~$e^{-c_2h}$ belong to~$H^2$ for some nonzero
$c_1,c_2\in\C$ with $c_2/c_1\notin\R$. Then $h\in H^1$, and~$e^{-ch}$ is outer whenever
$e^{-ch}\in H^2$.
\end{lemma}

\begin{proof}
Let~$c\in A$, that is, $e^{-ch}\in H^2$. The positive part of $-\Rea(ch)$ is at most $\frac12|e^{-ch}|^2$, so its means
over the circles $|z|=r$ are bounded. The mean of $\Rea(ch)$ over these circles is
$\Rea(ch(0))=0$. Hence the means of $|\Rea(ch)|$ are bounded. Applying this to $c_1$
and~$c_2$, we obtain bounded means for $|\Rea h|$
and~$|\Ima h|$, since these are real linear combinations of $\Rea(c_1h)$ and~$\Rea(c_2h)$.
Thus~$h\in H^1$. Consequently $h$ is the Poisson integral of its boundary function
\cite[Theorem~3.1]{Du}, so $\log|e^{-ch}|=-\Rea(ch)$ is the Poisson integral of the integrable
function $\log|e^{-ch}|$ on~$\T$. Hence $e^{-ch}$ is outer.
\end{proof}

\begin{corollary}\label{cor:cone}
Suppose that $A\subset\{c:|\Ima c|\le\kappa\Rea c\}$ for some~$\kappa\ge0$. Then for every $\lambda\ne0$
the set $A(\lambda)$ is finite, and~the functions $e^{-ch}$, $c\in A(\lambda)$, form a~basis of
$\ker(\Cp-\lambda)$.
\end{corollary}

\begin{proof}
Only finitely many points of $c+2\pi i\Z$ lie in the closed cone in the hypothesis, so
$A(\lambda)$ is finite. Let $F\circ h$ be a~nonzero element of $\ker(\Cp-\lambda)$, as in
Lemma~\ref{lem:lift}. By Lemma~\ref{lem:modes} every exponent $d_k$ with $a_k\ne0$ lies in the
cone, so only finitely many terms of the expansion of $F$ are nonzero, and~$F(w)=e^{-dw}Q(q(w))$
with $e^{-d}=\lambda$, $q(w)=e^{2\pi iw}$ and~$Q$ a~polynomial with~$Q(0)\ne0$. Dividing by
$q-t$ for the zeros $t$ of $Q$ and~applying Lemma~\ref{lem:divide} each time, we get
$e^{-dh}\in H^2$. As in the proof of Lemma~\ref{lem:divide}, $(e^{-dw}q^j)\circ h\in H^2$ for
$0\le j\le\deg Q$, that is, $d-2\pi ij\in A(\lambda)$. Hence $F\circ h$ is a~linear combination
of the functions $e^{-ch}$ with~$c\in A(\lambda)$.
\end{proof}

\subsection{Proof of Theorem~E and~consequences}\label{sec:structure}

The proof of Theorem~E starts from a~point outside the essential spectrum that is an eigenvalue.
Small powers of an eigenfunction without zeros produce eigenvalues accumulating at this point,
and~the finite dimension of the nearby kernels forces the logarithm of the eigenfunction to be
a~multiple of~$h$. The section ends with consequences for the location of points of positive
and~negative index.

\begin{proof}[Proof of Theorem~E]
Let $\lambda_0\notin\se(\Cp)$ be an eigenvalue of~$\Cp$. By Lemma~\ref{lem:zero-one},
$\lambda_0\ne0,1$. By Lemma~\ref{lem:divide}, $\ker(\Cp-\lambda_0)$ is spanned by eigenfunctions
without zeros. Let $f$ be one of them, normalized by $f(0)=1$, and~write $f=e^{-L}$ with $L$
analytic and~$L(0)=0$. Since $e^{-L\circ\varphi}=\lambda_0e^{-L}$, the function $L\circ\varphi-L$ is
constant, so
\[
L\circ\varphi=L+c_0,\qquad e^{-c_0}=\lambda_0,\quad c_0\ne0.
\]

\medskip
We first show that $A$ has nonempty interior. For $0<t<1$ we have
\[
|e^{-tL}|^2=|f|^{2t}\le1+|f|^2,
\]
so $e^{-tL}$ belongs to $H^2$ and~is an eigenfunction for~$e^{-tc_0}$. These eigenvalues tend to $\lambda_0$
as $t\to1$, and~they differ from $\lambda_0$ for $t$ close to~$1$. By~\ref{F7}, every point of
a~punctured disc about $\lambda_0$ is an eigenvalue. If~$A$ had empty interior, the convex set
$A$ would lie in a~line $\ell$ through~$0$. For an eigenvalue $\lambda\ne0$ with eigenfunction
$F\circ h$, some coefficient $a_k$ in Lemma~\ref{lem:modes} is nonzero, so $td_k\in\ell$ for small
$t>0$, and~$\lambda=e^{-d_k}\in\exp(-\ell)$. The set $\exp(-\ell)$ has empty interior, which is
a~contradiction.

\medskip
Next we show that $L=c_0h$. Choose $d$ in the interior of~$A$. Since $\se(\Cp)$ is closed, we can fix $s\in(0,1)$
such that $\lambda_*=e^{-c_*}$ does not belong to~$\se(\Cp)$, where
\[
c_*=sc_0+(1-s)d.
\]
For real $t$ close to $s$ the point
\[
d(t)=\frac{c_*-tc_0}{1-t}
\]
lies in $A$, since~$d(s)=d$. By H\"older's
inequality the functions
\[
e^{-tL}e^{-(1-t)d(t)h}=e^{-c_*h}e^{-t(L-c_0h)}
\]
belong to~$H^2$. Since $(L-c_0h)\circ\varphi=L-c_0h$, they are eigenfunctions for~$\lambda_*$.
If~$L-c_0h$ were not constant, they would be linearly independent for different $t$, because
$L-c_0h$ maps $\D$ onto an open set, and~$\ker(\Cp-\lambda_*)$ would have infinite dimension.
Hence $L-c_0h$ is constant, and~it vanishes at~$0$.

\medskip
Consequently every eigenfunction without zeros for $\lambda_0$ is a~multiple of $e^{-ch}$ for some~$c\in A(\lambda_0)$. Hence the functions $e^{-ch}$,
$c\in A(\lambda_0)$, form a~basis of $\ker(\Cp-\lambda_0)$, and~$A(\lambda_0)$ is finite and~not
empty.

\medskip
It remains to show that $\Cp-\lambda_0$ is surjective. We follow the argument of
\cite[Proposition~2.1]{Bo}, given there on $H^2$. Since $A$ has nonempty interior,
Lemma~\ref{lem:H1} shows that $f=e^{-ch}$ is outer for~$c\in A(\lambda_0)$. Let
$k\in H^2$ be orthogonal to the range of $\Cp-\lambda_0$, so that $\Cs k=\bar\lambda_0k$.
For a~polynomial $p$ and~$n\ge1$ we have $\Cp^n(fp)=\lambda_0^nf\,(p\circ\varphi_n)$, hence
\[
\langle fp,k\rangle=\lambda_0^{-n}\langle\Cp^n(fp),k\rangle=\langle f\,(p\circ\varphi_n),k\rangle,
\qquad\text{where}\quad\langle g,k\rangle=\int_\T g^*\,\overline{k^*}\,dm .
\]
The functions $p\circ\varphi_n$ are bounded by $\max_{\overline\D}|p|$ and~converge to $p(\omega)$
uniformly on compact subsets of~$\D$. Hence their Taylor coefficients converge to those of the
constant $p(\omega)$, and~their boundary functions converge to $p(\omega)$ weak-star in
$L^\infty(\T)$. Since $f^*\overline{k^*}\in L^1(\T)$, letting $n\to\infty$ we get
\[
\langle fp,k\rangle=p(\omega)\langle f,k\rangle.
\]
Thus $k$ is orthogonal to the functions~$(z-\omega)fp$. The function $(z-\omega)f$ is outer, so its polynomial multiples
are dense in $H^2$ by Beurling's theorem \cite[Theorem~7.4]{Du}. Hence~$k=0$. The range of
$\Cp-\lambda_0$ is closed and~dense, so $\Cp-\lambda_0$ is surjective.

\medskip
Now let~$\lambda\notin\se(\Cp)$. If~$A(\lambda)\ne\emptyset$, then $\lambda$ is an eigenvalue,
and~(a) follows from what we have just proved. If~$A(\lambda)=\emptyset$, then $\lambda$ is not an
eigenvalue, since the kernel at an eigenvalue outside $\se(\Cp)$ is spanned by the functions
$e^{-ch}$, $c\in A(\lambda)$. Then $\ind(\Cp-\lambda)$ is minus the codimension of
the range, and~it vanishes if~and~only if $\Cp-\lambda$ is invertible. This proves~(b). In both
cases $\ind(\Cp-\lambda)\ne0$ for $\lambda\in\sigma(\Cp)\setminus\se(\Cp)$, so
$\sigma(\Cp)=\sw(\Cp)$. If~$A$ has empty interior, then, as shown at the beginning of the proof,
no point outside $\se(\Cp)$ is an eigenvalue, so (b) applies and~$\ind(\Cp-\lambda)<0$ for every
$\lambda\in\sigma(\Cp)\setminus\se(\Cp)$.

\medskip
Finally we turn to the essential spectrum. It contains $0$ and~$1$ by Lemma~\ref{lem:zero-one},
and~every $\lambda$ with $A(\lambda)$ infinite, since the kernel of $\Cp-\lambda$ then has
infinite dimension. Let $c\in\partial A$ and~suppose that $\lambda_0=e^{-c}\notin\se(\Cp)$. There
are points of $A$ tending to $c$, so eigenvalues tend to~$\lambda_0$. Since the operators that are
bounded below form an open set, $\lambda_0$ is an eigenvalue, and~by the first part of the
proof the interior of $A$ is not empty and~$\Cp-\lambda_0$ is surjective with kernel of dimension~$k=\#A(\lambda_0)$.
Let $u_1,\dots,u_k$ be the maps of Lemma~\ref{lem:basis} on a~disc $\Delta$ about
$\lambda_0$. Choose points $z_1,\dots,z_k\in\D$ such that the matrix
\[
\Gamma(\lambda)=\bigl(u_j(\lambda)(z_i)\bigr)_{i,j=1}^k
\]
is invertible for $\lambda=\lambda_0$; shrinking~$\Delta$, it is invertible for~$\lambda\in\Delta$.
Let $\Delta'$ be a~disc about $c$ with $e^{-d}\in\Delta$ for~$d\in\Delta'$. For $d\in\Delta'$ let
$a(d)\in\C^k$ be the solution of
\[
\Gamma(e^{-d})\,a(d)=\bigl(e^{-dh(z_i)}\bigr)_{i=1}^k,\qquad\text{and~put}\qquad
g_d=\sum_{j=1}^ka_j(d)\,u_j(e^{-d}).
\]
Then $a$ is analytic, and~so is $d\mapsto g_d(z)$ for each~$z\in\D$. If~$d\in \Delta'\cap A$, then
$e^{-dh}$ belongs to $\ker(\Cp-e^{-d})$, so it is a~combination of the functions
$u_j(e^{-d})$, and~its coefficients are $a(d)$, since it takes the values $e^{-dh(z_i)}$
at the points~$z_i$. Thus $g_d=e^{-dh}$ for~$d\in \Delta'\cap A$. The set $A$ is convex with nonempty
interior, so $\Delta'$ meets this interior in a~nonempty open set. For each $z\in\D$, the analytic
functions $d\mapsto g_d(z)$ and~$d\mapsto e^{-dh(z)}$ agree on this open set, hence on~$\Delta'$.
Therefore $e^{-dh}=g_d\in H^2$ for every $d\in \Delta'$, that is, $\Delta'\subset A$. This contradicts
$c\in\partial A$.
\end{proof}

\begin{corollary}\label{cor:radius}
Suppose that $A$ has nonempty interior, and~let $r_A=\inf\{|e^{-c}|:c\in A\}$. Let
$\lambda\notin\se(\Cp)$. If~$\ind(\Cp-\lambda)<0$, then $|\lambda|<r_A$, and~if
$\ind(\Cp-\lambda)>0$, then~$|\lambda|>r_A$. If~$r_A=0$, then
\[
\sigma(\Cp)=\sw(\Cp)=\se(\Cp)\cup\exp(-A).
\]
If~moreover $A\subset\{c:|\Ima c|\le\kappa\Rea c\}$ for some $\kappa\ge0$, then $\se(\Cp)$ is the set of
those $\lambda$ for which $\Cp-\lambda$ is not surjective.
\end{corollary}

\begin{proof}
By Lemma~\ref{lem:H1}, $e^{-ch}$ is outer for every~$c\in A$. Let $|\lambda|>r_A$ and~choose
$c\in A$ with $\mu=e^{-c}$ of modulus less than~$|\lambda|$. If~$k\in H^2$ is orthogonal
to the range of $\Cp-\lambda$, then $\Cs k=\bar\lambda k$, and, with $f=e^{-ch}$ and~a~polynomial~$p$,
\[
|\langle fp,k\rangle|=|\mu/\lambda|^n\,|\langle f\,(p\circ\varphi_n),k\rangle|
\le|\mu/\lambda|^n\,\|k\|\,\|f\|\max_{\overline\D}|p|\to0.
\]
By Beurling's theorem $k=0$, so $\Cp-\lambda$ has dense range. Hence no point $\lambda$ with
$|\lambda|>r_A$ has negative index, and~by~\ref{F4} neither does a~point with~$|\lambda|=r_A$.
If~$\ind(\Cp-\lambda)>0$, then $\lambda=e^{-c}$ with $c\in A$ by Theorem~E, and~$c\notin\partial A$,
since~$\lambda\notin\se(\Cp)$. So $c$ is an interior point of $A$, and~$|\lambda|=e^{-\Rea c}>r_A$.

\medskip
If~$r_A=0$, every point of $\sigma(\Cp)\setminus\se(\Cp)$ has positive index, so it lies in
$\exp(-A)$ by Theorem~E. Under the last hypothesis every kernel $\ker(\Cp-\lambda)$, $\lambda\ne0$,
has finite dimension by Corollary~\ref{cor:cone}. Thus, for $\lambda\ne0$, the operator
$\Cp-\lambda$ is Fredholm if~and~only if~it is surjective. For $\lambda=0$ both fail, since $\Cp$ is
injective and~$0\in\se(\Cp)$.
\end{proof}

\medskip
The hypotheses of Corollary~\ref{cor:radius} hold whenever $h(\D)$ lies in a~translate of an open
sector $S$ and~$h(V)$ contains a~translate of an open sector $S'$, both with vertex~$0$, of openings
less than~$\pi$, and~containing the positive half-axis. Indeed, if~$\Rea(c\zeta)>0$ for all
$\zeta\in\overline S\setminus\{0\}$, then $e^{-ch}$ is bounded, and~these $c$ form a~nonempty open
cone in the right half-plane. Conversely, let $c\in A$, let $\tau$ be a~conformal map of $\D$ onto
the translate $b+S'$ contained in $h(V)$, and~let $\eta$ be the inverse of $h$ on~$V$. By
Littlewood's subordination principle \cite[Corollary~3.7]{CM}, $e^{-c\tau}=e^{-ch}\circ\eta\circ\tau$
belongs to~$H^2$, so by~\eqref{eq:point} the function $e^{-c\zeta}$ grows at most polynomially
along each ray from $b$ into~$b+S'$. Hence $\Rea(c\zeta)\ge0$ for $\zeta\in S'$, and~$c$ lies in
a~closed cone $\{|\Ima c|\le\kappa\Rea c\}$ determined by~$S'$.

\begin{corollary}\label{cor:disc}
Suppose that $A$ contains a~sector $\{c\ne0:\theta_1<\arg c<\theta_2\}$ with $\theta_1<\theta_2$
and~$\theta_1=-\pi/2$ or~$\theta_2=\pi/2$. Then $\sigma(\Cp)=\se(\Cp)=\overline\D$. This is the
case if, for every $\varepsilon>0$, the set $h(\D)$ lies in a~translate of the sector
$\{|\arg\zeta|<\varepsilon\}$.
\end{corollary}

\begin{proof}
Let $0<|\lambda|<1$ and~$a=-\log|\lambda|$. The numbers $c$ with $e^{-c}=\lambda$ form a~sequence
$a+i(b+2\pi k)$, $k\in\Z$, and~infinitely many of them lie in the sector, since
$\arg(a+ib')\to\pm\pi/2$ as~$b'\to\pm\infty$. So $A(\lambda)$ is infinite and~$\lambda\in\se(\Cp)$
by Theorem~E. As $\se(\Cp)$ is closed and~the spectral radius is~$1$,
$\sigma(\Cp)=\se(\Cp)=\overline\D$. Under the second hypothesis $A$ contains the open right
half-plane. Indeed, if~$\Rea c>0$, choose $\varepsilon>0$ with
$|\arg c|<\pi/2-\varepsilon$ and~$b$ with $h(\D)\subset b+\{|\arg\zeta|<\varepsilon\}$. Then
$\Rea(c(h-b))>0$, so $e^{-ch}$ is bounded and~$c\in A$.
\end{proof}

\medskip
The second hypothesis of Corollary~\ref{cor:disc} holds, for instance, when $h(\D)$ lies in
a~translate of a~region $\{x+iy:x>|y|^\gamma\}$ with~$\gamma>1$.

\begin{corollary}\label{cor:nonblaschke}
Suppose that $\sum_n(1-|\varphi_n(z)|)=\infty$ for some~$z\in\D$. Then every eigenspace of $\Cp$ has
dimension at most~$1$, and~$A=\{t(1+i\beta):t\in J\}$ for some $\beta\in\R$ and~an interval
$J\subset[0,\infty)$ containing~$0$. The point spectrum of $\Cp$ is $\exp(-A)$, and~it is contained
in~$\se(\Cp)$. In particular $\ind(\Cp-\lambda)\le0$ for every~$\lambda\notin\se(\Cp)$.
\end{corollary}

\begin{proof}
We follow the arguments of \cite[Propositions~2.7 and~2.8]{Bo}. By the Schwarz--Pick lemma the
numbers $1-|\varphi_n(z)|$ for two starting points are comparable, uniformly in~$n$, and~so are
the numbers $1-|\varphi_{n+j}(z)|$ for~$0\le j<q$. Hence $\sum_k(1-|\varphi_{kq}(z)|)=\infty$ for
every $z\in\D$ and~$q\ge1$. A~nonzero eigenfunction of $\Cp^q$ vanishing at $z$ vanishes on the
orbit of $z$ under $\varphi_q$, which is a~sequence of distinct points violating the Blaschke
condition. So nonzero eigenfunctions of $\Cp^q$ have no zeros. If~$\Cp$ had two linearly
independent eigenfunctions for eigenvalues $\lambda_1,\lambda_2$ with $\lambda_1^q=\lambda_2^q$,
a~nontrivial linear combination of them would be an eigenfunction of $\Cp^q$ with a~zero. Hence
the eigenspaces of $\Cp$ have dimension at most~$1$, and~the ratio of two distinct eigenvalues of
$\Cp$ is not a~root of unity.

\medskip
Let $e^{-L}$ be an eigenfunction with $L(0)=0$ and~$L\circ\varphi=L+c$. For $0\le s\le1$ the function
$e^{-sL}$ is an eigenfunction for~$e^{-sc}$. If~$\Rea c=0\ne\Ima c$, some $e^{-sc}$ is a~root
of unity different from~$1$, while $1$ is an eigenvalue. If~$c$ and~$c'$ are two such increments
with positive real parts and~$\Ima c/\Rea c\ne\Ima c'/\Rea c'$, then for small $a>0$ the
eigenvalues $e^{-ac/\Rea c}$ and~$e^{-ac'/\Rea c'}$ have equal moduli, and~for suitable $a$ their
ratio is a~root of unity different from~$1$. Hence all the increments lie on one ray from~$0$.
The set $A$ consists of increments, so it has the asserted form. In particular $A$ lies in a~closed
cone as in Corollary~\ref{cor:cone}, which therefore gives~$\sigma_p(\Cp)=\exp(-A)$. As $A$ has
empty interior, $A\subset\partial A$, so $\exp(-A)\subset\exp(-\partial A)\subset\se(\Cp)$ by
Theorem~E, and~the last assertion
follows from Theorem~E(b).
\end{proof}

\subsection{Koenigs domains bounded by Lipschitz graphs}\label{sec:graph}

In this subsection we prove Theorem~F. The proof has four steps.

\medskip
First, for $\lambda\ne0$ the operator $\Cp-\lambda$ has the same \emph{Fredholm data} as
$T_1-\lambda$, that is, kernels and~cokernels of equal dimensions, and~ranges that are closed or
not simultaneously, where $T_1F=F(\cdot+1)$ is the translation on the Hardy space $X$ of a~domain
$\Omega$ sandwiched between two horizontal translates of~$h(\D)$ (Lemma~\ref{lem:transfer}).

\medskip
Second, let $D$ be the derivative, the generator of the translation semigroup $(T_t)_{t\ge0}$.
Then
\[
T_1-\lambda=P_{c_1}\cdots P_{c_k}Q
\]
with $Q$ invertible and~$P_{c_j}$ having the same kernel and~range as $D+c_j$, where
$e^{-c_j}=\lambda$ (Lemma~\ref{lem:prod}); so it suffices to decide when the differential
operator $D+c$ is Fredholm.

\medskip
Third, when $\Omega$ is bounded by a~Lipschitz graph, $D+c$ has the
same kernel, cokernel and~closedness of range as the operator $v\mapsto v'/\gamma'+cv$ on a~curve
$\gamma$ parallel to~$\partial\Omega$ (Lemma~\ref{lem:compare}).

\medskip
Fourth, sampling at integer
points turns this operator into a~difference operator $x_{n+1}-\theta_nx_n$ on~$\ell^2(\Z)$,
which is Fredholm exactly when the products $\theta_{k-1}\cdots\theta_n$ have exponential
dichotomy on each half-line (Lemma~\ref{lem:line}); these products are controlled by the slopes
of the boundary of~$\Omega$, which gives the sets $I_\pm$ in Theorem~F.

\begin{definition}\label{def:HG}
Let $G\ne\C$ be a~simply connected domain, and~let $\tau$ be a~conformal map of $\D$ onto~$G$.
The \emph{Hardy space} $H^2(G)$ is the space of analytic functions $F$ on $G$ such that
$F\circ\tau\in H^2$, with the norm
\[
\|F\|=\|F\circ\tau\|.
\]
\end{definition}

\medskip
Equivalently, $F\in H^2(G)$ if~and~only if~$|F|^2$ has a~harmonic majorant on~$G$
\cite[Section~10.1]{Du}. Another choice of $\tau$ gives an equivalent norm, by Littlewood's
subordination principle applied to the automorphism of $\D$ relating the two conformal maps.

\begin{lemma}\label{lem:transfer}
Let $\varphi$ be an analytic self-map of $\D$ and~$h$ an analytic function on $\D$ with
$h\circ\varphi=h+1$. Let $G\ne\C$ be a~simply connected domain with $G+t\subset G$ for $t\ge0$,
and~suppose that $G+H\subset h(\D)\subset G$ for some $H\ge0$ and~that $h$ is injective on
$\varphi_N(\D)$ for some integer~$N\ge0$. Let $T$ be the operator $F\mapsto F(\cdot+1)$ on
$H^2(G)$. Then for $\lambda\ne0$ the operators $\Cp-\lambda$ and~$T-\lambda$ have isomorphic
kernels and~isomorphic algebraic cokernels, and~the range of one of them is closed if~and~only
if~the range of the other is closed. The map $F\mapsto F\circ h$ is an isomorphism of
$\ker(T-\lambda)$ onto~$\ker(\Cp-\lambda)$.
\end{lemma}

\begin{proof}
Since $h(\varphi_N(z))=h(z)+N$, the map $h$ is a~bijection of $\varphi_N(\D)$ onto $h(\D)+N$; let
$\eta$ be its inverse. If~$v\in h(\D)+N$, then $\varphi(\eta(v))\in\varphi_N(\D)$
and~$h(\varphi(\eta(v)))=v+1$, so $\eta(v+1)=\varphi(\eta(v))$. Fix an integer~$n_0\ge N+H$. Then
$G+n_0\subset G+H+N\subset h(\D)+N$, and~we may define
\[
J_1F=F\circ h,\qquad J_2g(\zeta)=g(\eta(\zeta+n_0)),
\]
for $F\in H^2(G)$, $g\in H^2$ and~$\zeta\in G$. In disc coordinates both are composition operators
with analytic self-maps of $\D$, so $J_1\colon H^2(G)\to H^2$ and~$J_2\colon H^2\to H^2(G)$ are bounded
by Littlewood's subordination principle. We have $J_1T=\Cp J_1$ and~$J_2\Cp=TJ_2$, and,
since $\varphi_{n_0}=\eta\circ(h+n_0)$,
\[
J_2J_1=T^{n_0},\qquad J_1J_2=\Cp^{n_0}.
\]
Hence $J_1$ and~$J_2$ map kernels into kernels and~ranges into ranges, and~induce maps between the
kernels and~between the algebraic cokernels of $T-\lambda$ and~$\Cp-\lambda$. Since
$T^{n_0}-\lambda^{n_0}$ is divisible by $T-\lambda$, the operator $T^{n_0}$ acts as
$\lambda^{n_0}$ on $\ker(T-\lambda)$ and~on the cokernel of $T-\lambda$, and~similarly for~$\Cp$.
So the induced maps are isomorphisms. In particular the range of $T-\lambda$ is the preimage under
$J_1$ of the range of $\Cp-\lambda$, and~the range of $\Cp-\lambda$ is the preimage under $J_2$ of the
range of $T-\lambda$, which proves the assertion on closed ranges.
\end{proof}

\medskip
For the rest of this subsection $f\colon\R\to\R$ has Lipschitz constant $L$,
\[
\Omega=\Omega_f=\{x+iy:x>f(y)\}
\]
(domains of this form also appear in~\cite{BGY}),
$b(y)=f(y)+iy$, and~$X=H^2(\Omega)$, defined by a~conformal map $\tau$ of $\D$ onto $\Omega$ with
$\tau(1)=\infty$ in the boundary correspondence. Put $\zeta_0=\tau(0)$. For $z$ in the cone
$\mathcal K=\{z:\Rea z>L|\Ima z|\}$ we have $\Omega+z\subset\Omega$, and~$T_zF(\zeta)=F(\zeta+z)$
defines an operator on~$X$; let $T_0$ be the identity. By \cite[Corollary~3.7]{CM},
\begin{equation}\label{eq:growth}
\|T_z\|\le\exp\bigl(d_\Omega(\zeta_0,\zeta_0+z)\bigr).
\end{equation}
On a~closed subcone of $\mathcal K\cup\{0\}$ the distance from $\zeta_0+tz$, $0\le t\le1$, to
$\partial\Omega$ is at least a~constant times $1+t|z|$, so $\|T_z\|\le C(1+|z|)^M$ there. Moreover,
for every $\delta>0$ there are constants $C$ and~$N$, depending only on $\delta$, such that
\begin{equation}\label{eq:poly}
|F(w)|\le C\|F\|\,(1+|w|)^{N}\qquad\text{if }F\in X\text{ and }\Rea w-f(\Ima w)\ge\delta.
\end{equation}
Indeed, join $w$ to $\zeta_0$ by moving horizontally to the line $\Rea\zeta=K(1+|w|)$, with
a~large constant~$K$, then vertically, and~then horizontally. The horizontal parts have hyperbolic
length $O(\log(2+|w|))$, with a~constant depending on~$\delta$, and~the vertical part has length $O(1)$, so~\eqref{eq:poly} follows
from~\eqref{eq:point}.

\medskip
The family $(T_t)_{t\ge0}$ is a~strongly continuous semigroup. Indeed, for $F=p\circ\tau^{-1}$ with
$p$ a~polynomial, $F$ is uniformly continuous on the closure of $\Omega$ in the Riemann sphere,
so $T_tF\to F$ uniformly; such $F$ are dense in $X$, and~$\|T_t\|$ is bounded for~$t\le1$. The map
$z\mapsto T_z$ is analytic on $\mathcal K$ in the operator norm: on a~small circle in
$\mathcal K$, Cauchy's formula applied pointwise and~Minkowski's inequality on the circles $|u|=r$
bound the Taylor coefficient operators geometrically. The same argument applies to the semigroups
$(T_{tv})_{t\ge0}$, $v\in\mathcal K$. The generator of $(T_t)$ is
\[
DF=F',\qquad\operatorname{dom}D=\{F\in X:F'\in X\},
\]
because point evaluations are continuous on $X$ and~$T_tF-F=\int_0^tT_sF'\,ds$ when~$F'\in X$.
The generator of $(T_{tv})$ is $vD$, with the same domain.

\medskip
Let $\mathcal A$ be the closed subalgebra of the algebra of bounded operators on $X$ generated by
the identity and~the operators $T_t$, $t>0$. Since $T_sT_t=T_{s+t}$, it is a~commutative Banach
algebra with identity, and~by Gelfand theory an element of $\mathcal A$ is invertible
in~$\mathcal A$ if~and~only if~no character of $\mathcal A$ vanishes at it
\cite[Theorem~11.5]{Ru}. The map $t\mapsto T_t$ is continuous in the operator norm on $(0,\infty)$,
as shown above, and~$\|T_t\|\le C(1+t)^M$ for $t\ge0$. Hence, for $c\in\C$, the integrals
\[
R=\int_0^\infty e^{-t}T_t\,dt,\qquad S_c=\int_0^1e^{-c(1-t)}T_t\,dt
\]
converge in the operator norm: they are limits of integrals over $[\varepsilon,1/\varepsilon]$
and~over $[\varepsilon,1]$ of norm continuous functions, while the integrals over $[0,\varepsilon]$
have norm at most~$C\varepsilon$. Thus $R$ and~$S_c$ belong to~$\mathcal A$. Since $D$ generates
$(T_t)$ and~$\|T_t\|$ grows at most polynomially, $1$ lies in the resolvent set of~$D$ and
\[
R=(1-D)^{-1}
\]
\cite[Theorem~II.1.10]{EN}. In particular $R$ maps $X$ onto $\operatorname{dom}D$ and~$DR=R-1$, so
\[
P_c=(D+c)R=(1+c)R-1\in\mathcal A.
\]
The operator $D+c$ is closed and~unbounded on~$X$. As usual for closed operators
\cite[Section~IV.5.1]{Kt}, its kernel and~range are
\[
\ker(D+c)=\{F\in\operatorname{dom}D:F'+cF=0\},\qquad(D+c)(\operatorname{dom}D)\subset X,
\]
and~$D+c$ is \emph{Fredholm} if~its kernel has finite dimension and~its range is closed and~of
finite codimension in~$X$. Equivalently, $D+c$ is Fredholm as a~bounded operator from
$\operatorname{dom}D$, with the graph norm $\|F\|+\|F'\|$, to~$X$.

\begin{lemma}\label{lem:prod}
Let~$0<|\lambda|\le1$, and~let $c_1,\dots,c_k$ be the numbers $c$ with $e^{-c}=\lambda$ for which
some character $\chi$ of $\mathcal A$ satisfies $\chi(T_t)=e^{-ct}$ for all~$t>0$. These numbers
are finitely many, and
\[
T_1-\lambda=P_{c_1}\cdots P_{c_k}Q
\]
with $Q$ invertible in~$\mathcal A$. If~$e^{-c}=\lambda$ and~$c\ne c_1,\dots,c_k$, then $D+c$ is
a~bijection of $\operatorname{dom}D$ onto~$X$. Moreover, $T_1-\lambda$ is Fredholm if~and~only
if~$D+c_j$ is Fredholm for every~$j$, and~then
\[
\dim\ker(T_1-\lambda)=\sum_{j=1}^k\dim\ker(D+c_j),\qquad
\operatorname{codim}(T_1-\lambda)(X)=\sum_{j=1}^k\operatorname{codim}(D+c_j)(\operatorname{dom}D).
\]
\end{lemma}

\begin{proof}
Let~$e^{-c}=\lambda$. For $F\in X$ the function $S_cF$ lies in $\operatorname{dom}D$, and
\[
(D+c)S_cF=\int_0^1\frac d{dt}\bigl(e^{-c(1-t)}T_tF\bigr)\,dt=T_1F-e^{-c}F,
\]
that is, $(D+c)S_c=T_1-\lambda$. Hence
\[
(T_1-\lambda)R=P_cS_c,\qquad T_1-\lambda=P_c\bigl((1+c)S_c-(T_1-\lambda)\bigr).
\]
Let $\chi$ be a~character of~$\mathcal A$. The function $t\mapsto\chi(T_t)$ on $t>0$ is continuous
and~multiplicative, and~it grows at most polynomially, so either it vanishes identically or
$\chi(T_t)=e^{zt}$ with~$\Rea z\le0$. In the first case $\chi(P_c)=-1$, and~in the second
\[
\chi(R)=\int_0^\infty e^{-t}e^{zt}\,dt=\frac1{1-z},\qquad\chi(P_c)=\frac{1+c}{1-z}-1=\frac{z+c}{1-z}.
\]
Thus $\chi(P_c)=0$ if~and~only if~$\chi(T_t)=e^{-ct}$ for all~$t>0$.

\medskip
The numbers $c_1,\dots,c_k$ are finitely many. Otherwise there are characters $\chi_n$
with $\chi_n(T_t)=e^{-c_nt}$, $e^{-c_n}=\lambda$ and~$|\Ima c_n|\to\infty$, and~with
$t_n=\pi/|\Ima c_n|$ we get $|\chi_n(T_{1+t_n})-\chi_n(T_1)|\ge|\lambda|$,
contradicting~$\|T_{1+t_n}-T_1\|\to0$. For any other $c$ with $e^{-c}=\lambda$, no character
vanishes at $P_c$, which is therefore invertible in~$\mathcal A$; as $R$ is a~bijection of $X$
onto $\operatorname{dom}D$, so is $D+c=P_cR^{-1}$ of $\operatorname{dom}D$ onto~$X$. If~$k=0$, no character
vanishes at $T_1-\lambda$, which is therefore invertible, and~the lemma holds with $Q=T_1-\lambda$
and~the empty product equal to~$1$. Let~$k\ge1$.

\medskip
The elements $P_{c_j}=(1+c_j)(R-r_j)$, with $r_j=1/(1+c_j)$, are linear polynomials in $R$
with distinct roots $r_j$, since $\Rea c_j\ge0$ and~the $c_j$ are distinct. Lagrange
interpolation of the constant polynomial $1$ at the nodes $r_1,\dots,r_k$, as in the proof of
Lemma~\ref{lem:separate}, gives
\[
1=\sum_{j=1}^k\beta_j\prod_{i\ne j}P_{c_i},\qquad
\beta_j=\prod_{i\ne j}\frac1{(1+c_i)(r_j-r_i)}.
\]
Writing $T_1-\lambda=P_{c_j}Q_j$ with
$Q_j=(1+c_j)S_{c_j}-(T_1-\lambda)$, we get $T_1-\lambda=P_{c_1}\cdots P_{c_k}Q$ with
$Q=\sum_j\beta_jQ_j$. Let $\chi$ be a~character. If~$\chi(P_{c_j})=0$, then $\chi(T_t)=e^{-c_jt}$,
so $\chi(P_{c_i})\ne0$ and~hence $\chi(Q_i)=0$ for $i\ne j$, while $\chi(Q_j)=(1+c_j)\lambda$
and~$\beta_j\prod_{i\ne j}\chi(P_{c_i})=1$. Thus~$\chi(Q)\ne0$. If~$\chi(P_{c_j})\ne0$ for
all~$j$, then $\chi(T_1)\ne\lambda$, so $\chi(Q)\ne0$ as well. Hence $Q$ is invertible in
$\mathcal A$.

\medskip
A~product of commuting operators is Fredholm if~and~only if~each factor is Fredholm. For commuting
operators $V_1,V_2$ with $\Gamma_1V_1+\Gamma_2V_2=1$, where $\Gamma_1,\Gamma_2$ commute with them,
we have
\[
\ker V_1V_2=\ker V_1\oplus\ker V_2,\qquad X/V_1V_2X\cong X/V_1X\oplus X/V_2X,
\]
the isomorphism being induced by~$x\mapsto(x+V_1X,x+V_2X)$. Applying this repeatedly to the factors $P_{c_j}$ proves the additivity.
Finally, $R$ maps $X$ onto $\operatorname{dom}D$, so $P_c=(D+c)R$ has the same range as~$D+c$. It
also has the same kernel, since $R^{-1}=1-D$ acts on $\ker(D+c)$ as multiplication by~$1+c\ne0$.
\end{proof}

\medskip
If~$c\ne0$ is purely imaginary, choose $v\in\mathcal K$ with~$\Rea(cv)<0$. Since $vD$ generates
$(T_{tv})_{t\ge0}$, whose norms grow at most polynomially,
\[
(D+c)^{-1}=-v\int_0^\infty e^{cvt}\,T_{tv}\,dt .
\]
By Lemma~\ref{lem:prod}, $T_1-\lambda$ is invertible for $|\lambda|=1$, $\lambda\ne1$. It is also
invertible for $|\lambda|>1$, since $\|T_n\|$ grows at most polynomially.

\medskip
Let $\mu$ be the measure on $\R$ whose image under $b$ is the harmonic measure of $\Omega$
at~$\zeta_0$, and~put $w_n=\mu([n,n+1])$ for $n\in\Z$, $w(y)=w_{\lfloor y\rfloor}$, and~$\gamma(y)=b(y)+1$.
For $F\in X$ the boundary values $F(b(y))$ exist for $\mu$-almost every $y$, and~$\|F\|^2$ is
the integral of $|F\circ b|^2$ against~$\mu$.

\medskip
The next lemma collects the properties of $X$ that we need. They are close to known results on
Hardy spaces of Lipschitz domains \cite{Ke}, and~harmonic measure of a~Lipschitz domain is
doubling \cite{Da}. Our proof uses quasiconformal maps. Recall that an orientation preserving
homeomorphism $E$ between plane domains is \emph{quasiconformal} if~it belongs to the Sobolev
space $W^{1,2}_{\mathrm{loc}}$ and~there is $k<1$ with
\[
|\partial_{\bar z}E|\le k\,|\partial_zE|\qquad\text{almost everywhere}
\]
\cite[Chapter~II]{Ah}; bi-Lipschitz maps and~conformal maps are quasiconformal, and~so are their
compositions and~inverses. An increasing homeomorphism $\vartheta$ of $\R$ is
\emph{quasisymmetric} if
\[
\frac1C\le\frac{\vartheta(x+t)-\vartheta(x)}{\vartheta(x)-\vartheta(x-t)}\le C,\qquad x\in\R,\ t>0,
\]
for some~$C$. By the theorem of Beurling and~Ahlfors \cite{BA}, \cite[Chapter~IV]{Ah}, the boundary
values of a~quasiconformal self-map of a~half-plane fixing $\infty$ are quasisymmetric.

\begin{lemma}\label{lem:trace}
Let $f\colon\R\to\R$ be Lipschitz with constant~$L$, let $\Omega_f=\{x+iy:x>f(y)\}$ and~$b(y)=f(y)+iy$, and~let
$X=H^2(\Omega_f)$, defined by a~conformal map $\tau$ of $\D$ onto $\Omega_f$ with $\tau(1)=\infty$.
Let $\mu$ be the measure on $\R$ whose image under $b$ is the harmonic measure of $\Omega_f$
at~$\tau(0)$, let $w_n=\mu([n,n+1])$ for $n\in\Z$, and~let~$\gamma(y)=b(y)+1$. There are $C$
and~$M$ such that
\begin{equation}\label{eq:moderate}
w_n/w_k\le C(1+|n-k|)^M,\qquad n,k\in\Z,
\end{equation}
and,~for $F\in X$,
\begin{equation}\label{eq:sample}
\sum_{n\in\Z}w_n\sup_{n\le y\le n+1}|F(\gamma(y))|^2\le C\|F\|^2.
\end{equation}
Conversely, let $F$ be analytic on $\Omega_f$, continuous on $\overline{\Omega_f}$, with
$|F(\zeta)|\le C'(1+|\zeta|)^N$ on $\overline{\Omega_f}$ for some $C'$ and~$N$, and~with
$F\circ b\in L^2(\mu)$. Then $F\in X$, and~$\|F\|^2=\int|F\circ b|^2\,d\mu$.
\end{lemma}

\begin{proof}
Let $g$ be a~conformal map of $\Omega$ onto the right half-plane with $g(\infty)=\infty$
and~$g(\tau(0))=1$. Since $\partial\Omega\cup\{\infty\}$ is a~Jordan curve on the Riemann sphere,
$g$ extends to a~homeomorphism of the closures. The map
\[
\Psi(x+iy)=x+f(y)+iy
\]
is a~bi-Lipschitz map of the closed right half-plane onto~$\overline\Omega$, so $E=g\circ\Psi$ is a~quasiconformal
self-map of the right half-plane that extends to a~homeomorphism of its closure. Extended by
reflection across the imaginary axis, $E$ becomes a~quasiconformal map of $\C$ onto itself, as in
the proof of \cite[Corollary~VII.3.4]{GM}. By \cite[Proposition~VII.3.1]{GM}, there is $C_1$ with
\[
|E(z_1)-E(z)|\le C_1|E(z_2)-E(z)|\qquad\text{whenever }|z_1-z|=|z_2-z|.
\]

\medskip
Since $E(iy)=g(b(y))$, taking
$z,z_1,z_2$ on the imaginary axis shows that $\vartheta(y)=\Ima g(b(y))$ is an increasing
homeomorphism of $\R$ for which the images of adjacent intervals of equal length have comparable
lengths; that is, $\vartheta$ is quasisymmetric. Thus the measure $\nu$ with $\nu([s,t])=\vartheta(t)-\vartheta(s)$ is \emph{doubling}:
$\nu(2J)\le C\nu(J)$ for every interval $J$, where $2J$ has the same centre as $J$ and~twice its
length. Put~$\nu_n=\nu([n,n+1])$. Iterating the doubling property gives
\[
\frac{\nu_n}{\nu_k}\le C(1+|n-k|)^M,\qquad|\vartheta(k)-\vartheta(n)|\le C(1+|k-n|)^M\nu_n,
\]
and~comparing each unit interval with its neighbour closer to
$\vartheta^{-1}(0)$ shows that $1+|\vartheta|$ varies by a~bounded factor on each unit interval and~that
$\nu_n\le C(1+|\vartheta(n)|)$. Since $g$ maps harmonic measure of $\Omega$ at $\tau(0)$ to
harmonic measure of the right half-plane at~$1$, whose density on the imaginary axis is
$\pi^{-1}(1+y^2)^{-1}$, we obtain
\[
w_n\asymp\frac{\nu_n}{1+\vartheta(n)^2},
\]
and~\eqref{eq:moderate} follows, with $3M$ in place of~$M$.

\medskip
Divide each unit interval into the same, sufficiently large, number of equal pieces~$J$. For the
pieces of $[n,n+1]$, the Poisson kernel gives $\mu(J)\asymp\nu(J)/(1+\vartheta(n)^2)$, and~the doubling
property gives $\nu(J)\asymp\nu_n$, so~$\mu(J)\asymp w_n$. Let $W$ be a~closed disc
about $1$ contained in~$\mathcal K$.

\medskip
If~the pieces are short enough, a~disc of fixed radius about
$\gamma(y)$ is contained in $b(t)+W$ for all $y,t\in J$, and~the subharmonicity of $|F|^2$
gives
\[
\sup_{y\in J}|F(\gamma(y))|^2\le C\int_W|F(b(t)+z)|^2\,dA(z),\qquad t\in J.
\]
For $z\in W$ the function $T_zF$ is analytic in a~neighbourhood of~$\overline\Omega$, so its
boundary values are $F(b(t)+z)$ and~$\|T_zF\|^2=\int|F(b(t)+z)|^2\,d\mu(t)$. Integrating in $t$
against $\mu$ over $J$ and~summing over all pieces, we bound the left-hand side
of~\eqref{eq:sample} by $C\int_W\|T_zF\|^2\,dA(z)$, and~\eqref{eq:growth} gives~\eqref{eq:sample}.

\medskip
For the converse, $E^{-1}$ is quasiconformal on~$\C$. If~$|z|=r>0$, the points $0$ and~$2z$ lie on
the circle of radius $r$ about~$z$, so \cite[Proposition~VII.3.1]{GM} gives
\[
|E^{-1}(2z)-E^{-1}(0)|\le(C_2+1)\max_{|\zeta|=r}|E^{-1}(\zeta)-E^{-1}(0)|
\]
with $C_2$ independent of~$z$. Hence $E^{-1}$ grows at most polynomially, and~so does $g^{-1}=\Psi\circ E^{-1}$. Since
$g\circ\tau$ is a~Cayley transform, $|\tau(z)|\le C|1-z|^{-M'}$. Hence
$(1-z)^kF(\tau(z))$ is bounded for some integer~$k$.

\medskip
For $0<r<1$ the functions
$F(\tau(z))((1-z)/(1-rz))^k$ are bounded and~continuous on~$\overline\D\setminus\{1\}$. As $r\to1$
the squares of their moduli on $\T$ are dominated by $2^{2k}|F\circ\tau|^2$ and~converge to
$|F\circ\tau|^2$. Fatou's lemma on the circles $|z|=r'$ gives $F\circ\tau\in H^2$, with the
asserted norm.
\end{proof}

\medskip
Let $Y=L^2(\R,w(y)\,dy)$ and~define
\[
UF=F\circ\gamma,\qquad Bv=\frac{v'}{\gamma'},
\]
where $\operatorname{dom}B$ consists of the locally absolutely continuous functions $v\in Y$
with~$v'\in Y$. Here $1\le|\gamma'|\le1+L$ almost everywhere. By~\eqref{eq:sample}, $U\colon X\to Y$ is bounded.
If~$F\in\operatorname{dom}D$, then $(UF)'=\gamma'\,UF'$, so $UF\in\operatorname{dom}B$
and~$BUF=UDF$.

\medskip
The next lemma replaces $D+c$, which acts on analytic functions on~$\Omega$, by the first-order
differential operator $B+c$ on the curve $\gamma(\R)$, the translate of $\partial\Omega$ by~$1$:
restriction to this curve preserves kernels, cokernels and~closedness of ranges. The main step is
to extend, up to an element of the range of $B+c$, every function on the curve to an element
of~$X$, which we do by Cauchy integrals over the curve.

\medskip
For a~measurable function $v$ on $\R$ with $\int_\R|v(r)|(1+|r|)^{-1}\,dr<\infty$, the
\emph{Cauchy integral} of $v$ over the curve $\gamma$ is
\[
\mathcal Cv(\zeta)=\frac1{2\pi i}\int_\R\frac{v(r)\gamma'(r)}{\gamma(r)-\zeta}\,dr,\qquad
\zeta\in\C\setminus\gamma(\R);
\]
it is analytic on $\C\setminus\gamma(\R)$. Since $f$ is Lipschitz, $\gamma$ is locally absolutely
continuous with $1\le|\gamma'|\le(1+L^2)^{1/2}$ almost everywhere, so the integral converges
absolutely.

\medskip
We shall not need the $L^2$ boundedness of Cauchy integrals on Lipschitz curves. Instead, the
proof of the next lemma uses the finite differences $\sum_{j=0}^ma_j\,\mathcal Cv(\zeta+j)$ with
$a_j=(-1)^j\binom mj$, together with elementary estimates of their kernels, which decay like
$|r|^{-m-1}$; in particular, these differences are defined for functions $v$ of polynomial growth.

\begin{lemma}\label{lem:compare}
Let $X$, $Y$, $D$, $B$ and~$U$ be as above, and~let~$\Rea c>0$. Then $U$ maps $\ker(D+c)$ isomorphically onto $\ker(B+c)$ and~induces an
isomorphism of $X/(D+c)(\operatorname{dom}D)$ onto $Y/(B+c)(\operatorname{dom}B)$. The range of
$D+c$ is closed if~and~only if~the range of $B+c$ is closed.
\end{lemma}

\begin{proof}
We first show that
\begin{equation}\label{eq:pull}
U^{-1}\bigl((B+c)(\operatorname{dom}B)\bigr)=(D+c)(\operatorname{dom}D).
\end{equation}
The inclusion $\supset$ follows from $BU=UD$ on~$\operatorname{dom}D$. Conversely, let
$(B+c)v=UG$ with $v\in\operatorname{dom}B$ and~$G\in X$. Let $F$ be the solution of $F'+cF=G$ on
the simply connected domain $\Omega$ with~$F(\gamma(0))=v(0)$. Then $F\circ\gamma$ and~$v$ solve
the same linear differential equation on $\R$ with the same initial value, so~$UF=v$. On each unit
interval the supremum of $|v|$ is at most the sum of the $L^2$ norms of $v$ and~$v'$ there. Hence
these suprema, squared and~multiplied by $w_n$, have a~finite sum, and~by
\eqref{eq:moderate}
\[
\sup_{n\le y\le n+1}|v(y)|\le C(1+|n|)^{M/2},\qquad n\in\Z.
\]

\medskip
For $x\ge0$, integrating $F'+cF=G$ along the horizontal half-line from $\gamma(y)$ we get
\[
F(\gamma(y)+x)=e^{-cx}v(y)+\int_0^xe^{-c(x-t)}G(\gamma(y)+t)\,dt .
\]
By this formula, \eqref{eq:poly} applied to $G$, and~the polynomial growth of $v$, the function
$T_1F$ is continuous on $\overline\Omega$ and~grows at most polynomially. Its values on
$\partial\Omega$ are $T_1F(b(y))=v(y)$, and~$\int|v|^2d\mu<\infty$. By
Lemma~\ref{lem:trace}, $T_1F\in X$. The identity
\[
F=e^cT_1F-\int_0^1e^{ct}\,T_tG\,dt
\]
gives $F\in X$, and~$F'=G-cF\in X$. This proves~\eqref{eq:pull}. With $G=0$ it shows that $U$
maps $\ker(D+c)$ onto $\ker(B+c)$, and~$U$ is injective, as $\gamma(\R)$ is a~curve in~$\Omega$.

\medskip
Next we construct a~bounded operator $Z\colon Y\to X$ and~an integer $m$ such that
\begin{equation}\label{eq:mod}
e^{2c}UZv-(1-e^{-c})^mv\in(B+c)(\operatorname{dom}B),\qquad v\in Y.
\end{equation}
With $a_j=(-1)^j\binom mj$ as above, for real $t\notin\{0,-1,\dots,-m\}$ let
\[
\Lambda_tv(y)=-\sum_{j=0}^ma_j\,\mathcal Cv(\gamma(y)+t+j)
=-\frac1{2\pi i}\int_\R v(r)\gamma'(r)\sum_{j=0}^m\frac{a_j}{\gamma(r)-\gamma(y)-t-j}\,dr,
\]
and~let
\[
Zv(\zeta)=-\sum_{j=0}^ma_j\,\mathcal Cv(\zeta+2+j),
\]
so that~$UZ=\Lambda_2$.
Comparing real and~imaginary parts and~using the Lipschitz bound we get, for real $u$,
\[
|\gamma(r)-\gamma(y)-u|\ge(L+2)^{-1}(|r-y|+|u|).
\]
Since $\sum_{j=0}^ma_j/(z-j)=(-1)^mm!/\prod_{j=0}^m(z-j)$, the modulus of the integral kernel of $\Lambda_t$ is
at most $C_m(1+|r-y|)^{-m-1}$ for $|r-y|\ge1$, uniformly in $t$, and~at most
$C_m\sum_j(|r-y|+|t+j|)^{-1}$ for~$|r-y|<1$. Conjugating by $w^{1/2}$ multiplies the kernel by at
most $C(1+|r-y|)^{M/2}$, by~\eqref{eq:moderate}. If~$m>M/2$, the resulting kernel is dominated by
an integrable function of $r-y$, and~Young's inequality gives
\[
\|\Lambda_t\|_{Y\to Y}\le C_m\Bigl(1+\sum_{j=0}^m\log^+\frac1{|t+j|}\Bigr).
\]
In particular $\int_{-\infty}^2e^{ct}\Lambda_tv\,dt$ converges in~$Y$, since $\Rea c>0$.

\medskip
For $\zeta=b(y)+x$ with $x\ge0$ the
horizontal offsets in the definition of $Zv$ are $x+1+j\ge1$, so, for $n\le y\le n+1$,
\[
|Zv(b(y)+x)|\le C_m\sum_{k\in\Z}(1+|n-k|)^{-m-1}\|v\|_{L^2([k,k+1])}.
\]
After multiplication by $w_n^{1/2}$ the right-hand side is an $\ell^2$ sequence with norm at most
$C\|v\|_Y$. Hence $Zv$ is continuous on $\overline\Omega$, grows at most polynomially, and~its
boundary values have $L^2(\mu)$ norm at most~$C\|v\|_Y$. By Lemma~\ref{lem:trace}, $Z$ is bounded
from $Y$ into~$X$.

\medskip
In the sense of distributions in $(t,y)$,
\begin{equation}\label{eq:jump}
\partial_t\bigl(\gamma'(y)\Lambda_tv(y)\bigr)-\partial_y\Lambda_tv(y)=\gamma'(y)v(y)\sum_{j=0}^ma_j\,\delta_{-j}(t).
\end{equation}
\medskip
To see this, let $v$ be smooth with compact support. Since $\partial_{\bar z}(1/(\pi z))$ is the
Dirac measure at~$0$, $-2i\,\partial_{\bar z}\mathcal Cv$ is the measure $\int v(r)\gamma'(r)\delta_{\gamma(r)}\,dr$. The
change of variables $z=\gamma(y)+t+j$ has Jacobian determinant~$1$ and~turns
$\gamma'(y)\partial_t-\partial_y$ into $2i\,\partial_{\bar z}$; for a~Lipschitz graph this is
justified by first mollifying $\mathcal Cv$ in the plane. Summing over $j$ gives~\eqref{eq:jump} for such~$v$. These functions are dense in~$Y$, since $w$
is bounded above and~below on compact sets. By the bound on~$\|\Lambda_t\|$, the map
$v\mapsto(\Lambda_tv)_t$ is continuous from $Y$ into $L^1_{\mathrm{loc}}(\R,Y)$, so~\eqref{eq:jump} holds
for every~$v\in Y$.

\medskip
Differentiation in $t$ squares the denominators in the integral kernel of~$\Lambda_t$, and~$\sum_ja_j(z-j)^{-2}$
is the derivative of $-(-1)^mm!/\prod_j(z-j)$, so it is $O(|z|^{-m-2})$ at infinity. The argument
above therefore shows that $t\mapsto \Lambda_t$ is norm continuous on $\R\setminus\{0,-1,\dots,-m\}$.
Multiply~\eqref{eq:jump} by $e^{ct}$ and~integrate over $t<2$, using smooth cutoffs at $-\infty$
and~at~$2$. Since $\sum_ja_je^{-cj}=(1-e^{-c})^m$, the function
$\Phi_v=\int_{-\infty}^2e^{ct}\Lambda_tv\,dt$ satisfies
\[
\Phi_v'=\gamma'\bigl(e^{2c}\Lambda_2v-(1-e^{-c})^mv-c\Phi_v\bigr)
\]
in the sense of distributions on~$\R$. Here $\gamma'$ is only bounded and~measurable, but the
right-hand side lies in~$Y$, which is contained in~$L^1_{\mathrm{loc}}(\R)$. Hence $\Phi_v$ is
locally absolutely continuous, $\Phi_v\in\operatorname{dom}B$, and
\[
(B+c)\Phi_v=e^{2c}\Lambda_2v-(1-e^{-c})^mv=e^{2c}UZv-(1-e^{-c})^mv,
\]
which is~\eqref{eq:mod}.

\medskip
Finally, since $(1-e^{-c})^m\ne0$, \eqref{eq:pull} and~\eqref{eq:mod} show that $U$ induces an isomorphism
of the cokernels, and~also that $(B+c)(\operatorname{dom}B)$ is the preimage of
$(D+c)(\operatorname{dom}D)$ under~$Z$. Together with~\eqref{eq:pull} this gives the equivalence
of closed ranges.
\end{proof}

\medskip
Let $c=a(1+is)$ with $a>0$ and~$s\in\R$, and~put $r_n=\exp(-c(\gamma(n+1)-\gamma(n)))$. If~$v\in
\operatorname{dom}B$ and~$(B+c)v=g$, the values $v_n=v(n)$ satisfy
\begin{equation}\label{eq:diff}
v_{n+1}-r_nv_n=(\Pi g)_n=\int_n^{n+1}e^{-c(\gamma(n+1)-\gamma(t))}\gamma'(t)g(t)\,dt.
\end{equation}
The operator $\Pi$ maps $Y$ boundedly onto $\ell^2(w_n)$ and~has a~bounded right inverse: on the
$n$th interval, divide the prescribed value by the coefficient of $g(t)$ in the integral, whose
modulus is bounded above and~below. Conversely, if~$(v_n)\in\ell^2(w_n)$ solves~\eqref{eq:diff},
variation of constants on each interval $[n,n+1]$ gives $v\in\operatorname{dom}B$ with $v(n)=v_n$
and~$(B+c)v=g$, and~every $v\in\operatorname{dom}B$ has~$(v(n))\in\ell^2(w_n)$. Hence $B+c$ and~the
difference operator in~\eqref{eq:diff} on $\ell^2(w_n)$ have isomorphic kernels and~cokernels,
and~one has closed range if~and~only if~the other has. Since $w_{n+1}/w_n$ is bounded above
and~below, the substitution $x_n=w_n^{1/2}v_n$, with the $n$th equation multiplied by
$w_{n+1}^{1/2}$, turns this operator into
\[
(\Delta x)_n=x_{n+1}-\theta_nx_n,\qquad\theta_n=r_n(w_{n+1}/w_n)^{1/2},
\]
on~$\ell^2(\Z)$. The numbers $|\theta_n|$ and~$|\theta_n|^{-1}$ are bounded, and,~for $k>n$,
\begin{equation}\label{eq:prod}
\log|\theta_{k-1}\cdots\theta_n|=-a\bigl(f(k)-f(n)-s(k-n)\bigr)+\tfrac12\log(w_k/w_n),
\end{equation}
where the last term is $O(\log(2+k-n))$ by~\eqref{eq:moderate}.

\begin{lemma}\label{lem:line}
Let $(\theta_n)_{n\ge0}$ be complex numbers with $0<\inf|\theta_n|\le\sup|\theta_n|<\infty$, and~let
$(\Delta_+x)_n=x_{n+1}-\theta_nx_n$ on $\ell^2(\{0,1,\dots\})$. Then $\Delta_+$ is
Fredholm if~and~only if~there are $C,\delta>0$ such that one of the following holds for all
$k>n\ge0$.
\begin{enumerate}[label=\textup{(\roman*)}]
\item $|\theta_{k-1}\cdots\theta_n|\le Ce^{-\delta(k-n)}$. Then $\Delta_+$ is surjective with
kernel of dimension~$1$.
\item $|\theta_{k-1}\cdots\theta_n|\ge C^{-1}e^{\delta(k-n)}$. Then $\Delta_+$ is invertible.
\end{enumerate}
\end{lemma}

\begin{proof}
In case~(i), the solution of $\Delta_+x=y$ with $x_0=0$ is obtained by summing the recurrence
forward, and~in case~(ii) the unique solution in $\ell^2$ is obtained by summing it backward from
infinity. In both cases the solution operators have kernels dominated by summable geometric
sequences, and~the homogeneous solutions give the stated kernels.

\medskip
Conversely, the range of $\Delta_+$ contains every finitely supported sequence, which is solved
by a~finitely supported sequence, so a~Fredholm $\Delta_+$ is surjective, with kernel of dimension
at most~$1$. If~the kernel has dimension~$1$, replace $\theta_n$ by $e^\delta\theta_n$ with
$\delta>0$ small. The new operator is still Fredholm with index~$1$, hence surjective with
kernel of dimension~$1$, and~its restriction to $\{x:x_0=0\}$ has a~bounded inverse. Applied to the
unit vector at $n-1$, this inverse gives $|e^{\delta(k-n)}\theta_{k-1}\cdots\theta_n|\le C$ for
$k>n\ge1$, and~the bound on $\theta_0$ covers~$n=0$. If~$\Delta_+$ is invertible, replace
$\theta_n$ by~$e^{-\delta}\theta_n$. The inverse of the new operator maps the unit vector at $k-1$
to the finitely supported backward solution, whose $n$th entry has modulus
$e^{\delta(k-n)}/|\theta_{k-1}\cdots\theta_n|$ for~$n<k$. This gives~(ii).
\end{proof}

\begin{proof}[Proof of Theorem~F]
We first decide whether the range of $T_1-\lambda$ on~$X$ is closed, and~compute the dimensions
of its kernel and~cokernel. Let $0<|\lambda|<1$ and~let $c=a(1+is)$ with
$e^{-c}=\lambda$, so $a=-\log|\lambda|$ and~$s\in L_\lambda$. By Lemma~\ref{lem:compare} and~the
discussion after it, $D+c$ has kernel and~cokernel of the same dimensions as those of $\Delta$ on~$\ell^2(\Z)$,
and~its range is closed if~and~only if~that of~$\Delta$ is. Split $\Z$ into
$\{0,1,\dots\}$ and~$\{\dots,-1,0\}$, duplicating the variable $x_0$ and~imposing equality of its two
copies. On the negative half-line, read the equations backward, dividing the $n$th one by
$-\theta_n$. This gives two operators of the form in Lemma~\ref{lem:line}, the second with the
coefficients $\theta_{-1}^{-1},\theta_{-2}^{-1},\dots$. Since $\Delta$ is the restriction of their direct
sum to a~closed subspace of codimension~$1$, composed with isomorphisms, $\Delta$ is Fredholm
if~and~only if~both half-line operators are.

\medskip
By~\eqref{eq:prod} and~the definition of $l_+$ and~$u_+$, the first operator satisfies~(i) of
Lemma~\ref{lem:line} if~and~only if~$s<l_+$, and~(ii) if~and~only if~$s>u_+$. Indeed, a~positive margin
between $s$ and~the long secant slopes absorbs the logarithmic term on long intervals, and~conversely
an exponential bound gives such a~margin after dividing by $a(k-n)$ and~letting~$k-n\to\infty$.
Only integer endpoints occur here, but moving the endpoints of a~secant of length $R>2$ to integers
changes its slope by at most~$4L/(R-2)$. On intervals of bounded length both bounds in
Lemma~\ref{lem:line} hold after enlarging $C$, since $|\theta_n|$ and~$|\theta_n|^{-1}$ are bounded.
In the same way the second operator satisfies~(i) if~and~only if~$s>u_-$, and~(ii) if~and~only if~$s<l_-$.
Thus $D+c$ is Fredholm if~and~only if~$s\notin I_-\cup I_+$. In case~(i) the value $x_0$ is free, and~in
case~(ii) it is determined by the right-hand side. If~$s\in(u_-,l_+)$, both values are free, and~the
operator is surjective with kernel of dimension~$1$, spanned by~$e^{-c\zeta}$. If~$s\in(u_+,l_-)$,
both values are determined, so the kernel is trivial, and~equality of the two values is one
nontrivial linear condition on the right-hand side, as a~unit vector next to $0$ on one side shows.
In the remaining cases $D+c$ is invertible. The intervals $(u_-,l_+)$ and~$(u_+,l_-)$ are not both
nonempty.

\medskip
The set $L_\lambda\cap I$ is finite. If~$s\in L_\lambda$ and~$c=a(1+is)$ is not one of the
numbers $c_j$ of Lemma~\ref{lem:prod}, then $D+c$ is invertible by that lemma,
and~so~$s\notin I_-\cup I_+$. Hence, by Lemma~\ref{lem:prod}, $T_1-\lambda$ is Fredholm if~and~only
if~$L_\lambda$ does not meet $I_-\cup I_+$, that is, $\lambda\notin\Sigma(I_-\cup I_+)$, and~then its kernel
and~cokernel have the dimensions stated in Theorem~F. Moreover $\ker(T_1-\lambda)$ is the direct
sum of the spaces $\ker P_{c_j}=\ker(D+c_j)$, so it is spanned by the functions $e^{-c\zeta}$
with $c=a(1+is)$ and~$s\in L_\lambda\cap(u_-,l_+)$. Hence $\sigma(T_1)\cap\{0<|\lambda|<1\}=\Sigma(I)$,
because $I$ is the union of $I_-$, $I_+$ and~the gap between them. The operator $T_1-\lambda$ is
invertible for $|\lambda|\ge1$, $\lambda\ne1$, and~$0,1\in\se(T_1)$ because these points are limits of
points of~$\Sigma(I_\pm)$. At every point of $\sigma(T_1)\setminus\se(T_1)$ the index is nonzero.

\medskip
In general, \eqref{eq:sand} and~Lemma~\ref{lem:transfer}, with $G=\Omega$, transfer all these
conclusions from $T_1$ to $\Cp$ for $\lambda\ne0$, including the description of the kernel, and~$0$
belongs to both spectra of $\Cp$ because they are closed.
\end{proof}

\subsection{Sectors and~graphs}\label{sec:examples}

We apply Theorem~F to sectors and~to two domains bounded by graphs. Each of them is the Koenigs
domain of a~univalent symbol $\varphi=h^{-1}\circ(h+1)$, $h$ a~conformal map of $\D$ onto the domain,
by Lemma~\ref{lem:koenigs}. For sectors it gives the
essential spectra and~the indices for the composition operators whose spectra Cowen computed
or~estimated. The graphs show that $\se(\Cp)$ depends on more than the set~$A$.

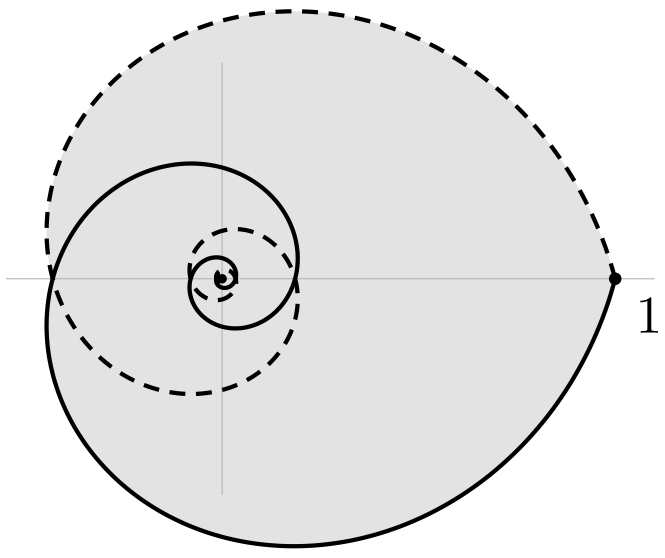
\begin{figure}[!htb]
\centering
\begin{tikzpicture}[scale=2.6]
\def\k{3.732}
\fill[gray!22] (0,0) circle ({exp(-pi/\k)});
\fill[gray!22] plot[domain=0:pi/\k,samples=120,smooth,variable=\x]
  ({exp(-\x)*cos(deg(\k*\x))},{exp(-\x)*sin(deg(\k*\x))})
  -- plot[domain=pi/\k:0,samples=120,smooth,variable=\x]
  ({exp(-\x)*cos(deg(\k*\x))},{-exp(-\x)*sin(deg(\k*\x))}) -- cycle;
\draw[gray!60,very thin] (-0.55,0)--(1.1,0) (0,-0.55)--(0,0.55);
\foreach \s/\c in {-1/solid,1/densely dashed}
  \draw[thick,\c] plot[domain=0:4.5,samples=400,smooth,variable=\x]
  ({exp(-\x)*cos(deg(\k*\x))},{\s*exp(-\x)*sin(deg(\k*\x))});
\fill (1,0) circle (0.016) node[below right,font=\small] {$1$};
\fill (0,0) circle (0.012);
\end{tikzpicture}
\caption{The Koenigs domain $\{|\arg\zeta|<\pi/12\}$: $\sigma(\Cp)$ is shaded, and~$\se(\Cp)$ is
$\{0,1\}$ together with the spirals $\Sigma(\{\cot\frac\pi{12}\})$ (solid)
and~$\Sigma(\{-\cot\frac\pi{12}\})$ (dashed). The shaded disc has radius $e^{-\pi\tan(\pi/12)}$.}
\label{fig:sector}
\end{figure}

\medskip
Let $-\pi<\theta_1<0<\theta_2<\pi$ and~let $G=\{\zeta\ne0:\theta_1<\arg\zeta<\theta_2\}$. Then
$G=\Omega_f$ for $f(y)=y\cot\theta_1$, $y<0$, and~$f(y)=y\cot\theta_2$, $y\ge0$, so that
$I_-=\{\cot\theta_1\}$ and~$I_+=\{\cot\theta_2\}$. Let $h$ be a~conformal map of $\D$ onto $G$
and~$\varphi=h^{-1}\circ(h+1)$. By Theorem~F, with $H=N=0$,
\[
\se(\Cp)=\{0,1\}\cup\Sigma(\{\cot\theta_1,\cot\theta_2\}),\qquad
\sigma(\Cp)=\{0,1\}\cup\Sigma(I),
\]
where $I$ is the interval with endpoints $\cot\theta_1$ and~$\cot\theta_2$. Since
\[
\cot\theta_2-\cot\theta_1=\frac{\sin(\theta_2-\theta_1)}{\sin\theta_2\,\sin(-\theta_1)},
\]
the points of $\sigma(\Cp)\setminus\se(\Cp)$ have positive index if~the opening
$\theta_2-\theta_1$ is less than~$\pi$, and~negative index if~it is greater than~$\pi$. In both cases $\sigma(\Cp)$ contains the closed disc of radius
$\exp(-2\pi/|\cot\theta_2-\cot\theta_1|)$, since for $a\ge2\pi/|\cot\theta_2-\cot\theta_1|$ the
numbers $e^{-a(1+is)}$, $s\in I$, fill the circle of radius $e^{-a}$, whereas $\se(\Cp)$ has empty
interior. For the symmetric sector $\{|\arg\zeta|<\alpha\}$ the radius is $e^{-\pi|\tan\alpha|}$;
Figure~\ref{fig:sector} shows $\sigma(\Cp)$ and~$\se(\Cp)$ for~$\alpha=\pi/12$.

 For opening
$\pi$ the two spirals coincide and~$\sigma(\Cp)=\se(\Cp)$, which is also contained in
\cite[Corollary~3.4(d)]{GaL}. The same sets $I_\pm$, and~hence the same
spectra and~indices, arise when $f$ is Lipschitz and~$f'(y)$ tends to $\cot\theta_1$ as
$y\to-\infty$ and~to $\cot\theta_2$ as $y\to\infty$, the limits being taken over the points where
$f$ is differentiable; then $\Omega_f$ need not lie within a~bounded distance of a~sector.
For the sector $G$ itself, the set $A$ is the closed cone of
those $c$ with $\Rea(c\zeta)\ge0$ for all $\zeta\in G$ when the opening is at most~$\pi$,
and~$A=\{0\}$ when it is greater than~$\pi$ \cite[Theorem~2.1]{GG}, \cite[Lemma~5.12]{KTZ}.

\medskip
For instance, the sectors $\{x+iy:x>|y|\}$ and~$\{x+iy:x>-|y|\}$ give the same sets
$\se(\Cp)=\{0,1\}\cup\Sigma(\{-1,1\})$ and~$\sigma(\Cp)=\{0,1\}\cup\Sigma([-1,1])$. At
$\lambda=e^{-1}$ the operator $\Cp-\lambda$ is surjective, with kernel spanned by $e^{-h}$, for
the first sector, and~injective, with range of codimension~$1$, for the second.

\medskip
We return to Cowen's symbols from the Introduction. Let $0<\theta<\pi$, let
$G=\{\zeta\ne0:|\arg\zeta|<\theta\}$ and~$h(z)=((1+z)/(1-z))^{2\theta/\pi}$, and~let
$\varphi_t=h^{-1}\circ(h+t)$ for $t$ in the set $\tau(G)$, which is $G$ if~$\theta\le\pi/2$
and~$\{t\ne0:|\arg t|<\pi-\theta\}$ if~$\theta>\pi/2$ \cite[p.~102]{Co83}; see also
\cite[Theorem~7.41 and~Corollary~7.42]{CM}.

\begin{corollary}\label{cor:cowen}
Let $0<\theta<\pi$, $\theta\ne\pi/2$, and~$t\in\tau(G)$, and~let $C_{\varphi_t}$ act on $H^2$. Then $\sigma(C_{\varphi_t})=\sw(C_{\varphi_t})$ is the set on the right-hand side
of~\eqref{eq:cowen}, and
\[
\se(C_{\varphi_t})=\{e^{-\beta t}:\beta=0\text{ or }|\arg\beta|=|\pi/2-\theta|\}\cup\{0\}.
\]
For $\lambda\in\sigma(C_{\varphi_t})\setminus\se(C_{\varphi_t})$ the operator
$C_{\varphi_t}-\lambda$ is surjective with kernel of positive finite dimension if~$\theta<\pi/2$,
and~injective with range of positive finite codimension if~$\theta>\pi/2$.
\end{corollary}

\begin{proof}
The function $h_t=h/t$ maps $\D$ onto the sector $\{\theta_1<\arg\zeta<\theta_2\}$ with
$\theta_1=-\theta-\arg t$ and~$\theta_2=\theta-\arg t$, and~$h_t\circ\varphi_t=h_t+1$. The
definition of $\tau(G)$ gives $-\pi<\theta_1<0<\theta_2<\pi$, so the discussion above applies with
$h_t$ in place of~$h$. For $a>0$ and~$s\in\R$ we have $e^{-a(1+is)}=e^{-\beta t}$ with
$\beta=a(1+is)/t$ and~$\arg\beta=\arctan s-\arg t$. For $s=\cot\theta_2$ this gives
$\arg\beta=\pi/2-\theta$, and~for $s=\cot\theta_1$ it gives~$\arg\beta=\theta-\pi/2$. The opening
$\theta_2-\theta_1=2\theta$ is less than $\pi$ if~and~only if~$\theta<\pi/2$.
\end{proof}

\medskip
For $\pi/2<\theta<\pi$ the set $A$ for $h_t$ is $\{0\}$, so $1$ is the only eigenvalue
of~$C_{\varphi_t}$, by Lemma~\ref{lem:modes}. For $\theta\le\pi/2$, Bourdon proved that
$C_{\varphi_t}-\lambda$ has dense range on $H^2$ for every~$\lambda$ \cite[Proposition~2.4]{Bo};
by Corollary~\ref{cor:cowen}, for $\theta<\pi/2$ and~$\lambda\in\sigma(C_{\varphi_t})\setminus
\se(C_{\varphi_t})$ it is surjective. For $\theta=\pi$ the
set $\tau(G)$ is empty, and~for real $t>0$ the domain $G=\C\setminus(-\infty,0]$ is not of the
form~$\Omega_f$; see Section~\ref{sec:open}.

\begin{figure}[htbp]
\centering
\begin{tikzpicture}[scale=0.62,font=\small]
\begin{scope}
\fill[gray!25] (0,-3)--(0,1.1)--(0.4,1.5)--(0,1.9)--(0,2.4)--(0.8,3.2)--(0,4)--(0,4.6)--(1.4,5.4)
  --(0,6.2)--(0,6.6)--(4.5,6.6)--(4.5,-3)--cycle;
\draw[thick] (0,-3)--(0,1.1)--(0.4,1.5)--(0,1.9)--(0,2.4)--(0.8,3.2)--(0,4)--(0,4.6)--(1.4,5.4)
  --(0,6.2)--(0,6.6);
\draw[gray,->] (-1,0)--(4.8,0) node[below] {$x$};
\draw[gray,->] (-0.6,-3.2)--(-0.6,6.9) node[left] {$y$};
\node at (2.6,-1.5) {$\Omega_g$};
\node[anchor=west] at (1.5,5.4) {$\pm1$};
\end{scope}
\begin{scope}[xshift=9cm]
\fill[gray!25] (3,-3)--(0,0)--(1.1,1.1)--(1.7,1.5)--(1.9,1.9)--(2.4,2.4)--(3.6,3.2)--(4,4)
  --(4.6,4.6)--(6.1,5.4)--(6.2,6.2)--(6.6,6.6)--(7.2,6.6)--(7.2,-3)--cycle;
\draw[thick] (3,-3)--(0,0)--(1.1,1.1)--(1.7,1.5)--(1.9,1.9)--(2.4,2.4)--(3.6,3.2)--(4,4)
  --(4.6,4.6)--(6.1,5.4)--(6.2,6.2)--(6.6,6.6);
\draw[gray,->] (-1,0)--(7.5,0) node[below] {$x$};
\draw[gray,->] (-0.6,-3.2)--(-0.6,6.9) node[left] {$y$};
\node at (4.6,-1.2) {$\Omega_f$};
\end{scope}
\end{tikzpicture}
\caption{Schematic pictures, not to scale, of the Koenigs domains $\Omega_g$ (left)
and~$\Omega_f$, $f(y)=|y|+g(y)/2$ (right), shaded. The tents of $g$ sit at the heights $4^n$, have
slopes $\pm1$ and~widths $2n$, so long secants of the upper boundary have all slopes
in~$[-1,1]$, while the lower boundary is straight. For $\Omega_g$ this gives $I_-=\{0\}$
and~$I_+=[-1,1]$, and~for $\Omega_f$ it gives $I_-=\{-1\}$ and~$I_+=[1/2,3/2]$.}
\label{fig:lipschitz}
\end{figure}
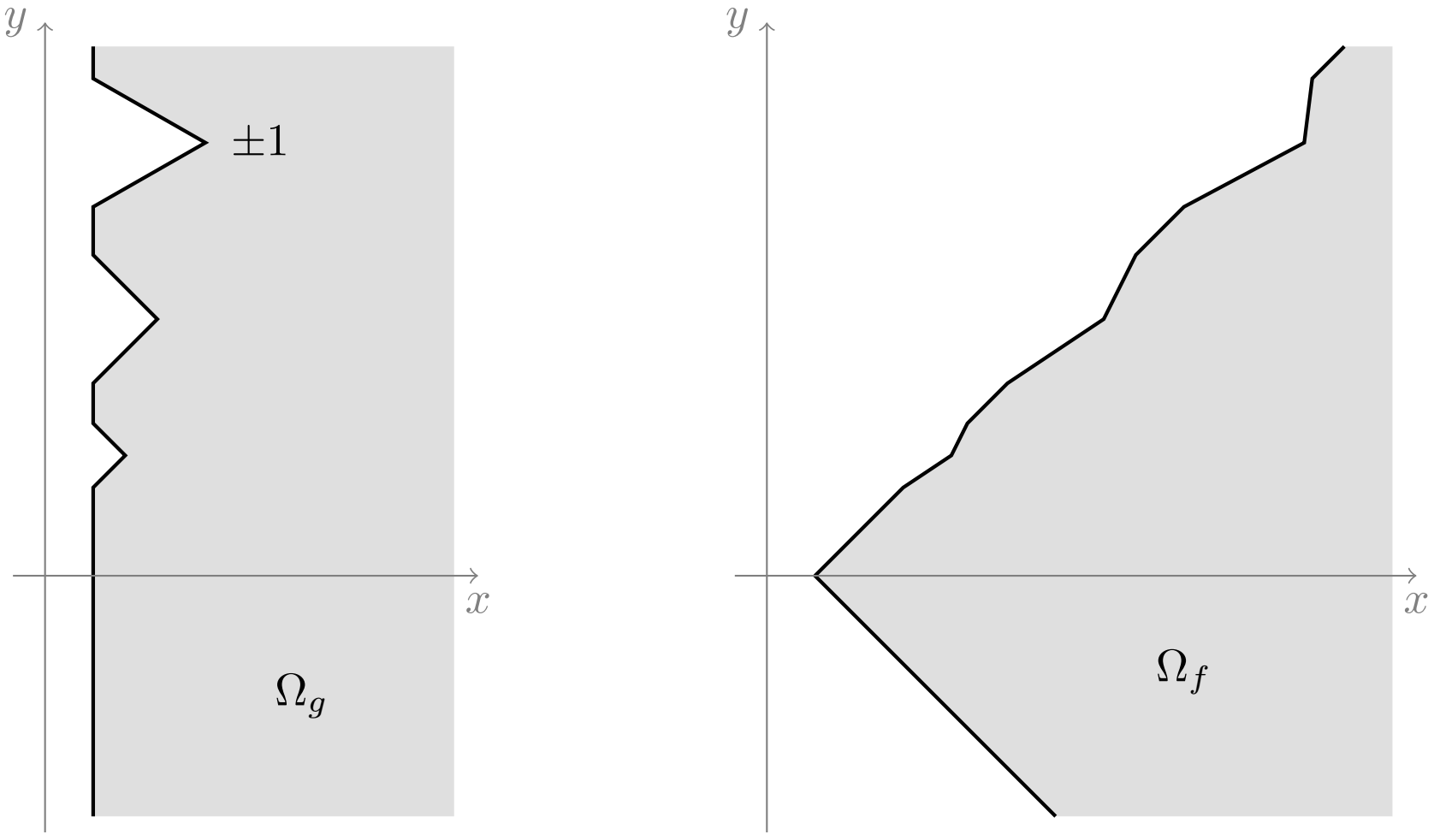

\medskip
Next let
\[
g(y)=\sum_{n\ge2}\bigl(n-|y-4^n|\bigr)_+,\qquad y\in\R,
\]
where~$(t)_+=\max\{t,0\}$. The intervals $[4^n-n,4^n+n]$ are disjoint, so $g$ is nonnegative
and~$1$-Lipschitz, $g=0$ on $(-\infty,0]$, and~$g(y)=O(\log|y|)$. On each interval $[4^n-n,4^n]$
the function $g$ has slope $1$, and~on $[4^n,4^n+n]$ slope~$-1$. Hence $I_-=\{0\}$
and~$I_+=[-1,1]$ (Figure~\ref{fig:lipschitz}). Let $h$ be a~conformal map of $\D$ onto $\Omega_g=\{x+iy:x>g(y)\}$ and~$\varphi=h^{-1}\circ(h+1)$.
By Theorem~F,
\begin{equation}\label{eq:peaks}
\sigma(\Cp)=\sw(\Cp)=\se(\Cp)=\{0,1\}\cup\Sigma([-1,1]).
\end{equation}
Since $\Omega_g$ lies in the right half-plane, $[0,\infty)\subset A$. If~$c\notin[0,\infty)$, then
$|e^{-c\zeta}|$ grows exponentially along the positive half-axis if~$\Rea c<0$, and~along the curve
$\zeta=g(y)+1+iy$ as $y\to\pm\infty$, with the sign of $\Ima c$, if~$\Rea c\ge0$. This contradicts
\eqref{eq:poly} for~$F(\zeta)=e^{-c\zeta}$. Hence $A=[0,\infty)$; the inclusion $A\subset[0,\infty)$
also follows from \cite[Theorem~5.14(c)]{KTZ}. The right half-plane has the same set~$A$, while for it
$\sigma(\Cp)=\se(\Cp)=[0,1]$. Moreover, $e^{-1-i/2}$ belongs to $\se(\Cp)$ in~\eqref{eq:peaks},
while $-e^{-1}$, which has the same modulus, does not belong to~$\sigma(\Cp)$. So $\sigma(\Cp)$ is
not the union of the closure of $\exp(-A)$ with a~closed disc centred at~$0$.

\medskip
Finally let $f(y)=|y|+g(y)/2$, so that $I_-=\{-1\}$ and~$I_+=[1/2,3/2]$. The domain $\Omega_f$
lies in the sector $S=\{x+iy:x>|y|\}$ and~contains a~translate of $\{x+iy:x>(1+\varepsilon)|y|\}$
for every~$\varepsilon>0$, so it has the same inner and~outer maximal angles as~$S$
\cite[Definitions~3.1 and~3.2]{GG}. For $a\ge|b|$ the function $e^{-(a+ib)\zeta}$ is bounded
on~$S$, and, as above, \eqref{eq:poly} applied along rays in these translates excludes every
other~$c$. Hence $A=\{a+ib:a\ge|b|\}$, the same set as for~$S$; see also
\cite[Theorem~5.14(b) and~Remark~5.15]{KTZ}. Let $h$ be a~conformal map of $\D$ onto~$\Omega_f$
and~$\varphi=h^{-1}\circ(h+1)$. By Theorem~F,
\[
\se(\Cp)=\{0,1\}\cup\Sigma\bigl(\{-1\}\cup[1/2,3/2]\bigr),\qquad
\sigma(\Cp)=\{0,1\}\cup\Sigma([-1,3/2]).
\]
Let~$\lambda=e^{-1-3i/4}$. Then $\lambda\in\se(\Cp)$, while $A(\lambda)=\{1+3i/4\}$ consists of an
interior point of~$A$. By Corollary~\ref{cor:cone}, $\lambda$ is an eigenvalue with
eigenspace spanned by $e^{-(1+3i/4)h}$, and~by Corollary~\ref{cor:radius} the operator
$\Cp-\lambda$ is not surjective. For the sector $S$ the same $\lambda$ lies outside
the essential spectrum. Also $e^{-1-5i/4}\in\se(\Cp)$, although $A(e^{-1-5i/4})$ is empty.

\subsection{Proof of Theorem~G}\label{sec:branch}

We first give a~criterion for the essential spectrum of $\Cp$ to be the closed unit disc, in terms
of pairs of orbits that meet. For symbols analytic on a~neighbourhood of~$\overline\D$, eigenvalues
of the adjoint on~$H^2$ are obtained in \cite[Theorem~7.29 and~Exercise~7.5.6]{CM} from two
backward orbits with a~common point that converge to different boundary points. The symbol of
Theorem~G is then obtained by lifting the translation
$\zeta\mapsto\zeta+1$ of the sector $\{x+iy:x>|y|\}$ to the universal covering of a~double
covering of the sector, branched over sparse rows of points.

\begin{lemma}\label{lem:meet}
Let $\varphi$ be of parabolic type with zero hyperbolic step. Suppose that there are $C,\delta>0$ and, for
infinitely many integers $n\ge1$, points $v,v'\in\D$ such that the points $x_j=\varphi_j(v)$
and~$x'_j=\varphi_j(v')$ satisfy $x_n=x'_n$ and, with $u=x_{n-1}$ and~$u'=x'_{n-1}$,
\[
\rho(u,u')\ge\delta,\qquad d_\D(u,x_{n-1-k})+d_\D(u,x'_{n-1-k})\le C\log(2+k)\quad(0\le k<n),
\]
and~that $|u|\to1$ as~$n\to\infty$. Then $\sigma(\Cp)=\sw(\Cp)=\se(\Cp)=\overline\D$ on~$H^2$.
\end{lemma}

\begin{proof}
For $z,w\in\D$ we have $(1-|w|^2)/(1-|z|^2)\le(1+\rho(z,w))/(1-\rho(z,w))=e^{2d_\D(z,w)}$, so
$\|K_z\|\le e^{d_\D(z,w)}\|K_w\|$. Let $M_n=\|K_u\|$ and, for
$\lambda\in\C$,
\[
\ell_n(\lambda)=M_n^{-1}\sum_{k=0}^{n-1}\bar\lambda^k\bigl(K_{x_{n-1-k}}-K_{x'_{n-1-k}}\bigr)
\in H^2.
\]
The coefficient of $\bar\lambda^k$ has norm at most $2(2+k)^{C}$, so the functions $\ell_n(\lambda)$
are bounded uniformly in $n$ and~in $|\lambda|\le r$, for every~$r<1$. By~\eqref{eq:adjoint},
$\Cs K_z=K_{\varphi(z)}$. Since $x_n=x'_n$, the sum telescopes:
\[
(\Cs-\bar\lambda)\,\ell_n(\lambda)=-\bar\lambda^nM_n^{-1}(K_v-K_{v'}),
\]
which has norm at most $2|\lambda|^n(n+1)^{C}$ and~tends to $0$ uniformly on compact subsets
of~$\D$. For a~polynomial $q$ and~$|\lambda|<1$ we have
$|\langle q,\ell_n(\lambda)\rangle|\le2\max_{\overline\D}|q|/((1-|\lambda|)M_n)$, and~$M_n\to\infty$ because
$|u|\to1$. As the polynomials are dense in $H^2$, $\ell_n(\lambda)\to0$ weakly for every
$\lambda\in\D$.

\medskip
Let $g_u(z)=(1-|u|^2)^{1/2}/(1-\bar uz)$, so that $\|g_u\|=1$ and~$g_u(u)=M_n$, and~let
$f_n=\gamma_ng_u\,(z-u')/(1-\bar u'z)$ with $|\gamma_n|=1$ chosen so that
$\langle f_n,\ell_n(0)\rangle=\rho(u,u')\ge\delta$. The functions $\lambda\mapsto\langle f_n,\ell_n(\lambda)\rangle$ are
polynomials, bounded uniformly in $n$ on compact subsets of~$\D$. By Montel's theorem, along
a~subsequence they converge uniformly on compact sets to an analytic function $g$ with
$g(0)\ge\delta$. Let $Z$ be the zero set of~$g$, a~discrete subset of~$\D$. For $\lambda\in\D\setminus Z$
we get $\liminf\|\ell_n(\lambda)\|\ge|g(\lambda)|>0$ along this subsequence.

\medskip
Let $\lambda\in\D\setminus Z$ and~suppose that $\Cp-\lambda$ is Fredholm. By~\ref{F2} and~\ref{F3}, $\Cs-\bar\lambda$
has closed range and~a~kernel $N$ of finite dimension, and~there is $c>0$ with
$\|(\Cs-\bar\lambda)y\|\ge c\dist(y,N)$ for all~$y\in H^2$. Hence $\dist(\ell_n(\lambda),N)\to0$.
Points of $N$ close to $\ell_n(\lambda)$ form a~bounded sequence in a~space of finite dimension,
so along a~further subsequence $\ell_n(\lambda)$ converges in norm to some~$y\in N$. Since
$\ell_n(\lambda)\to0$ weakly, $y=0$, which contradicts the lower bound for
$\|\ell_n(\lambda)\|$. Thus $\D\setminus Z\subset\se(\Cp)$. As $\se(\Cp)$ is closed and~the spectral
radius of $\Cp$ is~$1$, we get $\overline\D=\se(\Cp)\subset\sw(\Cp)\subset\sigma(\Cp)\subset\overline\D$.
\end{proof}

\medskip
In the proof of Theorem~G, $S=\{x+iy:x>|y|\}$ and~$S_\varepsilon=\{x+iy:x>(1+\varepsilon)|y|\}$ for
$\varepsilon>0$.

\begin{proof}[Proof of Theorem~G]
We first construct the Koenigs function. For $n\ge5$ and~$0\le j\le n-1$ put
\[
\zeta_{n,j}=4^n+\tfrac12+j+i\,4^n,
\]
and~let $\mathcal M$ be the set of these points. It is a~discrete subset of~$S$, and
$(\mathcal M-1)\cap S\subset\mathcal M$, since $\zeta_{n,j}-1=\zeta_{n,j-1}$ for $j\ge1$
and~$\zeta_{n,0}-1\notin S$. Let $E$ be an entire function whose zeros are simple and~are exactly
the points of~$\mathcal M$, and~let
\[
\mathcal R=\{(\zeta,\xi)\in S\times\C:\xi^2=E(\zeta)\},\qquad\varpi(\zeta,\xi)=\zeta.
\]
Since the zeros of $E$ are simple, $\mathcal R$ is a~Riemann surface, and~$\varpi$ maps it onto
$S$; it is a~two-sheeted covering over $S\setminus\mathcal M$ and~has local degree $2$ at the points
over~$\mathcal M$. The surface $\mathcal R$ is connected, because continuation of $\sqrt E$ along
a~small circle about a~point of $\mathcal M$ exchanges the two sheets. It carries the bounded
nonconstant function $\kappa\circ\varpi$, with $\kappa$ a~conformal map of $S$ onto~$\D$, so its
universal covering surface is~$\D$. Let $\Psi\colon\D\to\mathcal R$ be a~universal covering map
and~$h=\varpi\circ\Psi$. Then $h(\D)=S$, $h$ has local degree $2$ at each point of
$h^{-1}(\mathcal M)$, and~$h$ is a~covering map over $S\setminus\mathcal M$: a~disc in
$S\setminus\mathcal M$ is evenly covered by $\varpi$, with two discs as sheets, and~each of these is
evenly covered by~$\Psi$.

\medskip
Next we remove from $S$ a~sequence of segments. Let $L_n$ be the segment from $4^n+i4^n$ to $\zeta_{n,n-1}$,
and~let $U=S\setminus\bigcup_{n\ge5}L_n$. Then $U$ is a~domain disjoint from~$\mathcal M$,
and~$U+t\subset U$ for~$t\ge0$. For $\varepsilon>0$ and~$T_\varepsilon=\sup_n\max\{0,n-\varepsilon4^n\}$,
\begin{equation}\label{eq:Ucone}
T_\varepsilon+S_\varepsilon\subset U,
\end{equation}
since a~point of $T_\varepsilon+S_\varepsilon$ at height $4^n$ has real part greater than
$4^n+n$. Hence every compact set $K\subset\C$ satisfies $K+t\subset U$ for all large~$t>0$.
A~closed curve in $U$ can be translated to the right within~$U$ until it lies in a~rectangle
contained in~$U$, and~then contracted there; so $U$ is simply connected. As $h$ is a~covering map
over $S\setminus\mathcal M\supset U$, the set $h^{-1}(U)$ is a~disjoint union of open sets, each
mapped by $h$ homeomorphically onto~$U$. Let $\eta\colon U\to\D$ be the inverse of $h$ on one of
them.

\medskip
We now construct the symbol. If~$h(z)+1\in\mathcal M$, then $h(z)\in(\mathcal M-1)\cap S\subset\mathcal M$, so
$h$ has local degree $2$ at~$z$, and~$E(h+1)$ has a~zero of order $2$ at~$z$. Hence
$E(h+1)=g^2$ for an analytic function $g$ on~$\D$, and~$z\mapsto(h(z)+1,g(z))$ is an analytic map
of $\D$ into~$\mathcal R$. For $\zeta\in U$, the points $(\zeta+1,g(\eta(\zeta)))$
and~$\Psi(\eta(\zeta+1))$ lie over~$\zeta+1\notin\mathcal M$. Both depend continuously on~$\zeta$, so
after replacing $g$ by $-g$ if~necessary they coincide for all $\zeta\in U$, as they coincide at
one point. Lifting through~$\Psi$, we obtain an analytic map $\varphi\colon\D\to\D$ with
$\Psi\circ\varphi=(h+1,g)$ and~$\varphi(\eta(\zeta_*))=\eta(\zeta_*+1)$ for a~fixed~$\zeta_*\in U$.
Then
\[
h\circ\varphi=h+1\quad\text{on }\D,\qquad\varphi(\eta(\zeta))=\eta(\zeta+1)\quad(\zeta\in U),
\]
where the second identity holds because both sides are lifts through $\Psi$ of the same map
on~$U$ and~agree at~$\zeta_*$.

\medskip
Let $V=\eta(U)$, a~simply connected domain with $\varphi(V)\subset V$, on which $\varphi$ and~$h$ are
univalent. It is a~fundamental set for~$\varphi$. Indeed, let $K\subset\D$ be compact and~choose
a~compact connected set $K'\subset\D$ containing $K$ and~$\eta(\zeta_*)$. For large $m$ we have
$h(K')+m\subset U$, so $\varphi_m(K')\subset h^{-1}(U)$. Being connected, $\varphi_m(K')$ lies in
one of the open sets that form $h^{-1}(U)$, and~it contains $\varphi_m(\eta(\zeta_*))=\eta(\zeta_*+m)$.
Hence~$\varphi_m(K')\subset V$. The image $h(V)=U$ is a~fundamental set for the translation by~$1$,
by~\eqref{eq:Ucone}. By~\eqref{eq:Ucone} again, for fixed $\zeta\in U$ the distance from
$\zeta+m$ to $\partial U$ tends to infinity with~$m$, so
$\rho(\varphi_m(\eta(\zeta)),\varphi_{m+1}(\eta(\zeta)))\to0$ by the Schwarz--Pick lemma for~$\eta$.
As in the proof of Lemma~\ref{lem:koenigs}, $\varphi$ is of parabolic type with zero hyperbolic
step, and~by the uniqueness part of \cite[Theorem~3.2]{Co81}, $h$ is its Koenigs function, with
Koenigs domain~$S$.

\medskip
We next determine the set~$A$. If~$a\ge|b|$, then $\Rea((a+ib)\zeta)\ge0$ for $\zeta\in S$, so
$e^{-(a+ib)h}$ is bounded and~$a+ib\in A$. Conversely, by~\eqref{eq:Ucone} the argument after
Corollary~\ref{cor:radius}, applied to $S'=S_\varepsilon$, shows that $\Rea(c\zeta)\ge0$ for $c\in A$
and~$\zeta\in S_\varepsilon$. Letting $\varepsilon\to0$, we obtain~$A=\{a+ib:a\ge|b|\}$.

\medskip
It remains to find pairs of orbits as in Lemma~\ref{lem:meet}. The distance from each point
$\zeta_{n,0}$ to $\partial S$ is $1/(2\sqrt2)$; fix $\varrho>0$ with $2\varrho<1/(2\sqrt2)$. Fix
$n\ge5$, let $v=\eta(\zeta_{n,0}+i\varrho)$, and~let $\Gamma$ be the circle
$|\zeta-\zeta_{n,0}|=\varrho$, run once counterclockwise from~$\zeta_{n,0}+i\varrho$. It lies in
$S\setminus\mathcal M$. Let $\tilde\Gamma$ be its lift through $h$ starting at $v$, and~$v'$ the end
point of~$\tilde\Gamma$. The disc $\Delta=\{|\zeta-\zeta_{n,0}|<2\varrho\}$ lies in $S$ and~meets
$\mathcal M$ only at its centre. Hence $\varpi^{-1}(\Delta)$ is a~disc in $\mathcal R$ with
a~coordinate $\xi$ onto $\D$ in which $\varpi=\zeta_{n,0}+2\varrho\,\xi^2$, and~$\Psi$ maps the component of
$h^{-1}(\Delta)$ containing $v$ conformally onto~$\varpi^{-1}(\Delta)$. In the coordinate $\xi$ the
path $\tilde\Gamma$ joins a~point $\xi_0$ with $|\xi_0|=2^{-1/2}$ to~$-\xi_0$. So $v'\ne v$, $h(v')=h(v)$,
and~$d_\D(v,v')\le d_\D(\xi_0,-\xi_0)=\log(3+2\sqrt2)$ by the Schwarz--Pick lemma.

\medskip
Let $x_j=\varphi_j(v)$ and~$x'_j=\varphi_j(v')$. Then $x_j=\eta(\zeta_{n,0}+j+i\varrho)$ for $j\ge0$,
and~$\varphi_j\circ\tilde\Gamma$ is the lift through $h$ of $\Gamma+j$ from $x_j$ to~$x'_j$. The
closed disc bounded by $\Gamma+n$ lies in $S\setminus\mathcal M$, so the lift of $\Gamma+n$ is
closed, and~$x_n=x'_n$.

\medskip
Let $u=x_{n-1}$ and~$u'=x'_{n-1}$. Put $t=h-\zeta_{n,n-1}$ and
$p(t)=t(t+1)(t+2)(t+3)(t+4)$. For $0\le k\le4$ the point $\zeta_{n,n-1}-k=\zeta_{n,n-1-k}$ belongs
to~$\mathcal M$, so the zeros of $t+k$ on $\D$ have order~$2$. Hence $p\circ t=s^2$ for an
analytic function $s$ on~$\D$, and~$(t,s)$ maps $\D$ into the curve
$\mathcal Q=\{(t,s)\in\C^2:s^2=p(t)\}$. This curve is a~compact Riemann surface of genus~$2$ with
one point removed, by the Riemann--Hurwitz formula, so it carries a~hyperbolic distance
$d_{\mathcal Q}$, which analytic maps from $\D$ do not increase. Along $\varphi_{n-1}\circ\tilde\Gamma$
the function $t$ runs once around the circle $|t|=\varrho$, which surrounds only the zero $0$
of~$p$, so $s$ changes sign. Thus $(t,s)(u)$ and~$(t,s)(u')$ are the two points of $\mathcal Q$ over
$t=i\varrho$, and
\[
d_\D(u,u')\ge c_0=d_{\mathcal Q}\bigl((i\varrho,s_0),(i\varrho,-s_0)\bigr)>0,\qquad s_0^2=p(i\varrho),
\]
with $c_0$ independent of~$n$, so that $\rho(u,u')\ge\tanh c_0$.
Moreover $|u|\to1$ as $n\to\infty$, since $h(u)=\zeta_{n,n-1}+i\varrho$
and~$h$ is bounded on compact subsets of~$\D$.

\medskip
Finally we estimate the distances along a~row. Let $0\le k<n$, $w_0=\zeta_{n,n-1-k}+i\varrho$ and~$w_1=w_0+k$, so that
$x_{n-1-k}=\eta(w_0)$ and~$u=\eta(w_1)$. Join $w_0$ and~$w_1$ in $U$ by the segments from $w_l$ to
$w_l+(k+1)(2+i)$, $l=0,1$, and~the horizontal segment between their end points. At the point
$w_l+r(2+i)$ the distance to $\partial U$ is at least $(\varrho+r)/\sqrt2$: the distance to $\partial S$
is at least $(1/2-\varrho+r)/\sqrt2\ge(\varrho+r)/\sqrt2$, the distance to $L_n$ is $\varrho+r$, and~the other segments $L_m$ are
farther away, because~$4^{n+1}-4^n>n+1$. On the horizontal segment the distance to $\partial U$ is at
least $(k+1)/\sqrt2$, since~$k+1\le n$. Hence
\[
d_\D(u,x_{n-1-k})\le d_U(w_0,w_1)\le2\sqrt{10}\,\log\Bigl(1+\frac{k+1}\varrho\Bigr)+\sqrt2\le C_1\log(2+k),
\]
with $C_1$ independent of $n$ and~$k$. Since $\varphi_j$ does not increase $d_\D$,
\[
d_\D(u,x'_{n-1-k})\le d_\D(u,x_{n-1-k})+d_\D(v,v')\le C_1\log(2+k)+\log(3+2\sqrt2).
\]
All hypotheses of Lemma~\ref{lem:meet} hold, so $\sigma(\Cp)=\sw(\Cp)=\se(\Cp)=\overline\D$ on
$H^2$. Finally, given $N$, take~$n\ge\max\{5,N+1\}$. The points $u\ne u'$
lie in $\varphi_{n-1}(\D)\subset\varphi_N(\D)$ and~$h(u)=h(u')$, so $h$ is injective on no
set~$\varphi_N(\D)$.
\end{proof}

\section{The spaces $H^p$}\label{sec:Hp-all}

In this section we extend Theorems~A--G, and~the results of Section~\ref{sec:open}, to the
spaces~$H^p$.

\subsection{Symbols with a~fixed point in the disc}\label{sec:Hp}

In this subsection $1<p<\infty$ and~$1/p+1/p'=1$; to avoid a~clash of notation, the fixed point of
$\varphi$ is denoted by~$z_0$, and~in Theorem~A and~Corollary~\ref{cor:formula} $p$ is replaced
by~$z_0$. We write $\re(\Cp;H^p)$ and~$\|\cdot\|_{e,H^p}$ for
the essential spectral radius and~the essential norm on~$H^p$. The pairing
$\langle f,g\rangle=\int_\T f\bar g\,dm$ identifies the dual of $H^p$ with $H^{p'}$, with equivalent
norms, and~$\Cs$ denotes the adjoint of $\Cp$ acting on~$H^{p'}$. Then \eqref{eq:adjoint} still
holds. Let $a_p$ be the norm of the Riesz projection on~$L^p$, and~let $P_q$ be the Taylor
projection onto~$\mathcal P_q$, so that~$\|I-P_q\|\le a_p$.

\begin{theorem}\label{thm:Hp}
Let $1<p<\infty$, and~let $\varphi$ be as in Theorem~A. Then
\[
\re(\Cp;H^p)=\re(\Cp;H^2)^{2/p},
\]
and~Theorem~A holds for $\Cp$ acting on $H^p$, with $\re(\Cp;H^p)$ in place of~$\re(\Cp)$.
Theorem~B and~Corollary~\ref{cor:formula} hold on $H^p$ with $2n$ replaced by~$pn$.
\end{theorem}

\medskip
Recall that \ref{F1}--\ref{F5} hold for operators on Banach spaces (Section~\ref{sec:fredholm}).
Lemma~\ref{lem:point} holds on
$H^p$ with the same proof. Since $V-V(I-P_q)$ has finite rank for a~bounded operator $V$ on~$H^p$,
\begin{equation}\label{eq:essnorm-p}
\|V\|_{e,H^p}\le a_p\inf_{q\ge1}\|V|_{z^qH^p}\|.
\end{equation}

\begin{lemma}\label{lem:boundary-p}
Let $0<t<1$ and~$0<r\le2^{-1/2}$. If~$\varphi\colon\D\to\D$ is analytic with $\varphi(0)=0$, then
\[
m\bigl\{|\varphi^*|\ge t\bigr\}\ge\frac{1-t}{2(3+t)}\,a_p^{-p}\|C_\varphi\|_{e,H^p}^p
\qquad\text{and}\qquad
\frac1{2\pi}\int_0^{2\pi}N_\varphi(re^{i\theta})\,d\theta\ge c_0a_p^{-p}\|C_\varphi\|_{e,H^p}^p.
\]
\end{lemma}

\begin{proof}
Lemma~\ref{lem:level} holds for $F\in H^p$ with $\|F\|^2$, $|F^*|^2$ and~$(\Pi_zF)^2$ replaced by
$\|F\|_p^p$, $|F^*|^p$ and~$P[|F^*|^p](z)$, with the same proof. For $f$ in the unit ball of
$z^qH^p$ we have $|f(w)|^p\le2|w|^{qp}/(1-|w|)$. The proof of Lemma~\ref{lem:boundary}, with these
$p$-th powers in place of the squares and~with \eqref{eq:essnorm-p} in place
of~\eqref{eq:essnorm}, gives the first inequality, and~the proof of Lemma~\ref{lem:mean} gives
the second.
\end{proof}

\begin{lemma}\label{lem:minnorm-p}
Let $B$ be as in Lemma~\ref{lem:minnorm} and~$a=B(0)$. Then $S:=(1-\bar aB)/(1-|a|^2)$ lies in the
closed span $M_B$ of $\{K_w:B(w)=0\}$ in $H^{p'}$, $\langle S,1\rangle=1$, and
\[
\|S\|_{p'}\le b_p^{1/p'}\bigl(1-|a|^2\bigr)^{-1/p},\qquad
b_p:=2^{|p'-2|}\int_\T|1-\xi|^{\min\{p'-2,0\}}\,dm(\xi)<\infty.
\]
The last assertion of Lemma~\ref{lem:minnorm} holds for $x\in M_B$.
\end{lemma}

\begin{proof}
Clearly $\langle S,1\rangle=S(0)=1$. By the Hahn--Banach theorem, $S\in M_B$ if~$\langle f,S\rangle=0$
for every $f\in H^p$ vanishing at the zeros of~$B$, that is, for $f=Bh$ with $h\in H^p$; and~indeed
\[
\langle Bh,1-\bar aB\rangle=ah(0)-a\langle Bh,B\rangle=0.
\]
The last assertion is proved as in
Lemma~\ref{lem:minnorm}. Since $B$ is inner, $\int_\T u(B^*)\,dm=P[u](a)$ for $u\in C(\T)$, as one
checks on $u(\xi)=\xi^n$, $n\in\mathbb Z$. With $u(\xi)=|1-\bar a\xi|^{p'}$ and~$|1-\bar a\xi|=|\xi-a|$,
\[
\|1-\bar aB\|_{p'}^{p'}=(1-|a|^2)\int_\T|\xi-a|^{p'-2}\,dm(\xi)\le b_p(1-|a|^2),
\]
where for $p'<2$ we used $|\xi-a|\ge\frac12|\xi-a/|a||$.
\end{proof}

\begin{proof}[Proof of Theorem~\ref{thm:Hp}]
As in the proof of Theorem~A, conjugation by the invertible operator $C_{\alpha_{z_0}}$, see~\eqref{eq:alpha}, on $H^p$
reduces everything to $z_0=0$ (Corollary~\ref{cor:formula} then follows from Theorem~B as before),
and~the case of constant $\varphi$ is trivial. Let $\varphi(0)=0$, with $\varphi$ non-constant, so
$\|\Cp\|_{H^p}=1$ by Littlewood's subordination principle.

\medskip
We first prove the formula for~$\re$. Let $0<t<1$ and~$E_n=\{|\varphi_n^*|\ge t\}$. By
Lemma~\ref{lem:boundary-p} and~\ref{F1}, $\liminf_nm(E_n)^{1/(pn)}\ge\re(\Cp;H^p)$. For the upper
bound, $H^p=\mathcal P_q\oplus z^qH^p$ is a~bounded decomposition, so the proof of Theorem~B
applies with
$t^{pq}m(E_n)\le\int_\T|\varphi_n^*|^{pq}\,dm=\|T_q^nz^q\|_p^p\le\|T_q^n\|^p$. Hence
$\re(\Cp;H^p)=\lim_nm(E_n)^{1/(pn)}$, which is Theorem~B on~$H^p$. Comparing with Theorem~B on
$H^2$ gives $\re(\Cp;H^p)=\re(\Cp;H^2)^{2/p}$.

\medskip
Next, let $\varphi$ be inner. Then $m\circ(\varphi^*)^{-1}=m$, so $\Cp$ is an
isometry of~$H^p$. The functions $\varphi^jh\in H^\infty$ in the proof of
Proposition~\ref{prop:inner} are linearly independent, and~they annihilate $\Cp f$ for every
polynomial~$f$, hence for every $f\in H^p$, since the polynomials are dense in $H^p$ and~the
pairing is continuous. So $\Cp H^p$ has infinite codimension. For $|\lambda|<1$ the operator
$\Cp-\lambda$ is bounded below, so it is injective with closed range. The index of such an
operator is minus the codimension of its range, possibly~$-\infty$, and~it does not change under
small perturbations \cite[Corollary~18.2]{Mu}. Hence the codimension of the range of
$\Cp-\lambda$ is locally constant on~$\D$, so it is constant and~infinite. Thus $\Cp-\lambda$ is
not lower semi-Fredholm for $|\lambda|<1$, and~the rest of the proof of
Proposition~\ref{prop:inner} applies.

\medskip
Finally, the proof of Theorem~\ref{thm:approx} applies on $H^{p'}$ with the following changes. We take
$S^{(i)}_\ell$ as in Lemma~\ref{lem:minnorm-p}. Since $1-e^{-2x}\ge x$ on $[0,\log2]$,
Lemma~\ref{lem:boundary-p} replaces \eqref{eq:SJ} by
\[
\|S^{(i)}_\ell\|_{p'}\le b_p^{1/p'}N_{\varphi_\ell}(\zeta_i)^{-1/p}\le c_p\,\re(\Cp;H^p)^{-\ell},
\qquad c_p:=b_p^{1/p'}a_pc_0^{-1/p}.
\]
Moreover $\|(I-P_q)K_w\|_{p'}=|w|^q\|K_w\|_{p'}\le|w|^q(1-|w|)^{-1}$,
and~$|\langle f_i,v\rangle|\le\|f_i\|_\infty\|v\|_{p'}$. So \eqref{eq:Tv} holds with $(1-r_d)^{-1}$
and~$c_p$ in place of $(1-r_d^2)^{-1/2}$ and~$c_0^{-1/2}$, and~the rest of the proof is unchanged.
The proof of Theorem~A now applies verbatim.
\end{proof}

\begin{remark}
The proof uses $1<p<\infty$ through the duality $(H^p)^*=H^{p'}$, the bound
$\|I-P_q\|\le a_p$, and~$b_p<\infty$; it does not apply to $H^1$ or~$H^\infty$. On $H^\infty$, for $\varphi(0)=0$ and~$0<|\varphi'(0)|<1$, the essential spectral radius is $0$ or~$1$, and~the case of radius $1$ is treated in \cite[Section~3]{GL}.

\medskip
If~$\varphi(0)=0$ and~$\varphi'(0)\ne0$, then Remark~\ref{rem:formula} and~Theorem~\ref{thm:Hp}
give $\re(\Cp;H^p)=|\varphi'(0)|^{\mathfrak h(h)/p}$.
\end{remark}

\medskip

The next proposition describes the eigenvalues of $\Cp$ on~$H^p$; the case $p=2$ is included.

\begin{proposition}\label{prop:point}
Let $1<p<\infty$, and~let $\varphi$ be as in Theorem~A and~not constant. Then the eigenvalues of
$\Cp$ on $H^p$ are $1$ and~the numbers $\varphi'(z_0)^n$, $n\ge1$, with
$|\varphi'(z_0)|^n>\re(\Cp;H^p)$.
\end{proposition}

\begin{proof}
As in the proof of Theorem~\ref{thm:Hp} we may assume that~$z_0=0$. Then $\Cp1=1$, and~by
Lemma~\ref{lem:point}(a) on $H^p$ every other eigenvalue of $\Cp$ is equal to $\varphi'(0)^n$
for some $n\ge1$ and~is different from~$0$. If~$n\ge1$ and~$|\varphi'(0)|^n>\re(\Cp;H^p)$, then
by Theorem~\ref{thm:Hp} the number $\varphi'(0)^n$ belongs to $\sigma(\Cp)\setminus\sw(\Cp)$, so
it is an eigenvalue by~\ref{F5}.

\medskip
Conversely, let $f\in H^p$, $f\ne0$, satisfy $f\circ\varphi=\lambda f$ with~$\lambda\ne1$. Then
$0<|\lambda|<1$, and~$f\circ\varphi_n=\lambda^nf$ for~$n\ge1$. The zeros of $f$ form
a~countable set, so there is $0<R<1$ with $d:=\min_{|w|=R}|f(w)|>0$. Put
$A_n:=d/(2|\lambda|^n)$ and
\[
H_n:=A_n^{-p}\,P\bigl[|f^*|^p\,\mathbf1_{\{|f^*|>A_n\}}\bigr],
\]
a~non-negative harmonic function on~$\D$. If~$|\varphi_n(z)|=R$, then
$|f(z)|=|\lambda|^{-n}|f(\varphi_n(z))|\ge2A_n$. Since
$|f^*|^p\,\mathbf1_{\{|f^*|>A_n\}}\ge|f^*|^p-A_n^p$ and~$P[|f^*|^p]\ge|f|^p$, for such $z$
\[
H_n(z)\ge A_n^{-p}|f(z)|^p-1\ge2^p-1\ge1.
\]
Hence Lemma~\ref{lem:level} applies with $F=1$, $\varphi_n$ in place of~$\varphi$, and~$H=H_n$, and~gives
\[
m\bigl\{|\varphi_n^*|>R\bigr\}\le H_n(0)=A_n^{-p}\int_{\{|f^*|>A_n\}}|f^*|^p\,dm.
\]
Since $A_n\to\infty$ and~$|f^*|^p$ is integrable, the integral tends to zero, so
$m\{|\varphi_n^*|>R\}=o(|\lambda|^{pn})$ as~$n\to\infty$. On the other hand, for $R<t<1$,
Lemma~\ref{lem:boundary-p} and~\ref{F1} give
\[
m\bigl\{|\varphi_n^*|>R\bigr\}\ge m\bigl\{|\varphi_n^*|\ge t\bigr\}
\ge\frac{1-t}{2(3+t)}\,a_p^{-p}\,\re(\Cp;H^p)^{pn}.
\]
Therefore $(\re(\Cp;H^p)/|\lambda|)^{pn}\to0$, that is,~$|\lambda|>\re(\Cp;H^p)$.
\end{proof}

\medskip

If~$\varphi(0)=0$ and~$\varphi'(0)\ne0$, Proposition~\ref{prop:point} can also be derived from
results of Poggi-Corradini. Indeed, let $h$ be as in Remark~\ref{rem:formula}. By the proof
of Lemma~\ref{lem:point}(a), $\varphi'(0)^n$ is an eigenvalue of $\Cp$ on $H^p$ if~and~only
if~$h^n\in H^p$, that is,~$h\in H^{pn}$. Since $h\notin H^{\mathfrak h(h)}$ when
$0<\mathfrak h(h)<\infty$ \cite[Theorem~2.1]{PC}, this holds if~and~only if~$pn<\mathfrak h(h)$, that is,
$|\varphi'(0)|^n>\re(\Cp;H^p)$, by the formula in the remark above. For $p=2$ this is
\cite[Proposition~4.2]{GL}. The proof of Proposition~\ref{prop:point} given above does not use the
Koenigs function.

\subsection{Symbols with Denjoy--Wolff point on the circle}\label{sec:boundary-Hp}

In this subsection $1\le p<\infty$, and~$\varphi$ is an analytic self-map of $\D$ with no fixed point
in~$\D$ which is not an automorphism, with Denjoy--Wolff point $\omega\in\T$
and~$s=\varphi'(\omega)$. The essential spectrum, the Weyl spectrum and~the facts
\ref{F1}--\ref{F5} are understood for operators on the Banach space $H^p$, as in
Section~\ref{sec:fredholm}. The spectral radius of
$\Cp$ on $H^p$ is equal to $s^{-1/p}$ \cite[Theorem~3.9]{CM}.

\begin{theorem}\label{thm:boundary-Hp}
Let $1\le p<\infty$, and~let $\Cp$ act on~$H^p$.
\begin{enumerate}[label=\textup{(\roman*)}]
\item If~$s<1$, then $\se(\Cp)=\sw(\Cp)=\sigma(\Cp)=\{\lambda:|\lambda|\le s^{-1/p}\}$,
and~every $\lambda$ with $s^{1/p}<|\lambda|<s^{-1/p}$ is an eigenvalue of $\Cp$ of infinite
multiplicity.
\item If~$s=1$ and~$\varphi$ has positive hyperbolic step, then
$\se(\Cp)=\sw(\Cp)=\sigma(\Cp)=\overline{\D}$.
\end{enumerate}
\end{theorem}

\medskip
Thus the radius of the disc on $H^p$ is the $2/p$-th power of the radius on~$H^2$, as for the
essential spectral radius in Theorem~\ref{thm:Hp}. We write $\|\cdot\|_p$ for the norm of~$H^p$,
and~$M_h$ for the operator of multiplication by $h\in H^\infty$ on~$H^p$. For $f\in H^p$
and~$w\in\D$ we have $|f(w)|^p\le P[|f^*|^p](w)$, hence
\begin{equation}\label{eq:point-p}
|f(w)|\le\Bigl(\frac2{1-|w|}\Bigr)^{1/p}\|f\|_p,\qquad f\in H^p,\ w\in\D.
\end{equation}
Multiplication by an inner function is an isometry of~$H^p$. The operators $M_{v_t}$, $t\ge0$,
with $v_t\in H^\infty$, form a~strongly continuous semigroup on $H^p$ if~$v_0=1$,
$v_{t+t'}=v_tv_{t'}$ for all $t,t'\ge0$, and~$t\mapsto M_{v_t}f$ is continuous on $[0,\infty)$
for every~$f\in H^p$.

\begin{lemma}\label{lem:lemmas-p}
Lemmas~\ref{lem:inverse} and~\ref{lem:separate} and~Theorem~\ref{thm:circle} hold with $H^2$
replaced by~$H^p$. The operators $M_{v_t}$ of Lemma~\ref{lem:models} form a~strongly continuous
semigroup on~$H^p$.
\end{lemma}

\begin{proof}
The proof of Lemma~\ref{lem:inverse} uses the space $H^2$ only through~\eqref{eq:point}; with
\eqref{eq:point-p} in its place it gives $|g_1(w)|^n\le\|A\|\,|b(w)|^{-1}(2/(1-|w|))^{1/p}$,
and~the rest is unchanged.

\medskip
For Lemma~\ref{lem:separate} we need Beurling's theorem on~$H^p$: every non-zero closed subspace
$L$ of $H^p$ which is invariant under multiplication by $z$ has the form $\theta H^p$ with an
inner function~$\theta$. Indeed, $zL\ne L$, since otherwise $L=z^nL$ for every $n\ge1$
and~every function in $L$ would vanish at $0$ to infinite order. So the boundary functions of the
elements of $L$ form a~closed subspace of $L^p(m)$ which is simply invariant, that is, invariant
under multiplication by $z$ and~different from its image under this multiplication. By
\cite[Lecture~IV, p.~25]{He} it has the form $\theta H^p$ with a~measurable function $\theta$
of modulus one almost everywhere. Since $\theta=\theta\cdot1$ belongs to $H^p$ and~has bounded
boundary values, $\theta\in H^\infty$, so $\theta$ is inner. With this theorem and~with
\eqref{eq:point-p} in place of~\eqref{eq:point}, the proof of Lemma~\ref{lem:separate} applies
to~$H^p$.

\medskip
The proof of Theorem~\ref{thm:circle} uses, besides these two lemmas, only the following facts,
which hold on~$H^p$: a~Fredholm operator has closed range of finite codimension, an injective
operator with closed range has a~bounded inverse on its range, the uniform boundedness
principle, and~the Riemann--Lebesgue lemma for continuous functions with values in a~Banach
space. So it applies to~$H^p$.

\medskip
Finally, let $v_t$ be as in Lemma~\ref{lem:models}. Its proof shows that $\|v_t-1\|_2\to0$ as
$t\to0^+$, and~that the norms $\|v_t\|_\infty$ are bounded for~$0\le t\le1$. If~$p\le2$, then
$\|v_t-1\|_p\le\|v_t-1\|_2$. If~$p>2$, then
\[
\|v_t-1\|_p^p\le\|v_t-1\|_\infty^{p-2}\,\|v_t-1\|_2^2.
\]
In both cases $\|v_t-1\|_p\to0$ as~$t\to0^+$. Hence $\|M_{v_t}f-f\|_p\le\|f\|_\infty\|v_t-1\|_p\to0$
for every polynomial~$f$, and~then for every $f\in H^p$, because the polynomials are dense in $H^p$
and~the norms of $M_{v_t}$, $0\le t\le1$, are bounded. By the semigroup law the function
$t\mapsto M_{v_t}f$ is continuous from both sides at every~$t>0$.
\end{proof}

\begin{lemma}\label{lem:eigen-p}
Let $1\le p<\infty$ and~$s<1$, and~let $h$ be as in Lemma~\ref{lem:models}\textup{(a)}. For
$c\in\C$ with $|\Rea c|<1/p$ the function $h^c=\exp(c\Log h)$ belongs to $H^p$
and~$\Cp h^c=s^ch^c$. Consequently every $\lambda$ with $s^{1/p}<|\lambda|<s^{-1/p}$ is an
eigenvalue of $\Cp$ on $H^p$ of infinite multiplicity.
\end{lemma}

\begin{proof}
Since $|\arg h|<\pi/2$, we have $|h^c|\le e^{\pi|\Ima c|/2}|h|^{\Rea c}$. Let $\kappa=p|\Rea c|<1$,
and~let $U=h$ if~$\Rea c\ge0$ and~$U=1/h$ otherwise. Then $U$ has positive real part,
$|h|^{p\Rea c}=|U|^\kappa$, and~$\Rea(U^\kappa)\ge\cos(\kappa\pi/2)\,|U|^\kappa$. Since
$\Rea(U^\kappa)$ is a~positive harmonic function,
\[
\int_\T|h^c(\varrho\xi)|^p\,dm(\xi)\le\frac{e^{p\pi|\Ima c|/2}}{\cos(\kappa\pi/2)}\,
\Rea\bigl(U(0)^\kappa\bigr),\qquad0<\varrho<1,
\]
so $h^c\in H^p$. Since $\Log(sh)=\log s+\Log h$, \eqref{eq:schroeder} gives
$h^c\circ\varphi=s^ch^c$.

\medskip
Let $s^{1/p}<|\lambda|<s^{-1/p}$, and~choose $c\in\C$ with $s^c=\lambda$; then
$\Rea c=\log|\lambda|/\log s$ lies in~$(-1/p,1/p)$. The numbers $c_k=c+2\pi ik/\log s$,
$k\ge0$, satisfy $s^{c_k}=\lambda$ and~$\Rea c_k=\Rea c$, and~$h^{c_k}=q^kh^c$ with
$q=\exp(2\pi i\Log h/\log s)$. By \eqref{eq:schroeder} the function $h$ is not constant, hence neither is $\Log h$,
and~so $q$ is not constant by the open mapping theorem. Hence the eigenfunctions $h^{c_k}$, $k\ge0$, are linearly independent.
\end{proof}

\begin{proof}[Proof of Theorem~\ref{thm:boundary-Hp}]
Suppose that $s<1$, or~that $s=1$ and~$\varphi$ has positive hyperbolic step.
By Lemma~\ref{lem:lemmas-p}, the operators $M_{v_t}$ of Lemma~\ref{lem:models} form a~strongly
continuous semigroup on $H^p$ which satisfies~\eqref{eq:intertwine}, and~Theorem~\ref{thm:circle}
on $H^p$ shows that $\Cp-\lambda$ is not Fredholm for~$|\lambda|<1$. If~$s=1$, this already
gives $\overline{\D}\subset\se(\Cp)$, since $\se(\Cp)$ is closed, and~(ii) follows from~\ref{F1}
because the spectral radius of $\Cp$ on $H^p$ is~$1$. If~$s<1$, the eigenvalues described
in~(i) are given by Lemma~\ref{lem:eigen-p}. In particular $\Cp-\lambda$ is not Fredholm
for~$1\le|\lambda|<s^{-1/p}$ either, so $\se(\Cp)$ contains the disc
$\{\lambda:|\lambda|\le s^{-1/p}\}$, and~(i) follows from~\ref{F1}, as the spectral radius of
$\Cp$ on $H^p$ is~$s^{-1/p}$.
\end{proof}

\begin{remark}
The proofs in this section use neither the duality $(H^p)^*=H^{p'}$ nor~the Riesz projection,
and~the theorem quoted from \cite[Lecture~IV]{He} and~the formula for the spectral radius
\cite[Theorem~3.9]{CM} hold for~$p=1$. This is why Theorem~\ref{thm:boundary-Hp}, unlike
Theorem~\ref{thm:Hp}, includes the space~$H^1$.

\medskip
Remark~\ref{rem:zero} applies to $H^p$ without changes, because its proof does not involve the
space on which the operators act.
\end{remark}

\subsection{Symbols with zero hyperbolic step}\label{sec:zero-Hp}
For $1\le p<\infty$ let $A_p=\{c\in\C:e^{-ch}\in H^p\}$, so that $A_2=A$ and, since
$|e^{-ch}|^p=|e^{-pch/2}|^2$, $A_p=(2/p)A$.

\begin{theorem}\label{thm:zero-Hp}
Let $1\le p<\infty$. Theorems~E, F and~G, Corollaries~\ref{cor:cone}--\ref{cor:cowen}
and~Propositions~\ref{prop:slit} and~\ref{prop:channel} hold for $\Cp$ on~$H^p$, with $A$ replaced
by~$A_p$ and, in Proposition~\ref{prop:channel}, with $\rho$ replaced by~$\rho^{2/p}$; in
particular a~left half-strip of width $w$ gives the disc of radius $e^{-\pi/(pw)}$. In particular, the
sets $\se(\Cp)$ and~$\sigma(\Cp)$ in Theorem~F do not depend on~$p$.
\end{theorem}

\smallskip
The proofs in Sections~\ref{sec:zero} and~\ref{sec:open} use the Hilbert space structure of $H^2$
only through the following facts, each of which has an $H^p$ counterpart, and~with the changes
below they carry over word for word.

\smallskip
First, the kernels $K_z$ are replaced by the evaluation functionals $\delta_z\colon f\mapsto f(z)$
in the dual of~$H^p$, the adjoint $\Cs$ by the Banach space adjoint $\Cp'$, which maps $\delta_z$
to~$\delta_{\varphi(z)}$, and~\ref{F2}, \ref{F3} by~\ref{F6}; in the test vectors the powers of
$\bar\lambda$ become powers of~$\lambda$. The norm of $\delta_z$ is $(1-|z|^2)^{-1/p}$. Indeed,
writing $f=BF$ with $B$ a~Blaschke product and~$F$ without zeros, we have $F^{p/2}\in H^2$
and~$\|F^{p/2}\|_2^2=\|f\|_p^p$, so
\[
|f(z)|^p\le\frac{\|f\|_p^p}{1-|z|^2},
\]
and~the function $(1-\bar z\zeta)^{-2/p}$ shows that this is sharp. Accordingly, the estimate for
$\|K_w-K_z\|$ in the proof of Lemma~\ref{lem:zero-one} holds for $\delta_w-\delta_z$ when
$\rho(w,z)\le1/2$, in the form $\|\delta_w-\delta_z\|\le C_p\rho(w,z)\|\delta_z\|$; this suffices,
since only $\rho(w,z)\to0$ is used there. Moreover, the exponents in the estimates for $\|\delta_z\|$ are divided
by~$p/2$, weak convergence to~$0$ in the proofs of Lemmas~\ref{lem:zero-one} and~\ref{lem:meet}
and~Proposition~\ref{prop:slit} becomes weak-star convergence in the dual of~$H^p$, which is what
the arguments prove for $p=1$ and~what they need, and~the test functions $g_u$ in the proofs of Lemma~\ref{lem:meet}
and~Proposition~\ref{prop:slit} are replaced by
\[
\Bigl(\frac{1-|u|^2}{(1-\bar uz)^2}\Bigr)^{1/p},
\]
which have norm~$1$ in~$H^p$.

\smallskip
Second, the squares of moduli of analytic functions are replaced by their $p$th powers, which are
still subharmonic, the Laplacian of $|F|^p$ being $p^2|F|^{p-2}|F'|^2$. The spaces $L^2$
and~$\ell^2$ in Section~\ref{sec:graph} are replaced by $L^p$ and~$\ell^p$, and~the weights
$w^{1/2}$ by~$w^{1/p}$. Conjugation by $w^{1/p}$ multiplies the kernel of~$\Lambda_t$ in the proof
of Lemma~\ref{lem:compare} by at most $C(1+|r-y|)^{M/p}$, so the condition $m>M/2$ there becomes
$m>M/p$. With this change the kernel estimates apply also for~$p=1$.

\smallskip
Third, in the proofs of Theorem~E and~Corollary~\ref{cor:radius} the vector $k$ orthogonal to the
range becomes a~functional on~$H^p$ vanishing on it. By the Hahn--Banach theorem it is represented
by a~function in~$L^{p'}(\T)$, $1/p+1/p'=1$, and~Beurling's theorem is used in~$H^p$
\cite[Theorem~7.4]{Du}.

\smallskip
Finally, $\|\delta_z\|=\|K_z\|^{2/p}$, so in the proof of Proposition~\ref{prop:channel} the
series $m_\zeta$ converges in the dual of $H^p$ for $|\lambda|<\rho^{2/p}$.

\section{Univalent symbols and~an open question}\label{sec:open}

We return to symbols of parabolic type with zero hyperbolic step, as in Section~\ref{sec:zero}; by
Theorem~\ref{thm:zero-Hp} the results below also hold on~$H^p$, $1\le p<\infty$.

\medskip
We describe univalent symbols by translation operators on their Koenigs
domains, show that horizontal channels of the Koenigs domain going to the left produce discs in the
essential spectrum, and~state the question that remains.

\subsection{Translation operators}\label{sec:translation}
If~$\varphi$ is univalent, with Koenigs function $h$ and~Koenigs domain~$G$, then
$F\mapsto F\circ h$ is an isometry of $H^2(G)$, normed by means of~$h$, onto~$H^2$, and~it
intertwines the translation $F\mapsto F(\cdot+1)$ with~$\Cp$. By Lemma~\ref{lem:koenigs}, every
simply connected domain $G\ne\C$ with $G+1\subset G$ and~$\bigcup_{n\ge0}(G-n)=\C$ arises in this
way. By Lemma~\ref{lem:transfer}, a~symbol whose Koenigs function is injective on some
$\varphi_N(\D)$ and~whose Koenigs domain lies between $G+H$ and~$G$, where $G+t\subset G$ for
$t\ge0$, has the same Fredholm data as the translation on $H^2(G)$ at every~$\lambda\ne0$, in the sense of Section~\ref{sec:graph}. Theorem~F describes these data
when $G$ is bounded by a~Lipschitz graph. The examples of
Section~\ref{sec:examples} show that they are not determined by~$A$, nor~by the inner and~outer
maximal angles of~$G$. Without eventual injectivity, the Koenigs domain does not determine them
either (Theorem~G).

\medskip
Two simple domains are not covered by Theorem~F. For $G=\C\setminus(-\infty,0]$, with
$h(z)=((1+z)/(1-z))^2$ and
\[
\varphi(z)=\frac{\sqrt{2+2z^2}-(1-z)}{\sqrt{2+2z^2}+(1-z)},
\]
the principal branch of the square root being taken, Betsakos \cite[Proposition~6]{Be} showed that
$A=\{0\}$. By Lemma~\ref{lem:modes}, $1$ is then the only eigenvalue of~$\Cp$.

\begin{proposition}\label{prop:slit}
Let $h$ map $\D$ conformally onto a~translate of $\C\setminus(-\infty,0]$, and~let
$\varphi=h^{-1}\circ(h+1)$. Then $\sigma(\Cp)=\sw(\Cp)=\se(\Cp)=\overline\D$ on~$H^2$.
\end{proposition}

\begin{proof}
Composing $h$ with an automorphism $\psi$ of~$\D$ and~with a~translation replaces $\varphi$
by~$\psi^{-1}\circ\varphi\circ\psi$ and~$\Cp$ by a~similar operator, so we may take
$h(z)=((1+z)/(1-z))^2$. Then $h^{-1}(\zeta)=(w-1)/(w+1)$ with $w=\sqrt\zeta$,
and~$1-|h^{-1}(\zeta)|^2=4\Rea w/|1+w|^2$. For $\zeta=-s+i\varepsilon$ with $s\ge1/2$
and~$0<\varepsilon\le1$,
\[
\Rea w=\frac{\varepsilon}{\sqrt{2(\sqrt{s^2+\varepsilon^2}+s)}},\qquad s\le(\Ima w)^2\le2s.
\]
For $j\ge-1$ let $z_j=h^{-1}(-j-1/2+i\varepsilon)$, so that $\varphi(z_j)=z_{j-1}$ for $j\ge0$,
and~$1-|z_j|^2$ lies between two positive constant multiples of $\varepsilon(1+j)^{-3/2}$ for
$j\ge0$. Let $M=\|K_{z_0}\|$ and, for $|\lambda|<1$,
\[
\ell_\varepsilon=M^{-1}\sum_{j\ge0}\bar\lambda^jK_{z_j}\in H^2.
\]
Since $\|K_z\|=(1-|z|^2)^{-1/2}$, we have $\|K_{z_j}\|\le CM(1+j)^{3/4}$, so the functions
$\ell_\varepsilon$ are bounded uniformly in~$\varepsilon$, and, by~\eqref{eq:adjoint},
\[
(\Cs-\bar\lambda)\,\ell_\varepsilon=M^{-1}K_{z_{-1}}
\]
tends to $0$ as $\varepsilon\to0$, since $z_{-1}\to h^{-1}(1/2)\in\D$ and~$M\to\infty$. As in the
proof of Lemma~\ref{lem:meet}, $\ell_\varepsilon\to0$ weakly.

\medskip
As $\varepsilon\to0$, $z_j$ tends to the point $\xi_j=(i\sqrt{j+1/2}-1)/(i\sqrt{j+1/2}+1)$
of~$\T$, and~these points are distinct. The function $g_{z_0}$, defined as $g_u$ in the proof of
Lemma~\ref{lem:meet}, satisfies $\|g_{z_0}\|=1$ and~$g_{z_0}(z_0)=M$, and, for $j\ge1$,
\[
\frac{|g_{z_0}(z_j)|}M=\frac{1-|z_0|^2}{|1-\bar z_0z_j|}
\le\frac{2(1-|z_0|^2)}{1-|z_j|^2}\le C(1+j)^{3/2},
\]
and~the left-hand side tends to $0$, because $|z_0|\to1$ and~$|1-\bar z_0z_j|\to|1-\bar\xi_0\xi_j|>0$.
By dominated convergence, $\langle g_{z_0},\ell_\varepsilon\rangle\to1$. The last paragraph of the proof of
Lemma~\ref{lem:meet}, with $\ell_\varepsilon$ in place of~$\ell_n(\lambda)$, shows that
$\Cp-\lambda$ is not Fredholm. Thus $\D\subset\se(\Cp)$, and~the assertion follows as there.
\end{proof}

\subsection{Horizontal channels}\label{sec:channels}
In Proposition~\ref{prop:slit} the Koenigs domain is the slit plane, which is dense in~$\C$, and~the
essential spectrum is the whole closed unit disc. We now show that a~disc centred at the origin
still lies in the essential spectrum when the Koenigs domain is not dense, as long as it contains
a~horizontal channel going to the left; the radius of the disc is determined by the width of the
channel. We say that a~domain $G$ contains
a~\emph{left half-strip of width $w>0$} if~$\{x+iy:x<x_0,\ |y-b|<w/2\}\subset G$ for some
$x_0,b\in\R$. We use the hyperbolic distances $d_U$ of Section~\ref{sec:prelim}; note that
$d_\D(0,z)=\frac12\log\frac{1+|z|}{1-|z|}$.

\begin{proposition}\label{prop:channel}
Let $\varphi$ be of parabolic type with zero hyperbolic step, with Koenigs function $h$ injective
on $V=\varphi_N(\D)$ for some $N\ge0$, let $G=h(\D)$, and~let $h_0\colon G+N\to V$ be the inverse
of~$h|_V$. Suppose that $\C\setminus\overline G\ne\emptyset$ and~that there are $C,\rho>0$
and~a~nonempty open set $U$ with $U-j\subset G+N$ and
\begin{equation}\label{eq:kgrowth}
\|K_{h_0(\zeta-j)}\|\le C\rho^{-j},\qquad\zeta\in U,\ j\ge0.
\end{equation}
Then, for $0<|\lambda|<\rho$, the operator $\Cp-\lambda$ on $H^2$ is injective and~not Fredholm.
In particular $\{|\lambda|\le\rho\}\subset\se(\Cp)$. If~$G$ contains a~left half-strip of
width~$w$, then~\eqref{eq:kgrowth} holds with $\rho=e^{-\pi/(2w)}$.
\end{proposition}

\begin{proof}
Since $h\circ\varphi_N=h+N$, the function $h$ maps $V$ conformally onto $G'=G+N$, which
satisfies $G'+1\subset G'$ and~$\bigcup_{n\ge0}(G'-n)=\C$. For $\eta\in G'$ the point $\varphi(h_0(\eta))$ lies in $\varphi_{N+1}(\D)\subset V$ and~has image
$\eta+1$ under~$h$, so $\varphi\circ h_0=h_0(\cdot+1)$.

Let $\zeta\in U$ and~$z_j=h_0(\zeta-j)$ for $j\ge0$. By~\eqref{eq:kgrowth}, for $0<|\lambda|<\rho$
the series
\[
m_\zeta=\sum_{j\ge0}\bar\lambda^jK_{z_j}
\]
converges in $H^2$. Since $\varphi(z_j)=z_{j-1}$, where $z_{-1}=h_0(\zeta+1)$, and
$\bar\lambda^jK_{z_j}\to0$, the sum telescopes and
\begin{equation}\label{eq:channel}
\bigl\langle(\Cp-\lambda)f,m_\zeta\bigr\rangle=f\bigl(h_0(\zeta+1)\bigr),\qquad f\in H^2,\ \zeta\in U.
\end{equation}
If~$(\Cp-\lambda)f=0$, then $f$ vanishes on the open set $h_0(U+1)$, so $f=0$ and~$\Cp-\lambda$ is
injective.

Choose points $q_1,q_2,\dots$ in the open set $\C\setminus\overline G$ with $q_k-q_l\notin\Z$ for
$k\ne l$, and~let $g_k=1/(h-q_k)$, a~bounded analytic function on~$\D$. Suppose that
$(\Cp-\lambda)f=\sum_{k\le n}a_kg_k$. By~\eqref{eq:channel}, the analytic function $F=f\circ h_0$
on~$G'$ coincides on $U+1$ with
\[
R(\eta)=\sum_{j\ge1}\lambda^{j-1}\sum_{k\le n}\frac{a_k}{\eta-j-q_k},
\]
a~meromorphic function on~$\C$ whose poles are among the points $q_k+j$, $j\ge1$, with residues
$a_k\lambda^{j-1}$. Since $G'$ is connected, $F=R$ on $G'$ off these points. But $q_k+j\in G'$ for
large~$j$, because $\bigcup_n(G'-n)=\C$ and~$G'+1\subset G'$. Hence every $a_k$ vanishes. So the
range of $\Cp-\lambda$ meets the infinite-dimensional span of the functions $g_k$ only at~$0$,
and~it cannot be closed and~of finite codimension. Thus $\Cp-\lambda$ is not Fredholm, and~the
inclusion $\{|\lambda|\le\rho\}\subset\se(\Cp)$ follows because $\se(\Cp)$ is closed.

\medskip
It remains to verify~\eqref{eq:kgrowth} when $G$ contains a~left half-strip of width~$w$. Then
$G'$ contains a~left half-strip $S=\{x+iy:x<x_0,\ |y-b|<w/2\}$. The map
$u=\exp(\pi(\zeta-x_0-ib)/w)$ takes $S$ onto the half-disc $Q=\{|u|<1,\ \Rea u>0\}$, which
contains the image of the right half-plane under $t\mapsto t/(1+t)$. Since the hyperbolic distance
of the right half-plane between $t,t'>0$ is $\frac12|\log(t/t')|$, we get
$d_Q(v,v')\le\frac12\log(v/v')+\frac12\log\frac1{1-v}$ for $0<v'<v<1$. Let $\zeta_c=x_c+ib$
with $x_c\le x_0-w$ and~let $U$ be the disc of radius $w/4$ about~$\zeta_c$. Each disc of radius
$w/2$ about $\zeta_c-j$, $j\ge0$, lies in~$S$, so for $\zeta\in U$
\[
d_{G'}(\zeta,\zeta-j)\le d_S(\zeta,\zeta-j)\le\frac{\pi j}{2w}+C.
\]
By the Schwarz--Pick lemma $h_0$ does not increase hyperbolic distances, and~$1-|z|^2\ge
e^{-2d_\D(0,z)}$, so the points $h_0(\zeta-j)$ satisfy $\|K_{h_0(\zeta-j)}\|\le Ce^{\pi j/(2w)}$,
with $C$ independent of $\zeta\in U$ and~$j\ge0$. This is~\eqref{eq:kgrowth} with
$\rho=e^{-\pi/(2w)}$.
\end{proof}

\medskip
If~$G$ contains left half-strips of every width, then Proposition~\ref{prop:channel} gives
$\se(\Cp)=\overline\D$.

\medskip
Proposition~\ref{prop:channel} also recovers the disc of radius $1/3$ found by Bourdon on~$H^2$
\cite[Theorem~4.4(iii)]{BoS2} for the symbol
\[
\varphi(z)=\frac{2z^2-z-2}{2z^2-3}.
\]
This map is univalent: in the variable $x=1/(1-z)$, which maps $\D$ onto $\{\Rea x>1/2\}$, it
becomes $x\mapsto x+4-2/x$, and~two distinct points $x,y$ with the same image would satisfy
$xy=-2$, which is impossible when $\Rea x,\Rea y>1/2$. So $h$ is injective, and~$N=0$. The point
$-1$ is a~fixed point of~$\varphi$ with $\varphi'(-1)=9$. Let $\kappa$ be the analytic function
near~$-1$ with $\kappa(-1)=0$, $\kappa'(-1)=1$ and~$\kappa\circ\varphi=9\kappa$. Since $\kappa$ is
conformal at~$-1$ and~$\D$ lies to the right of~$-1$, for $w_0$ in a~small open sector
$\{|\arg w|<\pi/4,\ 0<|w|<\delta\}$ the points
\[
z_j=\kappa^{-1}(9^{-j}w_0),\qquad j\ge0,
\]
lie in~$\D$ and~satisfy $\varphi(z_j)=z_{j-1}$ and~$1-|z_j|^2\ge c\,9^{-j}$ for some $c>0$. Then
$h(z_j)=h(z_0)-j$, that is, $z_j=h_0(h(z_0)-j)$. Hence~\eqref{eq:kgrowth} holds with $\rho=1/3$
on the open set $U$ of the points $h(z_0)$, and~Proposition~\ref{prop:channel} gives
$\{|\lambda|\le1/3\}\subset\se(\Cp)$. The left channel of $G$ produced by the fixed point~$-1$
does not contain left half-strips of width $\pi/\log9$, since its boundary oscillates, so the
half-strip condition alone gives a~smaller disc.

\subsection{An open question}\label{sec:conjecture}
Let $\varphi$ be of parabolic type with zero hyperbolic step. By Theorem~E, $\sigma(\Cp)=\sw(\Cp)$,
and~$\Cp-\lambda$ is described outside the essential spectrum, so what remains is to determine
$\se(\Cp)$. Theorem~F does this when the Koenigs function is eventually injective and~the Koenigs
domain is comparable to a~domain bounded by a~Lipschitz graph. Proposition~\ref{prop:channel}
gives discs in the essential spectrum coming from the growth of the reproducing kernels along
backward orbits, and~Theorem~G shows that, without eventual injectivity, orbits that meet produce
further parts of the essential spectrum which the Koenigs domain does not see.

\begin{question}\label{q:translation}
Let $\varphi$ be an analytic self-map of~$\D$ of parabolic type with zero hyperbolic step, with
Koenigs function~$h$. Determine $\se(\Cp)$, and~the index of $\Cp-\lambda$ for
$\lambda\notin\se(\Cp)$, in terms of the Koenigs domain $h(\D)$ and~of the pairs of orbits
of~$\varphi$ that meet.
\end{question}

\medskip
For univalent~$\varphi$, by Section~\ref{sec:translation}, the question asks for which~$\lambda$
the operator $T-\lambda$ is Fredholm, where $T$ is the translation $F\mapsto F(\cdot+1)$ on
$H^2(G)$, and~for the dimension of its kernel and~the codimension of its range, for every simply
connected domain $G\ne\C$ with $G+1\subset G$ and~$\bigcup_{n\ge0}(G-n)=\C$.

\subsection*{Acknowledgements}
This work grew out of the paper~\cite{GL} of the first two authors. While revising it, we noticed
that one step of the proof on~$H^2$ relied on a~statement from Shapiro's book~\cite{Sh2} on the
point spectrum of~$\Cs$, which fails for a~class of symbols that includes the inner functions. Closing this gap led to the approximate
eigenvectors of Section~\ref{sec:proof} and, from there, to the present paper. The AI tool
Claude Fable 5.2 (Anthropic) was used to check the proofs on~$H^2$ and~the modification of the
test vectors, and~to check the proofs and~draft parts of the text of
Section~\ref{sec:zero}; the authors take full responsibility for all the results.

\medskip
After this work was completed, we learned of the preprint of Chen and~Gao~\cite{CG}, posted on
arXiv on 20 December 2026, which determines the spectrum and~the essential spectrum of~$\Cp$
on~$H^2$ for every $\varphi$ that is not an automorphism, by means of the map induced by $\varphi$
on the maximal ideal space of~$H^\infty$. For symbols of parabolic type with zero hyperbolic step,
their approach, based on the Abel model, on results of Kenig on Lipschitz domains and~on
exponential dichotomies, overlaps with the approach to Theorem~F suggested by the AI tool. The
preprint~\cite{CG} does not mention the use of AI tools.

\end{document}